\documentclass[preprint,12pt]{elsarticle}
\usepackage[a4paper,margin=1in]{geometry}
\usepackage[T1]{fontenc}
\usepackage[utf8]{inputenc}
\usepackage{lmodern}
\usepackage{microtype}
\usepackage{amsmath,amssymb,amsthm,mathtools,mathrsfs}
\usepackage{enumitem,booktabs,array,longtable}
\usepackage{graphicx}
\usepackage[colorlinks=true,linkcolor=blue!55!black,urlcolor=blue!55!black,citecolor=blue!55!black]{hyperref}
\usepackage{xcolor}
\usepackage{csquotes}
\usepackage{tikz-cd}

\newtheorem{theorem}{Theorem}[section]
\newtheorem{proposition}[theorem]{Proposition}
\newtheorem{lemma}[theorem]{Lemma}
\newtheorem{corollary}[theorem]{Corollary}

\newtheorem{introthm}{Theorem}

\theoremstyle{definition}
\newtheorem{definition}[theorem]{Definition}
\newtheorem{question}[theorem]{Question}
\newtheorem{example}[theorem]{Example}
\theoremstyle{remark}
\newtheorem{remark}[theorem]{Remark}

\newcommand{\Q}{\mathbb Q}
\newcommand{\Z}{\mathbb Z}
\newcommand{\C}{\mathbb C}
\newcommand{\Pone}{\mathbb P^1}
\newcommand{\Gal}{\operatorname{Gal}}
\newcommand{\Aut}{\operatorname{Aut}}

\newcommand{\Mon}{\operatorname{Mon}}
\newcommand{\Stab}{\operatorname{Stab}}

\newcommand{\sgn}{\operatorname{sgn}}
\newcommand{\ord}{\operatorname{ord}}
\newcommand{\GQ}{G_{\Q}}
\DeclareRobustCommand{\pass}[1]{{\let\usorig\_\renewcommand{\_}{\usorig\allowbreak}\texttt{#1}}}

\journal{Journal of Algebra}

\begin{document}
\begin{frontmatter}
\title{Separating Galois orbits of dessins d'enfants}
\author[sfu]{Vijaykumar Singh}
\ead{vhsingh@sfu.ca}
\affiliation[sfu]{organization={Department of Mathematics, Simon Fraser University},
  addressline={8888 University Drive}, city={Burnaby}, postcode={V5A 1S6}, state={BC}, country={Canada}}

\begin{abstract}
The dessins d'enfants with a given passport form a $\Gal(\overline\Q/\Q)$-stable set, which often splits into several Galois orbits. Musty asked for an explicit topological or combinatorial reason for each such splitting in the L-functions and Modular Forms Database. We prove that, for the $88$ split passports of the database of Musty, Schiavone, Sijsling and Voight whose orbit data its authors have not flagged, the stored orbits are the Galois orbits. For alternating and symmetric monodromy we prove a pullback theorem: the monodromy group of $\varphi\circ\beta$, for a Belyi-extending map $\varphi$, detects exactly the largest right factor of $\varphi$ along which the dessin is a pullback. With an Euler-characteristic bound on pullback structures, it shows that the orders of these groups, for maps satisfying a mild hypothesis, separate no orbits that the standard invariants leave together, in genus zero and in sixteen passports of genus one or two. Lifting invariants of Schur covers, Ellenberg's braid invariant and Hurwitz curves of four-point covers then separate the orbits of $81$ of the $88$ passports, including both examples singled out by Musty; one splitting comes from a mod-$3$ braid image $\mathrm{PSU}(3,3){:}C_4$ inside $\mathrm{Sp}_6(\mathbb F_3)$. For the fourteen passports left before Hurwitz curves, counting lifts to finite extensions of the monodromy group gives nothing beyond the refined passport and the Schur lifting invariant, but the orbits always differ in their reduction at $5$ or $7$; in one passport we find the bad reduction at $7$ of each orbit with Wewers' special $G$-maps.
\end{abstract}

\end{frontmatter}

\section{Introduction}

\subsection{Overview}
This paper is about the following question: when a passport of dessins d'enfants contains several Galois orbits, what separates them?

A \emph{dessin d'enfant} $D=(X,\beta)$ is a compact Riemann surface $X$ together with a finite cover $\beta:X\to\Pone$ branched only above $0$, $1$ and $\infty$. Equivalently, it is a transitive pair of permutations $(\sigma_0,\sigma_1)$ in $S_d$, up to simultaneous conjugation (\S\ref{sec:conventions}). By Riemann's existence theorem and a theorem of Weil, $X$ and $\beta$ can be defined over $\overline\Q$. So $\GQ$ acts on dessins by acting on the coefficients of their equations, and by Belyi's theorem this action is faithful. Grothendieck's \emph{Esquisse d'un Programme} \cite{Grothendieck,Schneps} proposed studying $\GQ$ through this action. Two problems have been central since then: computing $\beta$ from the permutations, and finding combinatorial invariants that separate Galois orbits \cite{Schneps,Ellenberg}. The second is the subject of this paper.

The \emph{passport} of a dessin, that is, its monodromy group together with the three cycle types, is $\GQ$-stable, but it rarely determines a single Galois orbit. Since a dessin is given entirely by combinatorial data, it is reasonable to look for combinatorial reasons for the splitting. At ICERM in August 2025, Musty presented drawings of all genus-zero dessins in the L-functions and Modular Forms Database (LMFDB) \cite{LMFDB} and asked \cite[slide ``Motivating future questions'']{MustyTalk}:
\begin{quote}
\emph{Is there topological or combinatorial data that can tell us when a passport splits into multiple Galois orbits? \ldots\ For every passport in the LMFDB with multiple Galois orbits, can we give an explicit reason for that splitting?}
\end{quote}
The slides single out two passports: \pass{9T34-6.1.1.1\_5.2.2\_6.1.1.1} (four dessins in two orbits) and \pass{7T6-5.1.1\_4.2.1\_3.2.2}.

We take up the second question for the database of Musty, Schiavone, Sijsling and Voight \cite{MustyDatabase,BelyiDB}. We test the invariants available in the literature on all of its split passports, prove what each family of invariants can and cannot detect, and, for the passports on which all of them fail, find out how the orbits differ arithmetically.

\subsection{Main results}
Several invariants are classical. Galois conjugation commutes with the Möbius transformations permuting $\{0,1,\infty\}$, complex conjugation permutes the Galois orbits, and Galois conjugation preserves the automorphism group and the refined passport (\S\ref{sec:conventions}). More generally, if $\varphi\in\Q(z)$ is a \emph{Belyi-extending map}, i.e., a Belyi map with $\varphi(\{0,1,\infty\})\subseteq\{0,1,\infty\}$, then the monodromy group of $\varphi\circ\beta$ is a Galois invariant of $D$ (Ellenberg \cite{Ellenberg}, Wood \cite[Prop.~3.2]{WoodBelyi}). The cartographic groups are the case of Galois $\varphi$. Our first result says what these invariants detect when the monodromy group is alternating or symmetric.

\begin{introthm}[Theorems~\ref{thm:linking} and~\ref{thm:pullback}]\label{ithm:pullback}
Let $D$ be a dessin with monodromy group $G\in\{A_d,S_d\}$, where $d\ge5$ and $d\ne6$. Let $\varphi$ be a Belyi-extending map with monodromy group $\Gamma$, and suppose that $G$ is not a quotient of a point stabiliser of $\Gamma$. Then
\[
|\Mon(\varphi\circ\beta)|=|\Gamma|\cdot|A_d|^{c}\cdot2^{s},
\]
where $s$ depends only on the passport of $D$, and $c=[\Gamma:N(D)]$ for a subgroup $N(D)$ determined by the largest right factor $\psi$ of $\varphi$ such that $D\cong\psi^*E$ for some dessin $E$.
\end{introthm}

For Galois $\varphi$, including all cartographic groups, $N(D)=\operatorname{Deck}(\varphi)\cap\Stab(D)$, where $\Stab(D)$ is the Möbius stabiliser of $D$ (Corollary~\ref{cor:galois-phi}). Otherwise a branch point of $E$ must be absorbed by the pullback (Corollary~\ref{cor:orbifold}), and for orbifold coverings this means a non-normal inclusion of triangle groups from Singerman's list (Table~\ref{tab:singerman}).

We then test these and other invariants on every split passport of the database. A passport is \emph{explained} if all its orbits are separated by Galois invariants computable from the permutation triples. The \emph{standard invariants} of \S\ref{sec:census} (refined passports, automorphism groups, Möbius stabilisers, cartographic groups, $72$ composites with Belyi-extending maps and block quotients) explain $55$ of the $88$ passports with reliable orbit data. A library of $983$ Belyi-extending maps over $\Q$ and Galois-stable realisations of Singerman's inclusions explain $3$ more (\S\ref{sec:library}), Ellenberg's symplectic braid invariant $1$ (\S\ref{sec:braid}), and lifting invariants of Schur covers $15$ (\S\ref{sec:liftinv}). Among them, the benchmark passport \pass{9T34-6.1.1.1\_5.2.2\_6.1.1.1} is explained by the involution $z\mapsto1/z$ (Theorem~\ref{thm:benchmark}), and Musty's \pass{7T6-5.1.1\_4.2.1\_3.2.2} by the lifting invariant for the triple cover $3{\cdot}A_7$ (Proposition~\ref{prop:musty}). For the genus-zero passports that the standard invariants leave unexplained, Theorem~\ref{ithm:pullback} leaves little room.

\begin{introthm}[Theorem~\ref{thm:impossible}]\label{ithm:impossible}
Let $P$ be one of the eleven genus-zero passports that the standard invariants leave unexplained, or one of the sixteen passports of genus $1$ or $2$ of Theorem~\ref{thm:enumeration}\textup{(d)} other than \pass{7T7-5.2\_5.2\_3.3.1}. Then for every dessin $D$ in $P$ and every Belyi-extending map $\varphi$ satisfying hypothesis \textup{(H)} of \S\ref{sec:linking}, the order of $\Mon(\varphi\circ\beta)$ depends only on the passport and the Möbius stabiliser of $D$, and when that stabiliser is trivial, so does the group itself up to conjugacy. In particular these orders do not separate the orbits of $P$ that the standard invariants leave together.
\end{introthm}

After these methods, $74$ of the $88$ passports are explained, and fourteen remain (Table~\ref{tab:fourteen}). In all of them the monodromy group is $A_d$ or $S_d$ with $7\le d\le9$, so $5$ and $7$ divide $|G|$ exactly once. Our last two results concern these passports. The first shows that a large class of group-theoretic constructions cannot separate them.

\begin{introthm}[Theorem~\ref{thm:extensions} and Corollary~\ref{cor:invisible}]\label{ithm:extensions}
Let $G$ be a finite group and $E\to G$ a surjection of finite groups. For a dessin with monodromy group $G$, the numbers of lifts of its monodromy to $E$, together with their local classes and images, are determined by the refined passport and the Schur lifting invariant, taken modulo the subgroup $K_{\mathrm{loc}}$ generated by the commutators of lifts of the local monodromies with lifts of their centralisers.
\end{introthm}

\begin{introthm}[Propositions~\ref{prop:padic}, \ref{prop:row12}, \ref{prop:posgenus} and~\ref{prop:row1at7}]\label{ithm:reduction}
In each of the fourteen passports, the orbits that no invariant separates differ in their reduction at $5$ or at $7$: in the reduction of the dessins, or, for some passports of positive genus, in the reduction of their curves. For the passport \pass{8T50-5.2.1\_5.2.1\_3.3.1.1}, Wewers' theory of special $G$-maps determines the stable reduction at $7$ of each dessin with bad reduction.
\end{introthm}

Half of the fourteen have a combinatorial explanation after all. Splitting a branch point of a dessin gives a Nielsen class of four-point covers whose Hurwitz curve is defined over $\Q$, and the components of this curve on which the cusps of the dessin lie give a Galois invariant. In rows $1$ and $9$--$14$ of Table~\ref{tab:fourteen} the cusps of the two remaining orbits lie on different components, or meet them differently (Proposition~\ref{prop:hurwitz}). So $81$ of the $88$ passports are explained: $55$ by the standard invariants, $19$ more by the methods of \S\S\ref{sec:library}--\ref{sec:liftinv}, and $7$ more by Hurwitz curves.
The seven that remain, rows $2$ to $8$ of Table~\ref{tab:fourteen}, have genus $0$ and $G=A_9$ or $S_9$. All their dessins have trivial Möbius stabiliser, so by Theorem~\ref{ithm:impossible} not only the orders but the groups $\Mon(\varphi\circ\beta)$ themselves are constant on these passports. Their orbits differ in their reduction at $5$ or $7$ (Theorem~\ref{ithm:reduction}), and we know no way to read this from the triples (Question~\ref{prob:goodreduction}).

Two further results concern single passports. Among the passports that the standard invariants leave unexplained, Ellenberg's braid invariant separates exactly one, \pass{8T50-4.3.1\_4.3.1\_3.3.1.1}: on one orbit its mod-$3$ image is $\mathrm{PSU}(3,3){:}C_4$ rather than $\mathrm{Sp}_6(\mathbb F_3)$ (Proposition~\ref{prop:psu}). This is an instance of the phenomenon asked for in Ellenberg's Problem~2, and we explain the small image as a mod-$3$ self-twist (\S\ref{sec:selftwist}). And the joint lifting invariant gives a new proof of Zapponi's theorem on the trees of Kotchetkov's conjecture (Theorem~\ref{thm:fivepetal}); these trees have degree at least $15$, outside the database.

Our main techniques are of three kinds. The first is the description of the monodromy group of a composite $\varphi\circ\beta$ through the sheets of $\varphi$ (\S\ref{sec:linking}), combined with the orbifold Euler characteristic, which bounds the possible pullback structures of a dessin (Lemma~\ref{lem:deficit}). The second is character theory: the number of lifts of a dessin to an extension of its monodromy group, with prescribed local classes, is a character sum (Theorem~\ref{thm:extensions}). This sum gives the lifting invariants of Schur covers that explain fifteen passports, and it shows that the numbers of lifts to larger extensions give nothing new. The third is reduction at a prime $p$ dividing $|G|$ exactly once, where Raynaud and Wewers \cite{Raynaud,Wewers} describe the stable reduction of three-point covers. We read the reduction of each orbit from its Belyi maps, and explain it by this theory where we can: the passport determines the possible shapes of the bad reduction (Proposition~\ref{prop:skeleton}), and for one passport Wewers' count of lifts decides which orbit has which shape (Proposition~\ref{prop:row1at7}).

\subsection{Relation to earlier work}
Belyi-extending maps and their monodromy groups as Galois invariants are due to Wood \cite{WoodBelyi}, following Ellenberg \cite{Ellenberg}, and the wreath-product bound for composites is in Bond \cite{Bond}. The group theory in the proof of Theorem~\ref{thm:linking}, that such a subgroup of a wreath product meets $T^m$ in a product of diagonals, is due to König, Neftin and Rosenberg \cite[Prop.~3.3]{KNR}, following König and Neftin; they state it for subgroups of $U\wr V$ with $\operatorname{soc}(U)$ nonabelian and minimal normal, and apply it to polynomial compositions with alternating or symmetric monodromy, as do Behajaina, König and Neftin \cite{BKN}. What is new here is the identification of the diagonal partition with pullbacks along right factors of $\varphi$ (Theorem~\ref{thm:pullback}), the Euler-characteristic bound that makes the possible pullback structures of a passport finite and computable (Lemma~\ref{lem:deficit}), and the resulting limits on what these invariants can detect (Theorem~\ref{ithm:impossible}). We have not found Theorem~\ref{ithm:pullback} in the literature, even for cartographic groups. Jagadeesan's square-root invariant \cite{Jagadeesan} also uses a degree-$2$ map over $\Q$. Hoshino \cite{Hoshino} computes the Belyi maps realising Singerman's non-normal inclusions, and Girondo, Torres-Teigell and Wolfart \cite{GTTW} study the fields of moduli of the uniform dessins arising from such inclusions. Van Hoeij and Vid\=unas \cite{vHV} classify pullbacks of hyperbolic hypergeometric equations to Heun equations, and Vid\=unas and He \cite{VidunasHe} study composite genus-one Belyi maps.

For lifting invariants of Hurwitz spaces see Fried \cite{FriedAlt} for alternating groups, Wood \cite{Wood} for the Galois action, and Seguin \cite{Seguin} for fields of definition of components; our joint lifting invariant is Wood's, written for the refined passport. The character-theoretic mechanism of Theorem~\ref{ithm:extensions} is Turaev's formula for lifts over closed surfaces \cite{Turaev}. What we add is its version for the thrice-punctured sphere with prescribed local classes, and the consequence that the numbers of lifts to any finite extension of the monodromy group, with prescribed local classes and images, see no more than the Schur lifting invariant modulo $K_{\mathrm{loc}}$. Zapponi \cite{Zapponi} proved a generalisation of Kotchetkov's conjecture by means of ribbon graphs and Strebel differentials; Theorem~\ref{thm:fivepetal} is a new proof of the case of trees with one central vertex, not a new result.

Reduction of three-point covers at a prime dividing $|G|$ exactly once goes back to Raynaud and Wewers \cite{Raynaud,Wewers}, with further results by Bouw and Wewers \cite{BouwWewers}, Selander \cite{Selander} and Obus \cite{Obus}; Song, Wen and Zhang \cite{SWZ} use Wewers' lifting theorem to solve the Hurwitz existence problem in prime degree. Our contribution there is the explicit special $G$-maps, tail covers and gluing for one passport (Proposition~\ref{prop:row1at7}), with Selander's correction of Wewers' count. On the monodromy side, Hall \cite{Hall} and Achter and Pries \cite{AchterPries} prove big monodromy for hyperelliptic families containing a transvection, and A'Campo \cite{ACampo} for the universal family; Dettweiler and Reiter \cite{DettweilerReiter} and Katz \cite{KatzRLS} supply the middle convolution. Ellenberg's Example~5.9 computes his braid invariant for one dessin; we found no later computation of it, and no answer to his Problem~2. Galois orbits within a passport are not addressed in \cite{MustyDatabase}, beyond noting that many passports split. Guillemot and Voight \cite{GuillemotVoight} have certified the monodromy triples of the Belyi maps in the LMFDB; we use their results as a data check in \S\ref{sec:census}.

\subsection{Organisation}
Section~\ref{sec:conventions} fixes conventions and recalls the operations compatible with the Galois action. Section~\ref{sec:linking} proves Theorem~\ref{ithm:pullback}. Section~\ref{sec:benchmark} treats Musty's benchmark passport, with exact Belyi maps, and Section~\ref{sec:census} gives the census with the standard invariants. Section~\ref{sec:library} adds further Belyi-extending maps and proves Theorem~\ref{ithm:impossible}. Section~\ref{sec:braid} computes Ellenberg's braid invariant as a middle convolution and explains its exceptional images. Section~\ref{sec:liftinv} introduces the joint lifting invariant and applies it to the census and to Zapponi's trees. Section~\ref{sec:fourteen} treats the fourteen remaining passports: Theorem~\ref{ithm:extensions}, Hurwitz curves, and reduction at $5$ and $7$ (Theorem~\ref{ithm:reduction}). Section~\ref{sec:open} collects questions, and \ref{app:validation} lists the checks of the numerical computations.

\subsection{Notation and conventions}
Throughout, $\GQ=\Gal(\overline\Q/\Q)$. A dessin $D=(X,\beta)$ of degree $d$ has monodromy $(\sigma_0,\sigma_1,\sigma_\infty)$ with $\sigma_0\sigma_1\sigma_\infty=1$, and monodromy group $G=\Mon(D)\le S_d$; the precise conventions are in \S\ref{sec:conventions}. Passports are named by their BelyiDB labels, which give the transitive group and the three cycle types; for instance \pass{9T34-6.1.1.1\_5.2.2\_6.1.1.1} has $G=S_9$ (the transitive group $9T34$) and cycle types $6.1.1.1$, $5.2.2$ and $6.1.1.1$. A passport is \emph{split} if it contains more than one Galois orbit.

\paragraph{Computations} We distinguish three kinds of evidence. The first is exact computation on specified input, in Sage and GAP. The second is numerical input, such as monodromy words from path tracking, which is proved correct where the census depends on it: the wreath recursions of the Belyi-extending maps pass an exact test (Lemma~\ref{lem:peripheral}). Otherwise it is checked by independent computations, for instance the braid invariant against its exact computation as a middle convolution (\ref{app:validation}). The third is the database of Belyi maps. The census uses it only through its Galois orbits, and for the $88$ passports we prove that the stored orbits are the Galois orbits: the database lists every dessin of each passport, every stored map is a Belyi map, and the orbits are identified by exact invariants of the stored Belyi pairs or, in seven passports, by certified monodromy computations (\S\ref{sec:census}, Data check). For the reduction at $5$ and $7$ in \S\ref{sec:fourteen} we use the stored maps themselves. The accompanying archive \url{https://github.com/V-k-h/separating-galois-orbits} contains the code (\texttt{code/}), cached data (\texttt{data/}), a \texttt{Makefile} and a list of the script behind each computational statement; all computations run under SageMath~10.5, using GAP through \texttt{libgap}, from the BelyiDB repository \cite{BelyiDB} at commit \texttt{aa663d2}.

\section{Conventions and the operations that commute with Galois}\label{sec:conventions}

This section fixes conventions and collects the operations and invariants compatible with the action of $\GQ$ on dessins: Möbius transformations, complex conjugation (which permutes the Galois orbits but does not commute with $\GQ$), Belyi-extending maps, refined passports, and lifting invariants of double covers. Most of it is classical; we give proofs where we need a precise form.

\subsection{Monodromy conventions}
Fix the base point $b=\tfrac12$ of $U=\Pone\setminus\{0,1,\infty\}$. Let $\gamma_0$ be the circle $|t|=\tfrac12$ and $\gamma_1$ the circle $|t-1|=\tfrac12$, both traversed counterclockwise from $b$, and put $\gamma_\infty=(\gamma_0\gamma_1)^{-1}$. Permutations act \emph{on the right}: $x^{\sigma\tau}=(x^\sigma)^\tau$. A degree-$d$ dessin $D=(X,\beta)$ gives a transitive pair $(\sigma_0,\sigma_1)$ on the fibre $\beta^{-1}(b)$ by path lifting, with
\begin{equation}\label{eq:triple}
\sigma_0\sigma_1\sigma_\infty=1,\qquad \sigma_\infty:=(\sigma_0\sigma_1)^{-1},
\end{equation}
well defined up to simultaneous conjugation. Write $G=\Mon(D)=\langle\sigma_0,\sigma_1\rangle$, $\lambda_x$ for the cycle type of $\sigma_x$ and $c(\sigma)$ for the number of cycles of $\sigma$. Riemann--Hurwitz reads $2-2g(X)=c(\sigma_0)+c(\sigma_1)+c(\sigma_\infty)-d$, and $\Aut(D)$ is the centraliser of $G$ in $S_d$. The \emph{passport} of $D$ is $(G\le S_d\text{ up to conjugacy};\lambda_0,\lambda_1,\lambda_\infty)$.

\begin{remark}[Database conventions]\label{rem:db}
In BelyiDB and the LMFDB, triples are stored as image lists with $\sigma_\infty\sigma_1\sigma_0=1$ in Magma's right-action product. We checked this on all 5136 stored triples. Our convention is recovered by $(\sigma_0,\sigma_1)\mapsto(\sigma_0^{-1},\sigma_1^{-1})$. In any case the two conventions differ at most by complex conjugation (Lemma~\ref{lem:mobius}(c)), which preserves Galois orbits. Galois-orbit statements are therefore insensitive to this choice.
\end{remark}

\subsection{Belyi-extending maps and wreath recursions}
\begin{definition}[Wood \cite{WoodBelyi}]
A \emph{Belyi-extending map} is a rational function $\varphi\in\Q(z)$ that is a Belyi map and satisfies $\varphi(\{0,1,\infty\})\subseteq\{0,1,\infty\}$.
\end{definition}
For such $\varphi$ and any Belyi map $\beta$, the composite $\varphi\circ\beta$ is again a Belyi map. Since $\varphi$ has rational coefficients, $(\varphi\circ\beta)^\tau=\varphi\circ\beta^\tau$ for every $\tau\in\GQ$. This gives Ellenberg's and Wood's observation:

\begin{proposition}[Ellenberg \cite{Ellenberg}, Wood {\cite[Prop.~3.2]{WoodBelyi}}]\label{prop:equivariant}
$D\mapsto\varphi(D):=\varphi\circ\beta$ is $\GQ$-equivariant. Hence $I\circ\varphi$ is a Galois invariant whenever $I$ is, and in particular $M_\varphi(D):=\Mon(\varphi\circ\beta)$, up to conjugacy in $S_{d\deg\varphi}$, is a Galois invariant.
\end{proposition}

The monodromy of $\varphi\circ\beta$ can be computed from that of $\beta$ by a \emph{wreath recursion}. Let $m=\deg\varphi$, let $y_1,\dots,y_m$ be the points of $\varphi^{-1}(b)$, and choose paths $\pi_j$ in $U$ from $b$ to $y_j$. The inclusion $V=\varphi^{-1}(U)\subseteq U$ holds because $\varphi^{-1}(U)$ avoids $\{0,1,\infty\}$. For $i\in\{0,1\}$, the lift of $\gamma_i$ through $\varphi$ starting at $y_j$ ends at some $y_{j^{\gamma_i}}$. Put
\[
w_{i,j}=[\pi_j\cdot\widetilde{\gamma_i}_{(j)}\cdot\pi_{j^{\gamma_i}}^{-1}]\in\pi_1(U,b)=\langle\gamma_0,\gamma_1\rangle .
\]
\begin{lemma}\label{lem:wreath}
Let $\rho$ be the monodromy of $\beta$, so that $\rho(\gamma_i)=\sigma_i$. On $\{1,\dots,m\}\times\beta^{-1}(b)$ the monodromy of $\varphi\circ\beta$ is
$(j,x)\mapsto\bigl(j^{\gamma_i},\,x^{\rho(w_{i,j})}\bigr)$.
\end{lemma}
\begin{proof}
Identify $\beta^{-1}(y_j)$ with $\beta^{-1}(b)$ by lifting $\pi_j$. A lift of $\gamma_i$ through $\varphi\circ\beta$ is a lift through $\beta$ of the lift $\widetilde{\gamma_i}_{(j)}$ through $\varphi$. Transporting back along $\pi_{j^{\gamma_i}}$ gives the stated formula.
\end{proof}
We compute the words $w_{i,j}$ numerically by adaptive path tracking, accepting a step only if every root moves less than a fifth of the minimal root separation. The homotopy class of a loop is read off from its signed crossings with the cuts $\{-iy:y>0\}$ and $\{1-iy:y>0\}$, whose complement in $\C\setminus\{0,1\}$ is simply connected and contains $b$; $\gamma_0$ and $\gamma_1$ cross the respective cuts once from left to right. The result is then proved correct by an exact test. Changing the paths $\pi_j$ replaces $w_{i,j}$ by $h_jw_{i,j}h_{j^{\gamma_i}}^{-1}$ for some $h_j\in\pi_1(U,b)$, and renumbering the $y_j$ permutes the indices. By Lemma~\ref{lem:wreath} both changes conjugate the monodromy of $\varphi\circ\beta$ by a permutation, so they change no composite dessin. We call two recursions \emph{equivalent} if they differ by such changes.

\begin{lemma}\label{lem:peripheral}
Let $\varphi$ be Belyi-extending, let $p_0,p_1$ be its monodromy on $\varphi^{-1}(b)$, and let $w_{i,j}\in\pi_1(U,b)$ be words. The cycles of $p_0$, $p_1$ and $p_0p_1$ correspond to the points of $\varphi^{-1}\{0,1,\infty\}$. Give the cycle $(j_1,\dots,j_k)$ of $p_0$ the \emph{peripheral word} $w_{0,j_1}\cdots w_{0,j_k}$, likewise for $p_1$, and give a cycle of $p_0p_1$ the inverse of the product of the words $w_{0,j}w_{1,j^{\gamma_0}}$ along it. If the peripheral words of the points other than $0,1,\infty$ are trivial, and those of $0,1,\infty$ are conjugate to $\gamma_0$, $\gamma_1$ and $(\gamma_0\gamma_1)^{-1}$, then $(p_i,w_{i,j})$ is equivalent to the wreath recursion of $\varphi$.
\end{lemma}
\begin{proof}
$V$ retracts onto the graph $\Gamma$ with vertices $1,\dots,m$ and an edge from $j$ to $j^{\gamma_i}$ for each $i$ and $j$, and the loops of $\Gamma$ around the cycles above are the loops of $V$ around the points of $\varphi^{-1}\{0,1,\infty\}$. Labelling the edges by the $w_{i,j}$ gives a homomorphism $\psi:\pi_1(\Gamma,1)\to\pi_1(U,b)$, and the geometric words give the homomorphism $\psi_0$ induced by $V\subseteq U$, followed by transport along $\pi_1$. Filling in the points other than $0,1,\infty$ turns $V$ into $U$, so the kernel of $\psi_0$ is normally generated by their loops. Since $\psi$ maps these loops to $1$ and $\psi_0$ is onto, $\psi=h\circ\psi_0$ for an endomorphism $h$ of $\pi_1(U,b)=\langle\gamma_0,\gamma_1\rangle$ with $h(\gamma_0)\sim\gamma_0$, $h(\gamma_1)\sim\gamma_1$ and $h(\gamma_0\gamma_1)\sim\gamma_0\gamma_1$. Such an $h$ is inner. Indeed, after conjugation $h(\gamma_0)=\gamma_0$ and $h(\gamma_1)=v\gamma_1v^{-1}$; write $v=\gamma_0^kv'\gamma_1^l$ with $v'$ reduced, neither beginning with $\gamma_0^{\pm1}$ nor ending with $\gamma_1^{\pm1}$. Then $h(\gamma_0\gamma_1)$ is conjugate to $\gamma_0v'\gamma_1v'^{-1}$, which is cyclically reduced of length $2+2|v'|$; so $v'=1$ and $h$ is conjugation by $\gamma_0^k$. Finally, two labellings of the edges of $\Gamma$ that give the same homomorphism up to an inner automorphism differ by a choice of elements $h_j$ at the vertices.
\end{proof}

We check the hypotheses of Lemma~\ref{lem:peripheral} exactly for every recursion we use: those of the $18$ maps of Table~\ref{tab:maps}, of the $983$ library maps of \S\ref{sec:library} and of the $48$ Singerman realisations (\texttt{code/biset\_certificate.py}). The permutations $p_i$ and the positions of $0,1,\infty$ are determined exactly. For a map over $\Q$, the cycle types are read off the factorisation of its numerator, its denominator and their difference. The real points of a dessin defined over $\mathbb R$ lie on a circle, which an involution $r$ with $rp_ir=p_i^{-1}$ determines; among the dessins with these cycle types exactly one has, for some $r$, its special points in the order of the real roots, and this fixes $0,1,\infty$ up to automorphism. For a Singerman realisation, the base dessin is the only one in its passport and $0,1,\infty$ are its cone points. As an independent check we repeated the tracking in ball arithmetic, with Krawczyk's test on every step, and compared the recursions with direct path lifting of $\varphi\circ\beta$ (\ref{app:validation}).

\begin{table}[ht]\centering\footnotesize
\begin{tabular}{lll}
\toprule
name & $\varphi(z)$ & remarks\\\midrule
$1,\theta,\iota,\kappa,\rho,\rho^2$ & $z,\ 1-z,\ 1/z,\ z/(z-1),\ 1/(1-z),\ (z-1)/z$ & $\Aut(\Pone,\{0,1,\infty\})\cong S_3$\\
$\mu_2,\mu_3$ & $z^2,\ z^3$ & Galois\\
$\alpha=B_{1,1}$ & $4z(1-z)$ & Galois; cartographic group\\
$B_{2,1},B_{3,1},B_{2,2}$ & $\frac{(a+b)^{a+b}}{a^ab^b}z^a(1-z)^b$ & Belyi polynomials\\
$W_2,W_3,W_4,W_5$ & $-2z^3+3z^2,\ \frac{z^3+3z^2}{4},\ \frac{27z^2(z-1)}{(3z-1)^3},\ \frac{z^2(z-1)}{(z-4/3)^3}$ & Wood \cite[\S4]{WoodBelyi}\\
$\nu_2$ & $(z^2+1)^2/(z^2-1)^2$ & Galois\\
$\xi$ & $\frac{27z^2(z-1)^2}{4(z^2-z+1)^3}$ & Galois, quotient by $S_3$\\
\bottomrule
\end{tabular}
\caption{Belyi-extending maps used in this paper.}\label{tab:maps}
\end{table}

\subsection{The Möbius group and complex conjugation}
\begin{lemma}\label{lem:mobius}
\leavevmode
\begin{enumerate}[label=(\alph*)]
\item With the conventions above, the six Möbius transformations permuting $\{0,1,\infty\}$ act on pairs as follows:
\[
\theta:(\sigma_0,\sigma_1)\mapsto(\sigma_1,\sigma_0),\quad
\iota:(\sigma_0,\sigma_1)\mapsto(\sigma_\infty,\sigma_1),\quad
\kappa:(\sigma_0,\sigma_1)\mapsto(\sigma_0,\sigma_0^{-1}\sigma_1^{-1}),
\]
\[
\rho:(\sigma_0,\sigma_1)\mapsto(\sigma_0^{-1}\sigma_1^{-1},\sigma_0),\qquad
\rho^2:(\sigma_0,\sigma_1)\mapsto(\sigma_1,\sigma_\infty).
\]
\item These actions commute with $\GQ$.
\item Complex conjugation $c\in\GQ$ acts by $(\sigma_0,\sigma_1)\mapsto(\sigma_0^{-1},\sigma_1^{-1})$, which is the mirror image of the dessin.
\item (cf.\ Jones--Streit \cite{JonesStreit}) Let $\Stab(D)=\{h\in S_3:\ h(D)\cong D\}$ be the \emph{Möbius stabiliser} of a dessin $D$. Then $\Stab(D^\tau)=\Stab(D)$ for all $\tau\in\GQ$. More generally, the partition of $S_3$ according to the isomorphism class of $h(D)$ is a Galois invariant.
\end{enumerate}
\end{lemma}
\begin{proof}
(a) is Lemma~\ref{lem:wreath} with $m=1$. The words are $w(\gamma_0)=\gamma_1^{-1}\gamma_0^{-1}$ and $w(\gamma_1)=\gamma_1$ for $\iota$, and similarly for the others (\texttt{data/wreath\_recursions.json}). For $\iota$ this can also be verified directly: the lift of $\gamma_0$ under $1/t$ is the clockwise circle of radius~2, which crosses the cut from $1$ and then the cut from $0$ from right to left. (b) is Proposition~\ref{prop:equivariant}. (c) Conjugation fixes $b$ and reverses the orientation of $\gamma_0$ and $\gamma_1$. (d) By (b), $h(D^\tau)=h(D)^\tau$, so $h(D)\cong h'(D)$ if and only if $h(D^\tau)\cong h'(D^\tau)$.
\end{proof}
Complex conjugation, by contrast, does \emph{not} give a per-dessin invariant: $D\cong\overline D$ is not preserved by $\GQ$ in general. What it gives is an orbit invariant. For an orbit $O$ with field of moduli $K$, the number of $D\in O$ with $D\cong\overline D$ equals the number of real places of $K$. This is the ``real'' column of Table~\ref{tab:census}.

\subsection{Refined passports and lifting invariants}
\begin{proposition}[Branch cycle lemma \cite{Fried,Ellenberg}]\label{prop:refined}
Let $N$ be the exponent of $G$ and $C_x$ the $G$-conjugacy class of $\sigma_x$. Then the orbit of $(C_0,C_1,C_\infty)$ under simultaneous powering by $k\in(\Z/N)^\times$ and conjugation by $N_{S_d}(G)$ is a Galois invariant: the \emph{rational refined passport}.
\end{proposition}
For $G=S_d$ the classes are cycle types, so this adds nothing to the passport. For $G=A_d$, a class of $S_d$ splits into two $A_d$-classes exactly when its parts are distinct and odd. We label the two halves by $\epsilon(x)=\sgn(g)$, where $x=g^{-1}rg$ and $r$ is a fixed reference element. This label is well defined because the centraliser of $r$ consists of even permutations. For other groups we enumerate $G$.

\begin{remark}[Lifting invariants of double covers]\label{rem:lifting}
Let $1\to\Z/2\to\widetilde S_d\to S_d\to1$ be either non-split double cover, and let $L(D)\subseteq\Z/2$ be the lifting invariant of Fried, Serre and Ellenberg \cite[\S3]{Ellenberg}, the set of products $\hat\sigma_0\hat\sigma_1\hat\sigma_\infty$ of admissible lifts. If some $\sigma_x$ lies in a class that does not split in $\widetilde S_d$, its admissible lifts form its whole preimage $\{\hat\sigma_x,z\hat\sigma_x\}$, so $L(D)=\Z/2$ for every $D$ in the passport and the invariant carries no information. By Schur's theorem \cite{Schur,HoffmanHumphreys}, a class with cycle type $\lambda$ splits iff either $\lambda$ has only odd parts (even permutations) or $\lambda$ has distinct parts and the permutation is odd. In the Ellenberg--Venkatesh--Westerland formalism \cite{EVW,Wood}, the lifting invariant takes values in the quotient $H_2(G,c)$ of the Schur multiplier by the commutators $[\hat g,\hat h]$ of lifts of commuting pairs with $g\in c$. For instance, for $G=S_9$ and $c\ni(1\,2\,3\,4\,5\,6)$ the commuting odd permutations $(1\,2\,3\,4\,5\,6)$ and $(7\,8)$ have anticommuting lifts, so $H_2(S_9,c)=0$.
\end{remark}

\section{Belyi-extending invariants for alternating and symmetric monodromy}\label{sec:linking}

In this section we prove Theorems~\ref{thm:linking} and~\ref{thm:pullback} (Theorem~\ref{ithm:pullback}), which say what Belyi-extending invariants detect when the monodromy group is alternating or symmetric, and we relate the exceptional cases to Singerman's inclusions of triangle groups.

\subsection{Set-up}
Let $\varphi$ be Belyi-extending of degree $m$, with monodromy group $\Gamma=\Mon(\varphi)\le S_m$ and point stabiliser $\Gamma_1$. Write $U_t=\Pone\setminus\{0,1,\infty\}$ for the target of $\varphi$ and $U_s$ for the same curve viewed as its source, where $D$ lives. Let $W^\circ\to U_t$ be the Galois closure of the cover $V=\varphi^{-1}(U_t)\to U_t$, with group $\Gamma$; it extends to a branched cover $\overline W\to\Pone$. Then $K_\varphi:=\pi_1(W^\circ)=\ker(\pi_1(U_t,b)\to\Gamma)$ is normal in $\pi_1(U_t,b)$. Let $f:W^\circ\to W^\circ/\Gamma_1=V\subseteq U_s$ be the quotient map followed by the inclusion. The sheet maps $W^\circ\to U_s$ are $f\circ\gamma$ for $\gamma\in\Gamma$; they are indexed by the cosets $\Gamma_1\gamma$, because $f\circ\delta=f$ for $\delta\in\Gamma_1$. For $k\in K_\varphi$ every lift closes up, and Lemma~\ref{lem:wreath} gives homomorphisms
\[
\psi_j:K_\varphi\to\pi_1(U_s,b),\qquad k\mapsto w_{k,j}\quad(j=1,\dots,m),
\]
with $\rho\circ\psi_j$ the monodromy of the pullback cover $(f\circ\gamma_j)^*D$ of $W^\circ$. In general $\psi_j$ is not surjective. Its image is $i_*f_*\pi_1(W^\circ)$, which is normal in $\pi_1(U_s)$ with quotient a quotient of $\pi_1(V)/\pi_1(W^\circ)\cong\Gamma_1$. Hence $G_j:=\rho\psi_j(K_\varphi)$ is normal in $G$, and $G/G_j$ is a quotient of $\Gamma_1$. We assume:

\medskip
\noindent\textbf{(H)} $G\in\{A_d,S_d\}$ with $d\ge5$ and $d\ne6$, and $G$ is not a quotient of $\Gamma_1$. The last condition is automatic if $|\Gamma_1|<|A_d|$, for instance if $m\le d$, and in particular for every map used in this paper.
\medskip

\noindent Under (H), $G_j\neq1$ is a nontrivial normal subgroup of $G$, so $G_j\supseteq A_d$. Its centraliser in $S_d$ is therefore trivial.

\begin{remark}[A weaker hypothesis]\label{rem:Hprime}
The proofs below use (H) only through $G_j\ne1$, so they hold verbatim under the dessin-dependent hypothesis
\smallskip

\noindent\textbf{(H$'$)} $G\in\{A_d,S_d\}$ with $d\ge5$ and $d\ne6$, and $G_j\ne1$.
\smallskip

\noindent The sheet maps differ by deck transformations of $W^\circ$, so the $G_j$ are conjugate in $G$, and $G_j=1$ for one $j$ iff for all. Put $\Pi=\pi_1(V)$ and $N=\pi_1(W^\circ)\trianglelefteq\Pi$, so that $\Pi/N\cong\Gamma_1$, and let $L\le\Pi$ define the cover $D|_V$. The monodromy of $D|_V$ has kernel the core of $L$, and $N$ is normal, so $G_1=1$ iff $N\le L$:
\[
G_j=1\iff D|_V\ \text{is an intermediate cover of}\ W^\circ\to V,
\]
and then $M_\varphi(D)\cong\Gamma$ by Lemma~\ref{lem:wreath}. Condition (H) implies (H$'$) but is not necessary for it.
\end{remark}

\begin{example}[(H) fails while (H$'$) holds]\label{ex:Hprime}
Let $\beta(s)=7^7\,6^{-6}s^6(1-s)$, with cycle types $6.1$, $2.1^5$, $7$ over $0,1,\infty$ and monodromy $S_7$ (it is transitive of prime degree and contains a transposition). Let $D$ be its dessin and $\varphi=\beta^2$, a Belyi-extending map of degree $14$. Over the $u$-line, $t=u^2$, the covers $\beta=u$ and $\beta=-u$ have group $S_7$. Their sign characters are ramified over $\{0,1\}$ and $\{0,-1\}$, and their Galois closures have different branch loci, so by Goursat's lemma their compositum has group $S_7\times S_7$. Hence $\Gamma=S_7\wr C_2$ and $\Gamma_1\cong S_6\times S_7$, which has $S_7$ as a quotient: (H) fails. On the other hand, the inertia group of $\Gamma$ over $t=0$ has order $\operatorname{lcm}(12,2)=12=e_\varphi(0)$, so $\overline W\to\Pone_s$ is unramified over $s=0$, whereas $D$ has ramification index $6$ there. So $D|_V$ is not an intermediate cover. In fact $G_j=S_7$: a small loop about $s=0$ lies in $\pi_1(W^\circ)$ and maps to the odd permutation $\sigma_0$, and $G_j\trianglelefteq S_7$.
\end{example}

\subsection{The linking theorem}
\begin{theorem}[Linking theorem]\label{thm:linking}
Assume (H). Define $j\sim j'$ if $\rho\psi_j$ and $\rho\psi_{j'}$ are conjugate in $S_d$, i.e.\ if the sheet pullbacks of $D$ to $W^\circ$ are isomorphic covers, and let $c(D)$ be the number of $\sim$-classes. Then
\[
|M_\varphi(D)|=|\Gamma|\cdot|A_d|^{\,c(D)}\cdot|\Sigma_\varphi|,
\]
where $\Sigma_\varphi\le(\Z/2)^m$ is the image of $K_\varphi$ under $k\mapsto(\sgn\rho\psi_j(k))_j$. The group $\Sigma_\varphi$ depends only on $\varphi$ and on the signs of $\sigma_0,\sigma_1$, hence only on the passport; it is trivial if $G=A_d$.
\end{theorem}
\begin{proof}
By Lemma~\ref{lem:wreath}, $M_\varphi(D)$ maps onto $\Gamma$ with kernel $H=\{(\rho\psi_j(k))_j:k\in K_\varphi\}\le G^m$. Put $T=A_d$. The coordinate projections of $H$ are the groups $G_j\supseteq T$, so the projections of $[H,H]\subseteq H\cap T^m$ contain $[T,T]=T$. Thus $H\cap T^m$ is a subdirect product of $T^m$. Since $T$ is nonabelian simple, such a subdirect product is a product of full diagonals: there is a partition of $\{1,\dots,m\}$ such that, within each part, the coordinates are related by automorphisms of $T$ \cite[Lemma~4.3A]{DixonMortimer}. Hence $|H\cap T^m|=|T|^c$, where $c$ is the number of parts.

Coordinates $j,j'$ lie in the same part iff $\rho\psi_{j'}=\alpha\circ\rho\psi_j$ on $K'=\{k:\rho\psi_\ell(k)\in T\ \forall\ell\}$ for some $\alpha\in\Aut(T)$; for $d\ne6$, $\alpha$ is conjugation by an element of $S_d$. The relation extends from $K'$ to $K_\varphi$. For $k\in K_\varphi$ put $x=\rho\psi_{j'}(k)$ and $y=\rho\psi_j(k)$. Conjugation by $k$ preserves $K'$, so $x^{-1}\alpha(y)$ centralises $\rho\psi_{j'}(K')=T$ inside $S_d$ and is therefore trivial. Thus parts coincide with $\sim$-classes, and $c=c(D)$. Finally, $H/(H\cap T^m)$ is the image of $H$ under the coordinatewise sign map, which is $\Sigma_\varphi$.
\end{proof}

\subsection{Linking is pullback}
For a subgroup $\Gamma_1\le N\le\Gamma$, let $Z_N=\overline W/N$; it has genus $0$, being dominated by $\Pone$. The quotient map gives a factorisation
\[
\varphi=\varphi_N\circ\psi_N,\qquad \psi_N:\Pone\to Z_N\ \ (\deg\psi_N=[N:\Gamma_1]),
\]
and every factorisation of $\varphi$ arises this way. For a cover $E$ of an open subset of $Z_N$, write $\psi_N^*E$ for the normalised fibre product.

\begin{theorem}[Pullback theorem]\label{thm:pullback}
Assume (H) and let $F=f^*D$. Then:
\begin{enumerate}[label=(\roman*)]
\item $N(D):=\{\gamma\in\Gamma:\gamma^*F\cong F\}$ is a subgroup with $\Gamma_1\le N(D)\le\Gamma$, and the $\sim$-classes of Theorem~\ref{thm:linking} are the cosets $N(D)\gamma$, so $c(D)=[\Gamma:N(D)]$.
\item For $\Gamma_1\le N\le\Gamma$: $N\le N(D)$ iff $D\cong\psi_N^*E$ for some cover $E$ of $Z_N$. So $N(D)$ is the largest $N$ for which $D$ is a pullback along the right factor $\psi_N$ of $\varphi$.
\end{enumerate}
\end{theorem}
\begin{proof}
(i) $N(D)$ is the stabiliser of the isomorphism class of $F$ under the action of $\Gamma$ on covers of $W^\circ$ by pullback. It contains $\Gamma_1$ because $f\circ\delta=f$ for $\delta\in\Gamma_1$. The $j$-th sheet pullback is $(f\circ\gamma_j)^*D=\gamma_j^*F$. Using $(\gamma'\gamma^{-1})^*=(\gamma^{-1})^*\gamma'^*$, we get $\gamma^*F\cong\gamma'^*F$ iff $(\gamma'\gamma^{-1})^*F\cong F$, iff $N(D)\gamma=N(D)\gamma'$.

(ii) The cover $F$ is connected with monodromy group $G_1\supseteq A_d$, so $\Aut(F)$, the centraliser of $G_1$ in $S_d$, is trivial.

Suppose $N\le N(D)$. For each $\nu\in N$ there is a \emph{unique} isomorphism $\nu^*F\to F$, so the cocycle condition holds automatically. $N$ acts freely on $W^\circ$, so Galois descent for finite étale covers gives $F\cong\pi_N^*E$ for a cover $E$ of $W^\circ/N$, where $\pi_N:W^\circ\to W^\circ/N$. Since $\pi_N=\psi_N\circ f$, we get $f^*D\cong f^*(\psi_N^*E)$ as covers of $W^\circ$. Now $K_\varphi=\pi_1(W^\circ)$ is normal in $\pi_1(V)$, being normal in $\pi_1(U_t)$. Two representations $\rho_A,\rho_B$ of $\pi_1(V)$ in $S_d$ that agree on a normal subgroup whose image has trivial centraliser are equal: for $x\in\pi_1(V)$ and $k\in K_\varphi$, $\rho_B(x)^{-1}\rho_A(x)$ commutes with $\rho_A(k)$. Hence $D|_V\cong(\psi_N^*E)|_V$, and normalising over $\Pone$ gives $D\cong\psi_N^*E$.

Conversely, if $D\cong\psi_N^*E$, then $F\cong\pi_N^*E$ is $N$-invariant, so $N\le N(D)$.
\end{proof}

\begin{corollary}[Galois maps see only Möbius stabilisers]\label{cor:galois-phi}
If, in addition, $\varphi$ is a Galois cover (for instance $z^n$, $4z(1-z)$, $\nu_2$ or $\xi$), then $N(D)=\operatorname{Deck}(\varphi)\cap\Stab(D)$ and
\[
|M_\varphi(D)|=|\Gamma|\cdot|A_d|^{[\operatorname{Deck}(\varphi):\operatorname{Deck}(\varphi)\cap\Stab(D)]}\cdot|\Sigma_\varphi| .
\]
In particular, for $\alpha=4z(1-z)$ and $h\in S_3$, the Jones--Streit cartographic group variant satisfies $|M_{\alpha\circ h}(D)|=2|G|$ if $h^{-1}\theta h\in\Stab(D)$ and $2|A_d|^2|\Sigma_{\alpha\circ h}|$ otherwise.
\end{corollary}
\begin{proof}
Here $\Gamma_1=1$, $f$ is the inclusion $V\subseteq U_s$ and $\Gamma=\operatorname{Deck}(\varphi)\subseteq\mathrm{PGL}_2$. For $\nu\in\Gamma$, $\nu^*F\cong F$ iff $\nu^*D\cong D$ as branched covers. The branched cover $\nu^*D=\nu^{-1}\circ\beta$ is branched exactly over $\nu^{-1}\{0,1,\infty\}$ (every $\sigma_x\ne1$), so this forces $\nu\in S_3$ and $\nu\in\Stab(D)$.
\end{proof}

\begin{example}[Wood's separating example]\label{ex:wood}
Wood's example \cite[Prop.~3.9]{WoodBelyi} consists of two dessins $\Delta,\Omega$ of degree $10$ with monodromy $A_{10}$ and all three cycle types $(4,3,2,1)$, separated by $|M_\xi|$. Corollary~\ref{cor:galois-phi} explains it. $\Delta$ is fixed by the order-3 Möbius map $\rho$ ($\Stab(\Delta)=\{1,\rho,\rho^2\}$, computed with Lemma~\ref{lem:mobius}), while $\Stab(\Omega)=1$. With $\operatorname{Deck}(\xi)=S_3$ the formula gives
\[
|M_\xi(\Delta)|=6\,|A_{10}|^{2}=19\,752\,284\,160\,000,\qquad |M_\xi(\Omega)|=6\,|A_{10}|^{6}\approx2.14\cdot10^{38},
\]
exactly Wood's values, which we confirmed by direct computation. This settles a discrepancy with a later recomputation, which reported $6|A_{10}|^6$ for both \cite{LeBruyn}. Note that the cartographic groups only see the \emph{involutions} in $\Stab(D)$, so they cannot detect the order-$3$ symmetry of $\Delta$; this is why $\xi$ was needed.
\end{example}

\subsection{Orbifold coincidences and triangle groups}
\begin{corollary}[Linking forces an orbifold coincidence]\label{cor:orbifold}
Assume (H) and $N(D)\ne\Gamma_1$, and write $D\cong\psi^*E$ with $\psi=\psi_{N(D)}$ of degree $k\ge2$. Then there is a point $s\notin\{0,1,\infty\}$ with $\psi(s)\in\operatorname{Br}(E)$ such that the local monodromy $\tau_{\psi(s)}$ of $E$ has order dividing $e_s(\psi)$. In words: $\psi$ \emph{absorbs} a branch point of $E$, in the sense that the pullback is unramified above it.
\end{corollary}
\begin{proof}
The monodromy group of $E$ contains $G$, so it is not cyclic, and $E$ has $r\ge3$ branch points. Applying Riemann--Hurwitz to $\psi$ over $\operatorname{Br}(E)$ gives $rk-|\psi^{-1}\operatorname{Br}(E)|\le2k-2$. So $|\psi^{-1}\operatorname{Br}(E)|\ge(r-2)k+2\ge4$, and some $s\in\psi^{-1}\operatorname{Br}(E)$ lies outside $\{0,1,\infty\}$. Since $D=\psi^*E$ is unramified at $s$ and its local monodromy there is $\tau_{\psi(s)}^{e_s(\psi)}$, we get $\tau_{\psi(s)}^{e_s(\psi)}=1$.
\end{proof}

Suppose moreover that $\psi$ is an \emph{orbifold covering}: $e_s(\psi)=\ord\tau_{\psi(s)}$ at the absorbed points, and $e_s(\psi)\mid\ord\tau_{\psi(s)}$ at $s\in\{0,1,\infty\}$. Then $D$ and $E$ correspond to subgroups of triangle groups $\Delta\subseteq\Delta'$ of index $k$, and $D$'s subgroup is the intersection of $E$'s with $\Delta$. A Fuchsian group containing a triangle group with finite index is itself a triangle group, so such pairs come from Singerman's classification of inclusions between triangle groups \cite{Singerman} (Table~\ref{tab:singerman}). The three \emph{normal} inclusions are quotients by subgroups of $S_3$ and reproduce the Möbius stabilisers. The \emph{non-normal} ones are exactly where Belyi-extending invariants can see more than $\Stab(D)$. The inclusions of the last row of the table are not needed for degree $\le9$: among the unexplained passports, only \pass{8T50-8\_4.1.1.1.1\_4.4} has branch orders compatible with one of them, namely (d), and by Theorem~\ref{thm:enumeration}(d) it admits no pullback structure at all.

\begin{table}[ht]\centering\footnotesize
\resizebox{\textwidth}{!}{\begin{tabular}{@{}llll@{}}
\toprule
inclusion & index & realising map (cycle types over the three target cone points, unordered) & tested\\\midrule
$\Delta(s,s,t)\lhd\Delta(2,s,2t)$ & 2 & $4z(1-z)$ (Galois) & yes\\
$\Delta(t,t,t)\lhd\Delta(3,3,t)$ & 3 & quotient by $\rho$ (Galois) & via $\xi$\\
$\Delta(t,t,t)\lhd\Delta(2,3,2t)$ & 6 & $\xi$ (Galois) & yes\\\midrule
(k) $\Delta(2,n,2n)<\Delta(2,3,2n)$ & 3 & $W_5$: $2.1$, $3$, $2.1$ & yes\\
(j) $\Delta(3,n,3n)<\Delta(2,3,3n)$ & 4 & \pass{4T4}: $3.1$, $3.1$, $2.2$ & yes\\
(i) $\Delta(n,2n,2n)<\Delta(2,4,2n)$ & 4 & \pass{4T3}: $2.1.1$, $4$, $2.2$ & yes\\
(h) $\Delta(n,4n,4n)<\Delta(2,3,4n)$ & 6 & \pass{6T8}: $4.1.1$, $3.3$, $2.2.2$ & yes\\
(g) $\Delta(4,4,5)<\Delta(2,4,5)$ & 6 & \pass{6T14}: $4.1.1$, $5.1$, $2.2.2$ & yes\\
(c) $\Delta(3,3,7)<\Delta(2,3,7)$ & 8 & \pass{8T37}: $3.3.1.1$, $7.1$, $2^4$ & yes\\
(b) $\Delta(2,7,7)<\Delta(2,3,7)$ & 9 & \pass{9T27}: $7.1.1$, $2^41$, $3^3$ & yes\\
(e), (d), (f), (a) & 10, 12, 12, 24 & $\Delta(3,8,8),\Delta(4,8,8),\Delta(9,9,9),\Delta(7,7,7)$ & no\\
\bottomrule
\end{tabular}}
\caption{Singerman's inclusions between hyperbolic triangle groups \cite{Singerman} and the Belyi maps realising them.}\label{tab:singerman}
\end{table}

In the census of \S\ref{sec:census}, Wood's map $W_5$ of Table~\ref{tab:maps}, which is not Galois, separates orbits in three passports that the other standard invariants leave together. Each of these separations comes from inclusion~(k).

\begin{proposition}[The three $W_5$ separations are rigid pullbacks]\label{prop:w5}
In each of the following passports, a dessin $D_*$ defined over $\Q$ is the pullback, along a map realising inclusion~(k), of the \emph{unique} dessin $E$ of a $(2,3,2n)$-type passport. Every other orbit consists of dessins that are not pullbacks along any realisation of (k).
\begin{center}\footnotesize
\begin{tabular}{@{}lll@{}}
\toprule
passport (orbit sizes) & map $\psi$ & $E$ (unique in its passport, over $\Q$)\\\midrule
\pass{9T34-7.1.1\_7.2\_2.2.2.1.1.1} $(1,5)$ & $W_5$ & \pass{9T34-7.2\_2.2.2.1.1.1\_3.3.3}\\
\pass{9T34-5.4\_5.2.2\_2.2.2.1.1.1} $(1,3)$ & $W_5\circ\theta$ & \pass{9T34-5.4\_2.2.2.1.1.1\_3.3.3}\\
\pass{9T33-5.3.1\_5.3.1\_2.2.2.2.1} $(1,1,5)$ & $W_5$ and $W_5\circ\theta$ & \pass{9T33-5.3.1\_2.2.2.2.1\_3.3.3}\\
\bottomrule
\end{tabular}
\end{center}
The pulled-back dessin $D_*$ is the orbit of size $1$ (in the last passport, both orbits of size $1$). The inclusions are $\Delta(2,7,14)<\Delta(2,3,14)$, $\Delta(2,10,20)<\Delta(2,3,20)$ and $\Delta(2,15,30)<\Delta(2,3,30)$.
In the last passport the two $\Q$-rational dessins are $W_5^*E$ and $(W_5\circ\theta)^*E=\theta(W_5^*E)$. They have trivial Möbius stabiliser, and they are distinguished by \emph{which} realisation of (k) they are pulled back along.
\end{proposition}
\begin{proof}
For each passport and each orbit representative, GAP finds a block system of $\Mon(W_5\circ h\circ\beta)$ with blocks of size $3$, transverse to the sheets, exactly for the stated orbits (\texttt{code/pullbacks.py}). The quotient by it is $E$. By Theorem~\ref{thm:pullback} this is equivalent to $D\cong(W_5\circ h)^*E$. Each $E$-passport contains a single dessin, so $E$ has field of moduli $\Q$, and so does its pullback along a map over $\Q$. Branch orders match (k) because the local monodromies are $\sigma_0=\tau_0^2$, $\sigma_1\sim\tau_0$ and $\sigma_\infty=\tau_1$, with $\tau_\infty$ of order $3$ absorbed by the triple point of $W_5$ over $\infty$.
\end{proof}

\begin{remark}\label{rem:mechanism}
Theorem~\ref{thm:pullback} and Corollary~\ref{cor:orbifold} say exactly what Wood's invariants can add to Möbius stabilisers. The only additional information, for $A_d/S_d$ monodromy under (H), is the pullback structure of Theorem~\ref{thm:pullback}. For orbifold coverings this structure comes from the non-normal inclusions of Singerman's list. It also suggests a mechanism behind $\Q$-rational dessins in split passports: \emph{a rigid dessin pulled back along a rigid inclusion is rational and forms its own Galois orbit}.
\end{remark}

\begin{remark}[Other almost simple groups]\label{rem:linking}
Monodromy groups other than $A_d$ and $S_d$ occur in the census as well, and the proof of Theorem~\ref{thm:linking} covers many of them. It uses only that $G$ is primitive with nonabelian simple socle $T$, that $C_{S_d}(T)=1$, and that $G_j\ne1$. For such $G$ the automorphism $\alpha$ of $T$ in the proof need not be induced by $S_d$, and the proof gives
\[
|M_\varphi(D)|=|\Gamma|\cdot|T|^{\,c'(D)}\cdot|\Sigma_\varphi|,
\]
where $\Sigma_\varphi\le(G/T)^m$ is the image of $K_\varphi$, and $c'(D)$ is the number of classes of sheets under $\ker\rho\psi_j=\ker\rho\psi_{j'}$. Thus $c'(D)\le c(D)$, with equality if every automorphism of $T$ is induced by $N_{S_d}(T)$. Equality can fail for $A_6$ on $6$ points and for $\mathrm{PSL}(3,2)$ on $7$ points. In \pass{6T15-5.1\_5.1\_4.2}, one orbit has $|M_{\alpha\circ\kappa}|=720=2|A_6|$ although $\Stab(D)=1$: the two pullbacks are linked by an outer automorphism, and $c'(D)=1<c(D)=2$. The formula holds in all $17\,208$ cases given by the $72$ composites of Section~\ref{sec:census} and the dessins of the database with monodromy $A_5$ or $S_5$ on $6$ points, $A_6$, $S_6$, $\mathrm{PSL}(3,2)$, $\mathrm{PSL}(2,7)$ or $\mathrm{PGL}(2,7)$ on $8$ points, $\mathrm{PSL}(2,8)$ or $\mathrm{P\Gamma L}(2,8)$, and $c'<c$ occurs exactly for $A_6$, $S_6$ and $\mathrm{PSL}(3,2)$ (\texttt{code/linking\_almost\_simple.py}).
\end{remark}

\section{The benchmark passport \texttt{9T34-6.1.1.1\_5.2.2\_6.1.1.1}}\label{sec:benchmark}

In this section we treat Musty's benchmark passport. We compute its four Belyi maps exactly and show that its splitting is explained by a classical invariant, the Möbius stabiliser.

\begin{theorem}\label{thm:benchmark}
Let $\mathscr D$ be the set of dessins of degree $9$ with cycle types $\lambda_0=\lambda_\infty=(6,1,1,1)$ and $\lambda_1=(5,2,2)$.
\begin{enumerate}[label=(\roman*)]
\item $|\mathscr D|=4$. Every $D\in\mathscr D$ has genus $0$, monodromy group $S_9$ and trivial automorphism group. Representatives in our convention are listed in Table~\ref{tab:benchmark}.
\item Normalise so that the unique point of ramification $6$ over $0$ (resp.\ $\infty$, resp.\ the unique point of ramification $5$ over $1$) is $x=0$ (resp.\ $\infty$, $1$). Every $D\in\mathscr D$ then has a unique Belyi map of the form
\[
\beta=c\,\frac{x^6N(x)}{D(x)},\qquad \beta-1=c\,\frac{(x-1)^5(x^2+qx+r)^2}{D(x)},
\]
with $N,D$ monic cubics. The parameters $(q,r)$ are exactly the four solutions of
\[
(5q^2-15q+13)(5q^2-20q+8)=0,\qquad 22r=15q^3-65q^2+99q-30 .
\]
On the first factor $r=1$, and on the second $r=\tfrac52q-1$.
\item The fields of moduli are $\Q(\sqrt{-35})$ (discriminant $-35$, signature $(0,1)$) and $\Q(\sqrt{15})$ (discriminant $60$, signature $(2,0)$). So $\mathscr D$ consists of two Galois orbits of size two, $O_{-35}=\{D_1,D_2\}$ and $O_{15}=\{D_0,D_3\}$, as recorded in the LMFDB \cite{LMFDB9}.
\item The involution $\iota:z\mapsto 1/z$ acts on normal forms by $(q,r)\mapsto(q/r,1/r)$. It is the identity on $O_{-35}$ and acts as the nontrivial automorphism $a\mapsto 4-a$ of $\Q(\sqrt{15})$ on $O_{15}$. Complex conjugation does the opposite: it exchanges $D_1$ and $D_2$, which are mirror images of each other, and fixes $D_0$ and $D_3$.
\item Consequently the Galois invariant $\Stab(D)$ separates the orbits: $\Stab=\{1,\iota\}$ on $O_{-35}$ and $\Stab=1$ on $O_{15}$. Equivalently, Wood's $0\infty$-cartographic group has order $|M_{\alpha\circ\kappa}|=2\cdot 9!$ on $O_{-35}$ and $(9!)^2$ on $O_{15}$.
\end{enumerate}
\end{theorem}

\begin{proof}
(i) Fix $\sigma_0=(1\,2\,3\,4\,5\,6)$. Enumerating all $9072$ elements of type $522$ and reducing by canonical forms leaves four transitive pairs. GAP identifies each group as \pass{9T34}~$=S_9$, and each centraliser is trivial.

(ii) The normalisation is canonical, because each normalising point is the unique point of its ramification type. It is therefore $\GQ$-equivariant. Write $R=(x-1)^5(x^2+qx+r)^2=\sum R_kx^k$. The identity $c\,x^6N-D=cR$ forces $R_4=R_5=0$, $c=-1/R_3$, $N=x^{-6}\sum_{k\ge6}R_kx^k$ and $D=R_3^{-1}\sum_{k\le3}R_kx^k$. The ideal $(R_4,R_5)\subseteq\Q[r,q]$ has the lex Gröbner basis displayed in the statement. It is zero-dimensional of length $4$, and its primary decomposition consists of two prime components. On each component Sage verifies exactly that $N$, $D$ and $x^2+qx+r$ are squarefree, that $\gcd(N,D)=1$, that $N(0)D(0)\ne0$, $(1^2+q+r)\ne0$ and $R_3\ne0$, and that the factorisations over the residue field have the required cycle types. Conversely, every $D\in\mathscr D$ has a unique normal form. So there are exactly four normal forms, matching (i).

(iii) The field of moduli of a dessin is the field generated by the coordinates of its canonical normal form. On the two components this field is $\Q(a)$ with $a^2-3a+\tfrac{13}{5}=0$ and with $a^2-4a+\tfrac85=0$, respectively. The monodromy of each complex embedding, computed by path lifting, matches the two $\Q(\sqrt{-35})$ embeddings with $D_2,D_1$ and the two $\Q(\sqrt{15})$ embeddings with $D_0,D_3$ (\ref{app:validation}).

(iv) After $\beta\mapsto1/\beta$ and the renormalisation $x\mapsto1/x$, which fixes the point $x=1$, the roots of $x^2+qx+r$ are inverted. On the first component $r=1$, so $(q/r,1/r)=(q,r)$. On the second, Sage finds that $(q,r)\mapsto(q/r,1/r)$ is the automorphism $a\mapsto4-a$. The statements about complex conjugation follow from the signatures. Combinatorially, Lemma~\ref{lem:mobius} gives $\iota(D_1)=D_1$, $\iota(D_2)=D_2$, $\iota(D_0)=D_3$, and $\overline{D_1}=D_2$, $\overline{D_0}=D_0$, $\overline{D_3}=D_3$, in agreement with the algebra.

(v) follows from Lemma~\ref{lem:mobius}(d) and Corollary~\ref{cor:galois-phi} with $h=\kappa$, since $\kappa^{-1}\theta\kappa=\iota$; GAP gives the same orders directly.
\end{proof}

None of the other standard invariants separates the two orbits: the classes of $S_9$ are rational, all four dessins have trivial automorphism group, the cartographic group $M_\alpha$ has order $2(9!)^2$ for all four (Corollary~\ref{cor:galois-phi}, as $\theta\notin\Stab(D)$), and $S_9$ is primitive. Nor do lifting invariants: neither $6.1.1.1$ nor $5.2.2$ splits in the double covers (Remark~\ref{rem:lifting}), and $H_2(S_9,c)=0$ for the classes of this passport.

\begin{table}[ht]\centering\small
\begin{tabular}{llllll}
\toprule
& $\sigma_0$ & $\sigma_1$ & $\sigma_\infty$ & orbit & $\Stab$\\\midrule
$D_0$ & $(4,5,7,8,9,6)$ & $(1,2,3,4,6)(5,7)(8,9)$ & $(1,9,7,4,3,2)$ & $\Q(\sqrt{15})$ & $1$\\
$D_1$ & $(3,4,6,8,7,5)$ & $(1,2,3,5,7)(4,6)(8,9)$ & $(1,8,9,6,3,2)$ & $\Q(\sqrt{-35})$ & $\{1,\iota\}$\\
$D_2$ & $(3,4,6,9,8,5)$ & $(1,2,3,5,8)(4,7)(6,9)$ & $(1,9,4,7,3,2)$ & $\Q(\sqrt{-35})$ & $\{1,\iota\}$\\
$D_3$ & $(2,3,4,6,7,8)$ & $(1,2)(3,5,7,6,4)(8,9)$ & $(1,8,9,7,5,2)$ & $\Q(\sqrt{15})$ & $1$\\
\bottomrule
\end{tabular}
\caption{Canonical representatives of the benchmark passport (our convention; points $1,\dots,9$).}\label{tab:benchmark}
\end{table}

\paragraph{Explicit Belyi maps} With $a$ a root of the defining polynomial of each field:
\begin{align*}
O_{-35}:\ & a^2-3a+\tfrac{13}{5}=0,\quad q=a,\ r=1,\quad c=\tfrac{10-5a}{21},\\
&N=x^3+(2a-5)x^2+(\tfrac{47}{5}-7a)x+7a-7,\quad D=x^3+\tfrac{1-4a}{7}x^2+\tfrac{5a-8}{7}x+\tfrac{10-5a}{21};\\
O_{15}:\ & a^2-4a+\tfrac{8}{5}=0,\quad q=a,\ r=\tfrac52a-1,\quad c=\tfrac{45a}{56}-\tfrac{20}{7},\\
&N=x^3+(2a-5)x^2+(\tfrac{32}{5}-a)x-7a,\quad D=x^3+\tfrac{1-4a}{7}x^2+(\tfrac{25a}{56}-\tfrac27)x-\tfrac{5a}{56}.
\end{align*}

\begin{figure}[ht]\centering
\includegraphics[width=\textwidth]{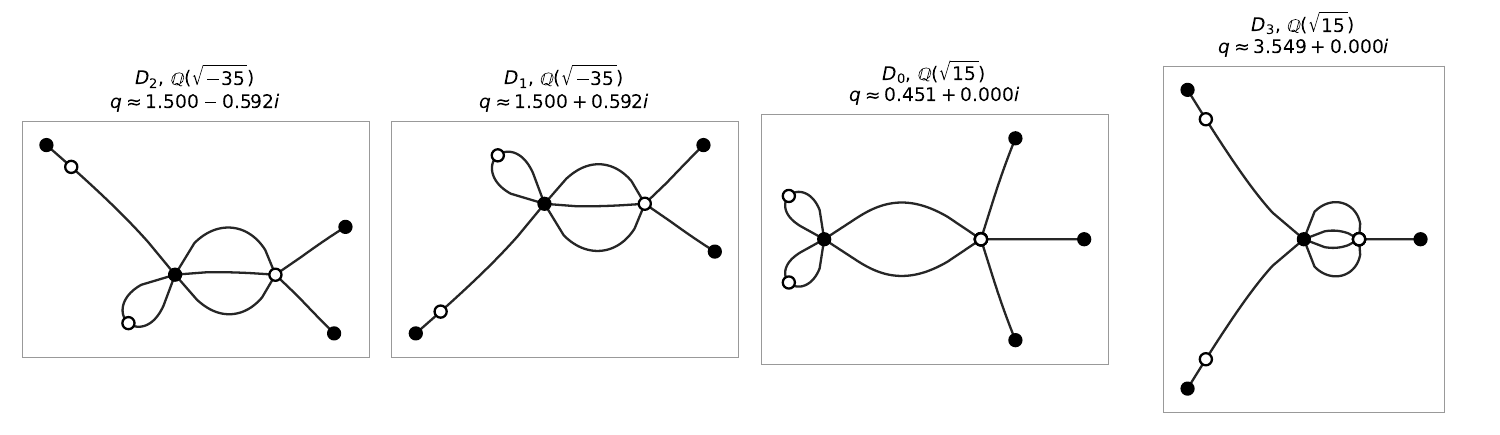}
\caption{The four dessins of the benchmark, drawn from the exact Belyi maps as preimages of $[0,1]$ (black: $\beta^{-1}(0)$; white: $\beta^{-1}(1)$). $D_1$ and $D_2$ are mirror images. $D_0$ and $D_3$ are each symmetric under complex conjugation and are exchanged by $z\mapsto1/z$, which swaps black vertices and face centres.}\label{fig:benchmark}
\end{figure}

\begin{remark}[How much is purely combinatorial?]
Without any Belyi map, Lemma~\ref{lem:mobius}(d) shows that $\{D_1,D_2\}$ and $\{D_0,D_3\}$ are Galois-stable, and $D_2=\overline{D_1}$ puts $D_1,D_2$ in one orbit. The only fact that needs arithmetic is that $D_0$ and $D_3$ are conjugate rather than two $\Q$-rational dessins.
\end{remark}

\section{A census of split passports}\label{sec:census}

In this section we describe the data and the standard invariants, and we test them on every split passport of the database.

\paragraph{Data} BelyiDB \cite{BelyiDB,MustyDatabase} (commit \texttt{aa663d2}) contains 2042 passport files of degree $\le9$. 1050 of them include Galois-orbit data, and 101 of those have at least two orbits. We discard the 13 that the database authors list in \texttt{bad\_galois\_orbits.txt}, which leaves 88 passports with 721 dessins. The census uses the database only through the orbit partition of these passports.

\paragraph{Data check} We prove that the stored orbits are the Galois orbits; the details are in \ref{app:validation}. An exhaustive enumeration of the transitive triples with the cycle types and the group of each passport shows that the stored dessins are all its dessins, $721$ in total (\texttt{code/census\_completeness.py}), and every stored map is checked exactly to be a Belyi map (\texttt{code/census\_belyi\_check.py}). For each dessin the database stores a Belyi map over a number field $K$. The complex embeddings of $K$ realise the Galois orbit $O$ of its dessin, and since $\GQ$ permutes them transitively, $|O|$ divides $[K:\Q]$. So a stored orbit is a Galois orbit as soon as the embeddings of one of its maps realise exactly its dessins. Exact invariants of the stored Belyi pairs, compared with the Galois-invariant classes of the triples defined below, prove the partition for $81$ passports without path tracking (\texttt{code/orbit\_partition\_exact.py}); this is a different set from the $81$ passports explained in \S\ref{sec:hurwitz}. For the other seven, certified path tracking shows that the embeddings of one stored map per orbit realise exactly the stored orbit (\texttt{code/certified\_db\_rest.py}). Two further computations confirm the partition: for the $82$ passports in the LMFDB, the certified path tracking of Guillemot and Voight \cite{GuillemotVoight} on the Belyi maps of the LMFDB (\texttt{code/gv\_crosswalk.py}), and for the other six, all of genus $0$, certified path tracking of our own.

\paragraph{Standard invariants} For each dessin we compute the following invariants:
\begin{description}[leftmargin=1.2cm,style=sameline]
\item[R] the rational refined passport (Proposition~\ref{prop:refined});
\item[A] $|\Aut(D)|$;
\item[M] $\Stab(D)\le S_3$ (Lemma~\ref{lem:mobius}(d));
\item[C] the orders and subdegrees of $M_{\alpha\circ h}(D)$ for $h\in S_3$;
\item[W] the orders and subdegrees of $M_{\varphi\circ h}(D)$ for the 12 non-Möbius maps of Table~\ref{tab:maps} and all $h\in S_3$ (72 composites, of degree up to 54);
\item[B] the multiset of $(\text{block size},\ \text{BelyiDB Galois orbit of the quotient dessin})$ over all block systems.
\end{description}
Each of these is a Galois invariant: R by the branch cycle lemma, M and W by Proposition~\ref{prop:equivariant}, and B because $(D/\mathcal B)^\tau=D^\tau/\mathcal B^\tau$.

\paragraph{Consistency check} As the stored orbits are the Galois orbits, every invariant above is constant on every database orbit; we checked this for all $721$ dessins as a test of the code.

\paragraph{Results} Table~\ref{tab:summary} counts the passports in which each family alone separates all orbits. Table~\ref{tab:census} gives the result for every passport, together with what separates the orbits when the standard invariants do not.

\begin{table}[ht]\centering\small
\begin{tabular}{l r r r r r r r r r}
\toprule
monodromy & passports & R & A & M & C & W & B & R+A+M+C & all\\
\midrule
$A_d$ or $S_d$ & 70 & 8 & 0 & 33 & 34 & 37 & 0 & 38 & 41\\
other & 18 & 11 & 0 & 6 & 7 & 9 & 0 & 14 & 14\\
all & 88 & 19 & 0 & 39 & 41 & 46 & 0 & 52 & 55\\
\bottomrule
\end{tabular}

\caption{Number of split passports whose orbits are all separated by each family alone (``all'' means all standard invariants together).}\label{tab:summary}
\end{table}

For $A_d$/$S_d$ monodromy, Möbius stabilisers do almost all the work: alone they explain $33$ of the $70$ passports. Refined passports, which matter only for split $A_d$ classes, explain $8$ on their own and $5$ beyond the Möbius stabilisers, and automorphism groups add nothing. Cartographic groups explain one passport more than the Möbius stabilisers alone, the $d=6$ exception of Remark~\ref{rem:linking}, but its refined passport separates it as well, so after refined passports and Möbius stabilisers they add nothing; non-Galois Belyi-extending maps add three, the orbifold coincidences ($38$ to $41$). This is the pattern predicted by Theorem~\ref{thm:linking} and Corollary~\ref{cor:galois-phi}. For the $18$ passports with smaller groups the refined passport is the main tool, explaining $11$; the Goursat structure is then richer, as for \pass{8T48}, where some cartographic groups have order $16|G|$. Block quotients never separate anything.

The standard invariants leave $33$ passports unexplained (Table~\ref{tab:unexplained}). Eleven are in genus zero, including Musty's \pass{7T6-5.1.1\_4.2.1\_3.2.2} (one $\Q$-rational dessin and one cubic orbit). Two $S_9$ passports, \pass{9T34-7.1.1\_7.2\_4.1.1.1.1.1} and \pass{9T34-8.1\_3.1.1.1.1.1.1\_6.3}, each consist of two $\Q$-rational dessins that agree on all $72$ composites, have no Möbius symmetry, and are both achiral; the second pair is separated by a lifting invariant (Proposition~\ref{prop:s9pair}).

\paragraph{Beyond the computed passports} BelyiDB contains $992$ passports of degree $\le9$ whose Belyi maps, and hence Galois orbits, were never computed. Their triples are available, and for them the number of distinct values of Möbius stabilisers, $|\Aut|$ and rational refined passports is a proven lower bound for the number of Galois orbits (\texttt{code/scan\_uncomputed.py}). It is at least $2$ for $211$ of these passports, and $11$ for \pass{9T33-9\_9\_9} ($837$ dessins in genus $4$). We return to these passports with Ellenberg's invariant in \S\ref{sec:mc} and with Hurwitz curves in \S\ref{sec:hurwitz}.

{\footnotesize\setlength{\tabcolsep}{4pt}\begin{longtable}{>{\ttfamily\footnotesize}l c l l l l}
\caption{The 33 split passports whose Galois orbits are not all separated by the standard invariants R+A+M+C+W+B. ``Classes'' lists the partition of the orbits (numbered in BelyiDB order) into classes with identical standard invariants; ``Stab'' lists the Möbius stabiliser of each orbit ($\theta:z\mapsto 1-z$, $\iota:z\mapsto1/z$, $\kappa:z\mapsto z/(z-1)$, $\rho:z\mapsto 1/(1-z)$); ``final'' is as in Table~\ref{tab:census}. Marks: $^\dagger$ fully explained in Section~\ref{sec:library}; $^\ast$ refined there; $^\ddagger$ explained by the braid invariant (Section~\ref{sec:braid}); $^\P$ separated by a lifting invariant (Section~\ref{sec:liftinv}); $^\S$ refined but not fully separated. Several marks: the methods together separate the orbits.}\label{tab:unexplained}\\
\toprule passport & $g$ & orbits (real) & classes & Stab & final\\ \midrule\endfirsthead
\toprule passport & $g$ & orbits (real) & classes & Stab & final\\ \midrule\endhead
\bottomrule\endfoot
7T6-5.1.1\_4.2.1\_3.2.2$^{\P}$ & 0 & 1(1),3(1) & $\{0,1\}$ & --; -- & lift\\
8T50-5.2.1\_5.2.1\_3.3.1.1$^{\P\S}$ & 0 & 1(1),1(1),7(1),6(0) & $\{0,1,2\}\{3\}$ & $\theta$; $\theta$; $\theta$; -- & lift+Hurw.~(1)\\
8T50-4.3.1\_4.3.1\_3.3.1.1$^{\ddagger}$ & 0 & 6(2),5(1),2(0) & $\{0\}\{1,2\}$ & --; $\theta$; $\theta$ & braid\\
9T33-5.2.2\_5.2.2\_4.2.1.1.1 & 0 & 4(4),2(0) & $\{0,1\}$ & --; -- & open~(2)\\
9T34-5.2.1.1\_4.3.2\_3.2.2.2 & 0 & 1(1),8(4) & $\{0,1\}$ & --; -- & open~(3)\\
9T34-7.2\_4.3.2\_2.2.2.1.1.1 & 0 & 1(1),8(2) & $\{0,1\}$ & --; -- & open~(4)\\
9T34-7.2\_3.3.1.1.1\_3.2.2.2 & 0 & 1(1),2(2) & $\{0,1\}$ & --; -- & open~(5)\\
9T34-5.3.1\_5.4\_2.2.2.1.1.1 & 0 & 1(1),7(3) & $\{0,1\}$ & --; -- & open~(6)\\
9T34-5.4\_4.2.1.1.1\_3.2.2.2 & 0 & 4(2),2(2) & $\{0,1\}$ & --; -- & open~(7)\\
9T34-7.1.1\_7.2\_4.1.1.1.1.1 & 0 & 1(1),1(1) & $\{0,1\}$ & --; -- & open~(8)\\
9T34-8.1\_3.1.1.1.1.1.1\_6.3$^{\P}$ & 0 & 1(1),1(1) & $\{0,1\}$ & --; -- & lift\\
7T6-7\_4.2.1\_4.2.1$^{\P}$ & 1 & 8(2),12(2),2(2) & $\{0,1\}\{2\}$ & --; --; $\kappa$ & lift\\
7T6-7\_4.2.1\_5.1.1$^{\P}$ & 1 & 12(0),6(0) & $\{0,1\}$ & --; -- & lift\\
7T6-7\_4.2.1\_3.2.2$^{\P}$ & 1 & 2(2),6(2) & $\{0,1\}$ & --; -- & lift\\
7T6-7\_5.1.1\_3.3.1$^{\P}$ & 1 & 3(1),5(1) & $\{0,1\}$ & --; -- & lift\\
7T6-7\_5.1.1\_5.1.1$^{\P}$ & 1 & 8(2),2(0),2(2) & $\{0,1\}\{2\}$ & --; --; $\kappa$ & lift\\
7T6-7\_5.1.1\_3.2.2$^{\P}$ & 1 & 1(1),6(2) & $\{0,1\}$ & --; -- & lift\\
7T7-5.2\_5.2\_3.3.1$^{\ast\P}$ & 1 & 1(1),1(1),1(1),3(1) & $\{0,3\}\{1,2\}$ & $\theta$; --; --; $\theta$ & maps+lift\\
7T7-5.2\_5.2\_5.1.1$^{\dagger}$ & 1 & 1(1),3(1),6(0) & $\{0,1\}\{2\}$ & $\theta$; $\theta$; -- & maps\\
7T7-4.3\_4.3\_3.3.1$^{\P}$ & 1 & 1(1),3(1) & $\{0,1\}$ & $\theta$; $\theta$ & lift\\
7T7-5.1.1\_4.3\_4.3 & 1 & 4(4),2(2),2(0) & $\{0\}\{1,2\}$ & --; $\kappa$; $\kappa$ & Hurw.~(9)\\
7T7-6.1\_6.1\_5.1.1 & 1 & 12(0),3(1),3(1) & $\{0\}\{1,2\}$ & --; $\theta$; $\theta$ & Hurw.~(10)\\
7T7-7\_4.1.1.1\_5.2 & 1 & 6(2),2(2) & $\{0,1\}$ & --; -- & Hurw.~(11)\\
8T33-6.2\_6.2\_3.3.1.1$^{\dagger}$ & 1 & 1(1),1(1) & $\{0,1\}$ & $\theta$; $\theta$ & maps\\
8T46-8\_3.2.2.1\_4.2.2$^{\dagger}$ & 1 & 1(1),2(2) & $\{0,1\}$ & --; -- & maps\\
8T48-7.1\_7.1\_3.3.1.1$^{\P}$ & 1 & 4(0),2(0),2(0) & $\{0\}\{1,2\}$ & --; $\theta$; $\theta$ & lift\\
8T49-6.2\_6.2\_3.3.1.1$^{\P}$ & 1 & 2(2),3(1) & $\{0,1\}$ & $\theta$; $\theta$ & lift\\
8T50-8\_4.1.1.1.1\_4.4 & 1 & 1(1),4(2) & $\{0,1\}$ & --; -- & Hurw.~(12)\\
8T50-8\_4.1.1.1.1\_6.2 & 1 & 4(2),7(1) & $\{0,1\}$ & --; -- & Hurw.~(13)\\
9T23-6.2.1\_6.2.1\_6.2.1$^{\P}$ & 1 & 2(0),2(2) & $\{0,1\}$ & $\rho,\rho^2$; $\rho,\rho^2$ & lift\\
7T6-7\_7\_3.3.1$^{\P}$ & 2 & 1(1),5(1),2(2) & $\{0,1\}\{2\}$ & $\theta$; $\theta$; -- & lift\\
7T6-7\_7\_3.2.2 & 2 & 1(1),2(0),2(2),2(2) & $\{0,3\}\{1\}\{2\}$ & $\theta$; --; --; $\theta$ & Hurw.~(14)\\
7T7-7\_4.3\_4.3$^{\P}$ & 2 & 1(1),4(0),2(0),2(2) & $\{0,3\}\{1,2\}$ & $\kappa$; --; --; $\kappa$ & lift\\
\end{longtable}
}

\section{Systematic Belyi-extending invariants}\label{sec:library}

The census used 12 Belyi-extending maps. Theorem~\ref{thm:pullback} says what a larger family can and cannot add: for $A_d/S_d$ monodromy, new information appears only through pullbacks along non-Galois right factors. We test this in two complementary ways.

\subsection{A library of 983 maps over \texorpdfstring{$\Q$}{Q}}
Take every $\Q$-rational genus-zero dessin of degree $2\le k\le6$ in BelyiDB whose stored Belyi map $f$ is defined over $\Q$; there are 38. Its \emph{rational special points} are the $\Q$-rational points of $f^{-1}\{0,1,\infty\}$, found exactly by factoring numerator, denominator and their difference. Every ordered triple of distinct rational special points $(P_0,P_1,P_\infty)$ gives the Belyi-extending map $\varphi=f\circ\mu^{-1}$, where $\mu\in\mathrm{PGL}_2(\Q)$ sends the triple to $(0,1,\infty)$. Post-composition with $S_3$ leaves every monodromy-group invariant unchanged, so we deduplicate up to it. This leaves $983$ maps (of degrees $2$ to $6$), each verified exactly in Sage to satisfy $\varphi\{0,1,\infty\}\subseteq\{0,1,\infty\}$. For every unexplained passport, every orbit representative and every map, we compute $|\Mon(\varphi\circ\beta)|$ and the number of blocks of $\Mon(\varphi\circ\beta)$ containing a given point, and we recheck every separating map on a second dessin of each orbit (\texttt{code/map\_library.py}, \texttt{code/sweep.py}).

\begin{table}[ht]\centering\small
{\setlength{\tabcolsep}{4pt}\begin{tabular}{>{\ttfamily\footnotesize}l l l l}
\toprule
passport & before library & after library & separating map(s)\\
\midrule
7T7-5.2\_5.2\_3.3.1 & $\{0,3\}\{1,2\}$ & $\{0,3\}\{1\}\{2\}$ & \small 4T4 at (0,$\infty$,9/4); 4T4 at (1/4,9/4,0)\\
7T7-5.2\_5.2\_5.1.1 & $\{0,1\}\{2\}$ & $\{0\}\{1\}\{2\}$ & \small 4T3 at (-1,1,0)\\
8T33-6.2\_6.2\_3.3.1.1 & $\{0,1\}$ & $\{0\}\{1\}$ & \small 4T3 at (-1,1,0)\\
\bottomrule
\end{tabular}
}
\caption{The unexplained passports refined by the 983-map library. All three separations come from degree-4 maps. \pass{4T3} at $(-1,1,0)$ realises Singerman's inclusion (i), and \pass{4T4} realises (j).}\label{tab:sweep}
\end{table}

\subsection{Singerman pullbacks, Galois-stably}
Some inclusions in Table~\ref{tab:singerman} have cone points that are not all rational, so they are missing from the library, which normalises only by rational points. In degree $\le9$, each inclusion (k), (j), (i), (h), (g), (c), (b) is realised by a unique dessin, and that dessin is $\Q$-rational. We use \emph{all} its realisations: every assignment of its three cone points to $0,1,\infty$, over every complex embedding. Galois permutes these realisations and preserves the cone type of each point. Hence, for each type pattern, the multiset of fingerprints of $\psi_r\circ\beta$ over the realisations $r$ is a Galois invariant. We evaluated these 48 realisations on representatives of all 197 orbits of the 88 split passports (\texttt{code/singerman.py}). Wherever a fingerprint is non-generic, we extracted the transverse block systems predicted by Theorem~\ref{thm:pullback}.

The library and the Singerman realisations explain three passports that the standard invariants leave unexplained: \pass{7T7-5.2\_5.2\_5.1.1} and \pass{8T33-6.2\_6.2\_3.3.1.1} (Table~\ref{tab:sweep}), and \pass{8T46-8\_3.2.2.1\_4.2.2}, which is separated by the realisations of (h) that send the ramification-$4$ cone point to $1$. The map of (h) is $f(x)=-27(x^2-2)/\bigl(x^2(2x-3)^2(2x+3)^2\bigr)$, with cone points $\pm\sqrt2$ and $\infty$, and both these realisations are one and the same map over $\Q$:
\[
H(z)=f\Bigl(\frac{\sqrt2(z+1)}{1-z}\Bigr)=-\frac{108z(z-1)^4}{(z+1)^2(z^2-34z+1)^2}=T\circ W_5\circ L,
\]
with $T(z)=z/(z-1)$ and $L(z)=\bigl((z-1)/(z+1)\bigr)^2$. The monodromy group of $H\circ\beta$ has order $10\,871\,635\,968$ on the orbit of size one and $169\,869\,312$ on both dessins of the other orbit (\texttt{code/h\_rational.py}). So this passport, too, is explained by a single Belyi-extending map over $\Q$. The library and the Singerman realisations also refine \pass{7T7-5.2\_5.2\_3.3.1} (Table~\ref{tab:sweep}), without separating all its orbits. In the other $60$ passports where some realisation separates orbits, it reproduces information already in the standard invariants, as Theorem~\ref{thm:pullback} predicts: the extracted quotients have degree $2d$ or $3d$, which are pullbacks along the normal right factors of degree $2$ or $3$ of the maps realising (i) and (h), i.e.\ Möbius stabilisers. Full pullbacks along non-normal inclusions occur only for the three $W_5$ passports of Proposition~\ref{prop:w5} and a few passports already explained, such as \pass{8T50-5.1.1.1\_5.2.1\_5.2.1} for (i) and \pass{9T27-7.1.1\_7.1.1\_3.3.3} for (j).

\subsection{All pullbacks are almost orbifold coverings}
\begin{lemma}[Deficit identity]\label{lem:deficit}
Let $D$ be a dessin of any genus, with local orders $m_b=\ord\sigma_b$ ($b\in B=\{0,1,\infty\}$), and let $O_D$ be the orbifold $\Pone$ with cone points of orders $m_b$ at $b\in B$; assume $\chi(O_D)<0$. Suppose $D\cong\psi^*E$ for a rational map $\psi$ of degree $k\ge2$ and a connected degree-$d$ cover $E$ of $\Pone$ with branch points $z_1,\dots,z_r$ of local orders $n_j$, and let $O_E$ be $\Pone$ with cone points of orders $n_j$ at $z_j$. Assume that $\Mon(D)$ is non-solvable and not isomorphic to $A_5$; this holds in particular if $\Mon(D)\supseteq A_d$ with $d\ge6$. Then $O_E$ is hyperbolic, and
\[
\chi(O_D)-k\,\chi(O_E)\;=\;-\sum_{s\in B}\frac{e_s-\gcd(e_s,n_{\psi(s)})}{n_{\psi(s)}}\;-\!\!\sum_{s\in\psi^{-1}(\operatorname{Br}E)\setminus B}\!\Bigl(\frac{e_s}{n_{\psi(s)}}-1\Bigr)\;-\!\!\sum_{s\notin\psi^{-1}(\operatorname{Br}E)}\!(e_s-1).
\]
Every term on the right is $\le0$, and the last two sums take non-negative integer values. The total deficit, minus the right-hand side, equals $|\chi(O_D)|-k|\chi(O_E)|<|\chi(O_D)|<1$, so both integer sums vanish. Consequently:
\begin{enumerate}[label=(\alph*)]
\item $\psi$ is unramified outside $\psi^{-1}(\operatorname{Br}E)$;
\item every point over a branch point of $E$ other than $0,1,\infty$ has ramification index exactly $n_{\psi(s)}$ (absorbed points are honest);
\item $r=3$, $2\le k\le24$, and $k\,|\chi(O_E)|\le|\chi(O_D)|$;
\item $1\le e_b<n_{\psi(b)}$ for every $b\in B$.
\end{enumerate}
In particular, every possible non-honesty sits at $D$'s own three branch points.
\end{lemma}
\begin{proof}
Put $n_s=n_{\psi(s)}$, with $n_s=1$ off $\psi^{-1}(\operatorname{Br}E)$. The local monodromy of $\psi^*E$ at $s$ is $\tau_{\psi(s)}^{e_s}$, of order $n_s/\gcd(n_s,e_s)$. Combining Riemann--Hurwitz for $\psi$, $\sum_s(e_s-1)=2k-2$, with $\chi(O)=2-\sum(1-1/m)$ gives $\chi(O_D)-k\chi(O_E)=-\sum_s(e_s-\gcd(e_s,n_s))/n_s$, and splitting the sum gives the three terms. At an absorbed point the local order is $1$, so $n_s\mid e_s$. None of this uses the genus of $D$: the identity concerns the base orbifolds, both on $\Pone$.

Hyperbolicity of $O_E$: $\Mon(D)\le\Mon(E)$, and $\Mon(E)$ is a quotient of the orbifold fundamental group of $O_E$. If $r\le2$ this group is cyclic. Euclidean orbifold groups are virtually $\Z^2$ with cyclic point group, hence solvable. Spherical ones are cyclic, dihedral, $A_4$, $S_4$ or $A_5$, so a non-solvable subgroup of a quotient is $A_5$. Finally, $\sum(\text{deficits})\ge0$ gives $k|\chi(O_E)|\le|\chi(O_D)|<1$; if $r\ge5$ then $|\chi(O_E)|\ge\tfrac12$, which is impossible for $k\ge2$.

For (c) and (d): $\Mon(D)$ is not cyclic, so $\sigma_b\ne1$ for $b\in B$, and each $b$ lies over a branch point of $E$. Let $a_j$ be the number of points of $\psi^{-1}(z_j)$ outside $B$, and $B_j=B\cap\psi^{-1}(z_j)$. By (b), $a_jn_j+\sum_{b\in B_j}e_b=k$. By (a) and Riemann--Hurwitz for $\psi$, $\sum_j(a_j+|B_j|)=(r-2)k+2$, i.e.\ $\sum_ja_j=(r-2)k-1$. Since $n_j\ge2$,
\[
2\bigl((r-2)k-1\bigr)\le\sum_ja_jn_j=rk-\sum_{b\in B}e_b\le rk-3,
\]
so $(r-4)k\le-1$ and $r=3$. Let $n=n_{\psi(b)}$. If $e_b=n$ then $m_b=1$, which is excluded. If $e_b>n$, write $e_b=qn+a$ with $0\le a<n$; then $e_b-\gcd(e_b,n)\ge qn\ge n$ when $a>0$, and $e_b-n\ge n$ when $a=0$, so a single deficit term is $\ge1$, which is impossible. This proves (d). Finally, order the branch orders of $E$ as $n_1\le n_2\le n_3=N$. As $m_b\le N$, we get $k|\chi(O_E)|\le|\chi(O_D)|\le1-3/N$. If $n_1\ge3$, then $N\ge4$ and $k\le(1-3/N)/(\tfrac13-\tfrac1N)=3$. If $n_1=2$ and $n_2\ge4$, then $N\ge5$ and $k\le4(N-3)/(N-4)\le8$. Otherwise $(n_1,n_2)=(2,3)$, $N\ge7$ and $k\le6(N-3)/(N-6)\le24$.
\end{proof}

\begin{remark}[The hypothesis is needed]
For $\Mon(D)\cong A_5$ the lemma fails. Let $E$ be the degree-$5$ dessin with cycle types $(2.2.1,\,3.1.1,\,5)$ and monodromy $A_5$, over the spherical orbifold $(2,3,5)$. Pull it back along $z\mapsto z^2$, ramified over the points of order $2$ and $5$. The order-$2$ point is absorbed and the order-$5$ point keeps order $5$, with deficit $\tfrac15$. The two points over the order-$3$ point stay branched, so $\psi^*E$ is the hyperbolic passport \pass{5T4-5\_3.1.1\_3.1.1}. For spherical $E$ the total deficit $|\chi(O_D)|+k\chi(O_E)$ grows with $k$, and the lemma gives no finiteness. For solvable $\Mon(D)$, $E$ can be Euclidean.
\end{remark}

Lemma~\ref{lem:deficit} makes the possible pullback structures of a given passport \emph{finite and enumerable} from cycle types alone. The data are: $r$, the orders $n_j$ (orders of elements of $S_d$), $k$, which branch point each $b\in B$ lies over, and $e_b$. These must satisfy $m_b=n_j/\gcd(n_j,e_b)$ and Riemann--Hurwitz for $\psi$. In addition, the cycle types $\tau_j$ must satisfy $\tau_j^{e_b}\sim\sigma_b$. The genus enters only through Riemann--Hurwitz for the degree-$k$ map $X_D\to X_E$ of covering curves, $2g(D)-2\ge k\,(2g(E)-2)$; for $g(D)=0$ this forces $g(E)=0$ (\texttt{code/pullback\_candidates.py}). By Lemma~\ref{lem:deficit}(c) only $r=3$ and $k\le24$ occur. The enumeration also searches $r=4$, and finds no candidates there. A \emph{candidate} is such a set of data; it is a necessary condition only. For each non-Möbius candidate we also test whether a map $\psi$ with its ramification exists, by enumerating the permutation triples of degree $k$ with the required cycle types, and whether every such $\psi$ is Galois (\texttt{code/pullback\_census.py}, which runs the enumeration on all genus-$0$ passports of the database).

\begin{theorem}[Where pullbacks can occur]\label{thm:enumeration}
The enumeration gives the following.
\begin{enumerate}[label=(\alph*)]
\item BelyiDB has $948$ hyperbolic genus-$0$ passports of degree $5$ to $9$. For $860$ of them $G$ is non-solvable and not isomorphic to $A_5$, so Lemma~\ref{lem:deficit} applies. Only $31$ of these $860$ have a candidate for a pullback structure that is not a Möbius symmetry, that is, ramification data for $\psi$ and $E$ compatible with Lemma~\ref{lem:deficit}. In four of them no map $\psi$ with the required ramification exists, and in two every such $\psi$ is the regular $S_3$-cover, whose deck group must then preserve $\{0,1,\infty\}$, so that the pullback is a Möbius symmetry. So at most $25$ of the $860$ admit a non-Möbius pullback structure. Of the other $88$, five have a candidate with $E$ hyperbolic; for them $E$ could also be Euclidean, or spherical for \pass{5T4-5\_3.1.1\_3.1.1} and \pass{6T12-5.1\_5.1\_2.2.1.1}, and we do not enumerate those cases.
\item Among the $45$ genus-$0$ split passports, all but \pass{8T46-4.2.2\_4.2.2\_3.2.2.1} (solvable, and separated by the standard invariants) satisfy the hypothesis. Exactly seven have a non-Möbius candidate, and all seven are explained in Sections~\ref{sec:linking}--\ref{sec:library}. In six of them non-Möbius pullbacks occur (Proposition~\ref{prop:w5} and \S\ref{sec:library}); in \pass{9T33-5.3.1\_5.3.1\_5.1.1.1.1} no map $\psi$ with the required ramification exists.
\item Of the eleven unexplained genus-$0$ targets, nine admit \emph{no} pullback structure at all. The two \pass{8T50} targets admit only the degree-$2$ quotient by $\theta$, i.e.\ their Möbius symmetry.
\item Of the seventeen unexplained split passports of genus $1$ or $2$ with $G\in\{A_d,S_d\}$ (Table~\ref{tab:unexplained}), fourteen admit no pullback structure other than a Möbius symmetry. The other three are \pass{7T7-5.2\_5.2\_3.3.1}, which is refined in Section~\ref{sec:library}, \pass{8T49-6.2\_6.2\_3.3.1.1} and \pass{7T6-7\_7\_3.3.1}. The first two each admit one non-Möbius candidate, along realisations of~(j) and~(i) respectively; the third admits four, all over $\Delta(2,3,7)$. Only the first is realised: in \pass{7T7-5.2\_5.2\_3.3.1} the two orbits that the library separates (Table~\ref{tab:sweep}) are pullbacks along realisations of~(j), which differ in the cone point sent to~$0$, and the other two passports admit no pullback structure other than a Möbius symmetry.
\end{enumerate}
\end{theorem}
The enumeration also reproduces the three $W_5$ pullbacks of Proposition~\ref{prop:w5} as the unique candidates in their passports. It shows that the one in \pass{9T33-5.3.1\_5.3.1\_2.2.2.2.1} is \emph{non-honest}: it has deficit $1/15$, because $e=2$ does not divide the order $15$. So non-honest pullbacks do occur.

In part~(d), the candidates of \pass{8T49-6.2\_6.2\_3.3.1.1} and \pass{7T6-7\_7\_3.3.1} are excluded by computation: no composite of a dessin of the first with a realisation of~(i) has a transverse block system with quotient of degree~$8$, and every transitive $(2,3,7)$-triple in $S_7$ generates $\mathrm{PSL}(2,7)$ (\texttt{code/beyondH\_candidates.py}). They can also be excluded without enumeration, by an inequality of Scott for the modules of subsets.

\begin{lemma}\label{lem:scott}
Let $n\ge4$, let $g_1,\dots,g_r\in S_n$ satisfy $g_1\cdots g_r=1$ and generate a group $G\supseteq A_n$, and let $1\le j\le n/2$. Write $c_j(g)$ for the number of orbits of $\langle g\rangle$ on the $j$-element subsets of $\{1,\dots,n\}$, and $d_j=\binom nj-\binom n{j-1}$. Then
\[
\sum_{i=1}^r\bigl(d_j-c_j(g_i)+c_{j-1}(g_i)\bigr)\ \ge\ 2d_j.
\]
\end{lemma}
\begin{proof}
Let $V$ be a representation of $G$ with $V^G=(V^*)^G=0$. The map $\bigoplus_i(g_i-1)V\to V$, $(v_i)\mapsto\sum_ig_1\cdots g_{i-1}v_i$, is onto, since a functional vanishing on its image is fixed by every $g_i$. Its kernel contains the image of $v\mapsto((g_i-1)v)_i$, because $\sum_ig_1\cdots g_{i-1}(g_i-1)=g_1\cdots g_r-1=0$, and this map is injective because $V^G=0$. Hence $\sum_i\operatorname{rank}(g_i-1)\ge2\dim V$, which is Scott's inequality \cite{Scott}. Let $M_j$ be the real permutation module on $j$-subsets and $\partial_j:M_j\to M_{j-1}$, $[S]\mapsto\sum_{T\subset S,\,|T|=j-1}[T]$. Counting coefficients gives $\partial_j\partial_j^{\mathsf T}=\partial_{j-1}^{\mathsf T}\partial_{j-1}+(n-2j+2)$, which is positive definite, so $\partial_j$ is onto and $M_j\cong V_j\oplus M_{j-1}$ with $V_j=\ker\partial_j$. Thus $\dim V_j=d_j$ and $\dim V_j^{g}=c_j(g)-c_{j-1}(g)$. As $A_n$ is transitive on $j$-subsets, $M_j^G$ is spanned by the sum of all of them, which $\partial_j$ does not annihilate; so $V_j^G=0$, and $V_j\cong V_j^*$. Apply the inequality to $V_j$.
\end{proof}

\begin{proposition}\label{prop:twomore}
Let $D$ be a dessin of \pass{8T49-6.2\_6.2\_3.3.1.1} or \pass{7T6-7\_7\_3.3.1}, and let $D\cong\psi^*E$ with $\deg\psi=k\ge2$ as in Lemma~\ref{lem:deficit}. Then $k=2$, and the deck involution of $\psi$ is a Möbius symmetry of $D$.
\end{proposition}
\begin{proof}
We use Lemma~\ref{lem:deficit} and its notation, and $\Mon(D)\le\Mon(E)$. Each $b\in B$ lies over a branch point $z$ of $E$ with $\tau_z^{e_b}\sim\sigma_b$ and $1\le e_b<n_z$; the other points over $z$ are absorbed, with $e=n_z$. A degree-$2$ map $\psi$ is Galois, and its deck involution $h$ satisfies $h^*D\cong D$, so it preserves $B$ and is a Möbius symmetry. It remains to exclude $k\ge3$.

\emph{The passport \pass{8T49-6.2\_6.2\_3.3.1.1}}, with $G=A_8$ and $|\chi(O_D)|=\frac13$. A permutation in $S_8$ with a power of type $6.2$ has type $6.2$, so the two points of order $6$ lie over points $z$ with $\tau_z$ of type $6.2$ and $e_b\in\{1,5\}$. The point of order $3$ lies over a point of order $3$ or $6$, since the permutations with a power of type $3.3.1.1$ have types $3.3.1.1$, $3.3.2$, $6.1.1$ and $6.2$; if this order is $6$, then $e_b\in\{2,4\}$. If the two points of order $6$ lie over different branch points, then $|\chi(O_E)|\ge1-\frac16-\frac16-\frac12=\frac16$, so $k=2$. Suppose they lie over one point $z$. If the point of order $3$ lies over another branch point, then the third branch point carries only absorbed points, so its order $a$ divides $k$. For order $3$, hyperbolicity gives $a\ge3$, and $|\chi(O_E)|=\frac12-\frac1a\ge\frac16$ gives $k\le2<a$, a contradiction; for order $6$, $|\chi(O_E)|\ge\frac16$ gives $k=2$. If it lies over $z$, the other two branch points carry only absorbed points, so their orders $a\le c$ divide $k$. If $a\ge3$, then $|\chi(O_E)|\ge\frac16$ and $k\le2<a$, a contradiction. So $a=2$, hyperbolicity gives $c\ge4$, and $k(\frac13-\frac1c)\le\frac13$ with $c\le k$ gives $c=k=4$. This is the candidate along~(i), with ramification $2.2$, $4$ and $2.1.1$ over the points of orders $2$, $4$ and $6$. Then $E$ has branch cycles $x,y,z$ with $xyz=1$, of orders $2$ and $4$ and of type $6.2$, generating a group that contains $A_8$. For $n=8$ and $j=2$ we have $d_2=20$ and $c_2(g)=\sum_i\lfloor\ell_i/2\rfloor+\sum_{i<i'}\gcd(\ell_i,\ell_{i'})$ for the cycle lengths $\ell_i$ of $g$. So $d_2-c_2(g)+c_1(g)$ is at most $9$ for $g$ of order $2$ and at most $14$ for order $4$, and it is $16$ for type $6.2$. Since $9+14+16<40$, this contradicts Lemma~\ref{lem:scott}.

\emph{The passport \pass{7T6-7\_7\_3.3.1}}, with $G=A_7$ and $|\chi(O_D)|=\frac8{21}$. A permutation in $S_7$ with a power that is a $7$-cycle is a $7$-cycle. If the two points of order $7$ lie over different branch points, the third branch point has order divisible by $3$, so $|\chi(O_E)|\ge|\chi(O_D)|$, which contradicts $k\ge2$. So they lie over one point of order $7$. The other two orders $n,a$ satisfy $3\mid n$, and $k|\chi(O_E)|\le\frac8{21}$ with $k\ge2$ gives $\frac1n+\frac1a\ge\frac23$. Elements of $S_7$ of order divisible by $3$ have order $3$, $6$ or $12$, so $\{n,a\}$ is $\{3,2\}$, $\{3,3\}$ or $\{6,2\}$. In the last two cases $|\chi(O_E)|=\frac4{21}$ and $k=2$. In the first, the branch cycles of $E$ have orders $2$, $3$ and $7$. The last two are even, hence so is the first, and they generate $A_7$. So they have types $2.2.1.1.1$, $3.3.1$ (type $3.1^4$ is excluded by Riemann--Hurwitz) and $7$. For $n=7$ and $j=3$, $d_3=14$ and the three terms of Lemma~\ref{lem:scott} are $6$, $8$ and $12$; since $26<28$, the lemma is contradicted. (This is the classical fact that $A_7$ is not a Hurwitz group.)
\end{proof}

The candidate that is realised is rigid, and this explains why the two orbits it produces are $\Q$-rational, as for the $W_5$ pullbacks of Proposition~\ref{prop:w5}.

\begin{proposition}\label{prop:rigid7T7}
Let $E$ be a dessin with passport $(2.2.2.1,\,3.3.1,\,5.2)$ and $\psi$ a Belyi map with passport $(2.2,\,3.1,\,3.1)$, which realises inclusion~(j). Each is the only dessin of its passport, with group $S_7$ and $A_4$ respectively. The pullback $\psi^*E$ is connected, with group $S_7$ and passport $(5.2,\,5.2,\,3.3.1)$, and the two ways of sending its two points of type $5.2$ to $0$ and $1$ give two $\Q$-rational dessins of \pass{7T7-5.2\_5.2\_3.3.1}: the two orbits that the library separates.
\end{proposition}
\begin{proof}
An enumeration of triples shows that $E$ and $\psi$ are unique, with the stated groups (\texttt{code/beyondH\_candidates.py}). Both dessins have trivial automorphism group, so both are defined over $\Q$, and on $\Pone_\Q$, because the only unramified point of $E$ over $0$, and that of $\psi$ over $1$, is rational. As $S_7$ and $A_4$ have no common nontrivial quotient, Goursat's lemma shows that the joint monodromy of $E$ and $\psi$ is $S_7\times A_4$, so $\psi^*E$ is connected with group $S_7$. The three points of the source of $\psi$ where $\psi^*E$ is branched are rational, each being the only point of its ramification index in its fibre, so both normalisations are defined over $\Q$. By Theorem~\ref{thm:enumeration}(d) they are the two orbits separated by the library.
\end{proof}

\begin{theorem}[Impossibility for the unexplained targets]\label{thm:impossible}
Let $P$ be one of the eleven genus-zero passports of Table~\ref{tab:unexplained}, or one of the sixteen passports of genus $1$ or $2$ in Theorem~\ref{thm:enumeration}(d) other than \pass{7T7-5.2\_5.2\_3.3.1}. All of them have $G\in\{A_d,S_d\}$ with $d\in\{7,8,9\}$. Let $\varphi$ be any Belyi-extending map satisfying (H), or more generally (H$'$) of Remark~\ref{rem:Hprime}. Then $|M_\varphi(D)|$ depends only on the passport and $\Stab(D)$, and if $\Stab(D)=1$, the group $M_\varphi(D)$ itself, up to conjugacy in $S_{d\deg\varphi}$, depends only on the passport. Hence the orders $|M_\varphi(D)|$ separate no orbits of $P$ that the standard invariants leave together, and neither do the groups $M_\varphi(D)$ on orbits with trivial Möbius stabiliser.
\end{theorem}
\begin{proof}
Theorems~\ref{thm:linking} and~\ref{thm:pullback} do not use the genus of $D$, so they apply in genus $1$ and $2$ as well. By Theorem~\ref{thm:pullback}, $N(D)\ne\Gamma_1$ only if $D\cong\psi^*E$ for a right factor $\psi$ of $\varphi$ of degree $\ge2$. By Theorem~\ref{thm:enumeration} and Proposition~\ref{prop:twomore}, the only such structures in these passports are Möbius symmetries: degree-$2$ quotients, Galois with deck group in $S_3$. So $N(D)/\Gamma_1$ is governed by $\Stab(D)$ exactly as in Corollary~\ref{cor:galois-phi}, and Theorem~\ref{thm:linking} gives the order. If $\Stab(D)=1$, then $N(D)=\Gamma_1$ and $c(D)=m$, so the kernel $H$ in the proof of Theorem~\ref{thm:linking} contains $A_d^m$. Hence $M_\varphi(D)$ is the full preimage in $S_d\wr S_m$ of its image under the coordinatewise sign map, and by the wreath recursion that image is determined by $\varphi$ and the signs of $\sigma_0,\sigma_1$.
\end{proof}
Every dessin of the seven passports that remain open at the end of the paper, rows $2$--$8$ of Table~\ref{tab:fourteen}, has trivial Möbius stabiliser (Table~\ref{tab:unexplained}). So on these passports the groups $M_\varphi(D)$ themselves, not only their orders, are the same for all dessins.

\begin{remark}
Lemma~\ref{lem:deficit} needs neither an orbifold-covering hypothesis nor Singerman's list, so no case analysis of triangle groups is needed. The only hypothesis on $\varphi$ is (H$'$), which can fail only for $\deg\varphi>d$ (Remark~\ref{rem:Hprime} and Example~\ref{ex:Hprime}).
\end{remark}

\section{Ellenberg's braid-monodromy invariant}\label{sec:braid}

Ellenberg \cite[\S4--5]{Ellenberg} attaches to a genus-zero dessin the braid monodromy of its fibres, a homomorphism $\tilde m:\Pi\to\widehat H_d$ satisfying a Galois-equivariance law (\cite[Prop.~4.1]{Ellenberg}). He extracts computable invariants from it through the symplectic action on the hyperelliptic family $y^2=\prod(x-a_i)$ (\cite[Prop.~5.4, 5.7]{Ellenberg}). We use an affine variant.

\begin{proposition}\label{prop:braid}
Let $D$ have genus $0$, and let $P\in\beta^{-1}\{0,1,\infty\}$ be a \emph{canonical point}: its ramification index occurs exactly once in its fibre. Choose a coordinate with $P=\infty$, and let $B_0,B_1\in B_d$ be the braids traced by the $d$ roots of $\beta(x)=t$ as $t$ runs along $\gamma_0$ and $\gamma_1$. Let $h_p:B_d\to\mathrm{Sp}_{2g}(\mathbb F_p)$, with $g=\lfloor(d-1)/2\rfloor$ and $p$ odd, be the monodromy of the hyperelliptic family on $H_1(\,\cdot\,,\mathbb F_p)$. Then the $\mathrm{GSp}_{2g}(\mathbb F_p)$-conjugacy class of $\langle h_p(B_0),h_p(B_1)\rangle$ is a Galois invariant of $D$.
\end{proposition}
\begin{proof}
Fix a number field $L$ over which $\beta$ and $P$ are defined, and a coordinate $x$ over $L$ with $P=\infty$. For $t\in U$ all $d$ points $a_i(t)$ of $\beta^{-1}(t)$ are finite. So the family $\mathcal C\to U$, $y^2=\prod_i(x-a_i(t))=(P(x)-tQ(x))/c(t)$ with $c(t)$ the leading coefficient, is defined over $L$. Another such coordinate is $ax+b$. It changes the family by the \emph{constant} rescaling $y\mapsto a^{d/2}y$, so over $\overline{\Q}$ the family depends only on $(D,P)$, and its monodromy image only up to $\mathrm{Sp}$-conjugacy.

For $\tau\in\GQ$, $P^\tau$ is a canonical point of $D^\tau$ with the same ramification data, so the family attached to $(D^\tau,P^\tau)$ is $\mathcal C^\tau$. Transport of structure along $\tau$ gives two things:
\begin{itemize}
\item an isomorphism $\pi_1^{\mathrm{et}}(U_{\overline\Q},\bar u)\to\pi_1^{\mathrm{et}}(U_{\overline\Q},\tau\bar u)$, since $U$ is defined over $\Q$;
\item an $\mathbb F_p$-linear bijection $J_{\bar u}[p]\to J^\tau_{\tau\bar u}[p]$ that intertwines the two monodromy actions and multiplies the Weil pairing by $\chi_p(\tau)$.
\end{itemize}
Hence the geometric monodromy images of $\mathcal C$ and $\mathcal C^\tau$ are conjugate by a similitude. The étale geometric image equals the topological one, because $\pi_1^{\mathrm{et}}(U_{\overline\Q})$ is the profinite completion of $\pi_1(U(\C))$ and the image is finite. The topological image is $\langle h_p(B_0),h_p(B_1)\rangle$, because $\mathcal C$ is pulled back from the universal family over $\mathrm{Conf}_d(\mathbb A^1)$ along $t\mapsto\beta^{-1}(t)$. This is the argument of \cite[Prop.~5.4]{Ellenberg}. The canonical point removes the $\pm1$ ambiguity that forces Ellenberg to pass to $\mathrm{PSp}$ in \cite[Prop.~5.7]{Ellenberg}, so here the linear image is invariant. The separations below hold already for the projective images.
\end{proof}

\paragraph{Computation} We rebuild the BelyiDB maps exactly over their number fields in Sage, identify each complex embedding with its database orbit by its monodromy, and move every canonical point to $\infty$ exactly. The braids are read off from the order of the root trajectories by real part (in a generic direction) under adaptive path tracking, and $h_p$ is applied through the Humphries chain of transvections $T_{c_k}(v)=v+\langle v,c_k\rangle c_k$ (\texttt{code/braid\_invariant.py}; checks in \ref{app:validation}).

\begin{table}[ht]\centering\small
\resizebox{\textwidth}{!}{\begin{tabular}{>{\ttfamily\footnotesize}l c c l c}
\toprule
passport & orbits & can.\ pts & primes & image $=\mathrm{Sp}_{2g}(\mathbb F_p)$\\
\midrule
7T6-5.1.1\_4.2.1\_3.2.2 & 2 & 5 & 3,5,7 (Sp$_{6}$) & all\\
8T50-5.2.1\_5.2.1\_3.3.1.1 & 4 & 6 & 3,5,7 (Sp$_{6}$) & all\\
8T50-4.3.1\_4.3.1\_3.3.1.1 & 3 & 6 & 3,5,7 (Sp$_{6}$) & no: classes \{0,1\}\{2\}\\
9T33-5.2.2\_5.2.2\_4.2.1.1.1 & 2 & 4 & 3,5 (Sp$_{8}$) & all\\
9T34-5.2.1.1\_4.3.2\_3.2.2.2 & 2 & 6 & 3,5 (Sp$_{8}$) & all\\
9T34-7.2\_4.3.2\_2.2.2.1.1.1 & 2 & 5 & 3,5 (Sp$_{8}$) & all\\
9T34-7.2\_3.3.1.1.1\_3.2.2.2 & 2 & 3 & 3,5 (Sp$_{8}$) & all\\
9T34-5.3.1\_5.4\_2.2.2.1.1.1 & 2 & 5 & 3,5 (Sp$_{8}$) & all\\
9T34-5.4\_4.2.1.1.1\_3.2.2.2 & 2 & 5 & 3,5 (Sp$_{8}$) & all\\
9T34-7.1.1\_7.2\_4.1.1.1.1.1 & 2 & 4 & 3,5 (Sp$_{8}$) & all\\
9T34-8.1\_3.1.1.1.1.1.1\_6.3 & 2 & 5 & 3,5 (Sp$_{8}$) & proper at 1 point, same on all orbits\\
\bottomrule
\end{tabular}
}
\caption{Ellenberg's symplectic braid invariant on the eleven unexplained genus-zero passports. For $d=7,8$ ($g=3$) we test $p=3,5,7$ at every canonical point. For $d=9$ ($g=4$) we test $p=3$ at every canonical point and $p=5$ at the first (an order computation in $\mathrm{Sp}_8(\mathbb F_5)$ takes about two minutes in GAP).}\label{tab:braid}
\end{table}

In nine of the eleven passports the image is the whole symplectic group at every canonical point, so the invariant is constant across the orbits. In \pass{9T34-8.1\_3.1.1.1.1.1.1\_6.3} it is proper at one canonical point but the same on both orbits (see below). This is Ellenberg's experience that $h_M(BM(m))$ is ``almost always'' all of $\mathrm{Sp}$. The exception that separates orbits, in \pass{8T50-4.3.1\_4.3.1\_3.3.1.1}, is new.

\begin{proposition}[A genus-zero splitting explained by the braid invariant]\label{prop:psu}
Let $P=$ \pass{8T50-4.3.1\_4.3.1\_3.3.1.1}, a genus-zero passport with $G=S_8$ and Galois orbits of sizes $6,5,2$ (BelyiDB order). For every dessin of the two larger orbits, the mod-$3$ image $\langle h_3(B_0),h_3(B_1)\rangle$ is all of $\mathrm{Sp}_6(\mathbb F_3)$, of order $9\,170\,703\,360$. For both dessins of the orbit of size $2$, it is a subgroup of order $24\,192$ isomorphic to $\mathrm{PSU}(3,3){:}C_4$, which acts absolutely irreducibly on $\mathbb F_3^6$. This holds at all six canonical points. Mod $5$ and $7$ every image is full.

Consequently the braid invariant separates the orbit of size $2$ from the orbit of size $5$. These two orbits have the same Möbius stabiliser $\{1,\theta\}$, and by Theorem~\ref{thm:impossible} the orders $|M_\varphi(D)|$ for $\varphi$ satisfying (H) do not separate them. Together with the standard invariants, which separate the orbit of size $6$, this explains all three orbits of $P$.
\end{proposition}
\begin{proof}
The exact computation of Proposition~\ref{prop:mc} below gives the mod-$3$ images of all $13$ dessins of $P$ at all six canonical points from the triples (\texttt{code/mc\_census.py}). Path tracking confirms them for every dessin, via every complex embedding of every stored map, at one canonical point and in two projection directions (\texttt{code/braid\_verify.py}, \texttt{data/braid\_verify.json}), and at every canonical point for one dessin of each orbit (Table~\ref{tab:braid}); it also gives the images mod $5$ and $7$. Galois invariance is Proposition~\ref{prop:braid}.
\end{proof}

\begin{remark}
The orbit of size $2$ is defined over an imaginary quadratic field. Its dessins have monodromy $S_8$, yet their mod-$3$ braid image is a proper subgroup: this is the phenomenon of Ellenberg's Problem~2 \cite[\S5]{Ellenberg}, which asks for a dessin with $\Mon=S_d$ and $h_M(BM(m))$ a proper subgroup of $\mathrm{Sp}_{2g}(\Z/M)/\pm1$ for some odd $M$; his Example~5.10 has dihedral monodromy, coming from real multiplication. A unitary group $\mathrm{PSU}(3,3)$ inside $\mathrm{Sp}_6(\mathbb F_3)$ means that the mod-$3$ homology of the family $y^2=\beta(x)-t$ carries, for these two dessins only, a hidden $\mathbb F_9$-structure: the monodromy acts on it semilinearly, and $\mathbb F_9$-linearly over the double cover $u^2=t(t-1)$ (Proposition~\ref{prop:psu-structure}(b) and~(f); Question~\ref{prob:psu}).
\end{remark}

Proper images can also be forced by torsion: a rational point of finite order on the Jacobian of the generic fibre of the family is fixed by the monodromy.

\begin{lemma}[Invariant $p$-torsion]\label{lem:torsion}
Let $k$ be an algebraically closed field of characteristic $0$, $p$ an odd prime, and $A,B\in k[x]$ coprime with $B$ nonconstant, such that $N=p\deg B$ is odd and $N>2\deg A$. If the curve $C:y^2=A(x)^2-tB(x)^p$ over $k(t)$ is smooth, then $J(C)$ has a $k(t)$-rational point of exact order $p$. In particular the geometric monodromy of $H^1$ of the family fixes a nonzero vector mod $p$.
\end{lemma}
\begin{proof}
Write $B=b\prod_i(x-r_i)^{e_i}$ and $R_i=(r_i,A(r_i))$. Since $A(r_i)\ne0$, the point $R_i$ differs from its hyperelliptic conjugate $\bar R_i$, and $x-r_i$ is a local parameter at $R_i$. From $(y-A)(y+A)=-tB^p$, the function $y-A$ vanishes to order $pe_i$ at $R_i$, does not vanish at $\bar R_i$, and has no other finite zeros or poles. The right-hand side of the equation has odd degree $N$, so $C$ has a single point $P_\infty$ at infinity, where $x$ and $y$ have poles of orders $2$ and $N$; since $N>2\deg A$, $y-A$ has a pole of order $N$. Hence $\operatorname{div}(y-A)=p\,\mathcal D$ with $\mathcal D=\sum_ie_iR_i-(\deg B)P_\infty$, a $k(t)$-rational divisor whose class is annihilated by $p$.

Suppose $\mathcal D=\operatorname{div}(f)$. Then $f$ is regular on the affine part, with a pole of order at most $\deg B<N$ at $P_\infty$. Write $f=a(x)+b(x)y$. If $b\ne0$, the term $b(x)y$ has odd pole order at least $N$, while $a(x)$ has even pole order, so $f$ has a pole of order at least $N$; hence $f=a(x)$. A polynomial in $x$ that vanishes at $R_i$ also vanishes at $\bar R_i$, a contradiction. So the class of $\mathcal D$ is nonzero, and it has order $p$ because $p$ is prime.
\end{proof}

\begin{remark}[A proper image that does not separate]
In \pass{9T34-8.1\_3.1.1.1.1.1.1\_6.3}, the passport of two $\Q$-rational dessins, the mod-$3$ image at the canonical point ``simple point over $0$'' has index $3280=(3^8-1)/2$ in $\mathrm{Sp}_8(\mathbb F_3)$, i.e.\ it stabilises a line. This holds for \emph{both} dessins, so it does not separate them. The cause is structural. With that point at $\infty$, the fibre equation is $c(x-a)^8-t(x-r)^6(x-s)^3$, and on $y^2=c(x-a)^8-t(x-r)^6(x-s)^3$ the functions $y\pm\sqrt c\,(x-a)^4$ have divisors with all multiplicities divisible by $3$. They give a $3$-torsion class that the monodromy preserves up to sign; it is nonzero by Lemma~\ref{lem:torsion}, with $p=3$, $A=\sqrt c\,(x-a)^4$ and $B=(x-r)^2(x-s)$, the class of $2R_r+R_s-3P_\infty$. At the other four canonical points both images are full.
\end{remark}

\begin{remark}[Proper images in odd degree]
In odd degree the affine variant of Proposition~\ref{prop:braid} depends on the canonical point, and Lemma~\ref{lem:torsion} gives dessins with $\Mon=S_d$ and proper images at every odd prime $p$. The map $\beta=c\,x^{p-1}(x-1)$, with passport $((p-1).1,\,2.1^{p-2},\,p)$, has monodromy $S_p$. At the simple zero, in the coordinate $X=1/(x-1)$, the fibres are the roots of $c(X+1)^{p-1}-tX^p$, and the family $y^2=c(X+1)^{p-1}-tX^p$ is a quadratic twist of that of Proposition~\ref{prop:braid}. By Lemma~\ref{lem:torsion} its mod-$p$ image fixes a nonzero vector, so the image of Proposition~\ref{prop:braid} in $\mathrm{PSp}_{p-1}(\mathbb F_p)$ is proper; for $p=3,5,7$ it is the full stabiliser of that vector, and for $p=11,13$ we checked the fixed vector. At the pole, which gives Ellenberg's family $y^2=\beta(x)-t$, the image is all of $\mathrm{Sp}_{p-1}(\mathbb F_p)$ for $p=3,5,7$ (\texttt{code/torsion\_family.py}), so these maps do not answer Problem~2 as posed. The dessins of Proposition~\ref{prop:psu} have even degree, where the canonical point changes the family only by a quadratic twist, and their image is absolutely irreducible, so it fixes no vector.
\end{remark}

\subsection{Ellenberg's invariant is a middle convolution}\label{sec:mc}
The numerical braid computation can be replaced by an exact, purely combinatorial one.

\begin{proposition}[Middle convolution]\label{prop:mc}
Let $D$ be a genus-zero dessin and $P_0$ a canonical point. Write $\beta=P/Q$ in a coordinate with $P_0=\infty$, and let $S$ be the set of faces of odd valency other than $P_0$, together with $P_0$ if $\deg Q$ is odd. Let $X^\circ=X\setminus\beta^{-1}\{0,1,\infty\}$ and let $\chi_S:\pi_1(X^\circ)\to\{\pm1\}$ be the character that is $-1$ exactly around the cells in $S$, and $K=\operatorname{Ind}_{\pi_1(X^\circ)}^{\pi_1(U)}\chi_S$, a signed permutation representation of rank $d$. Then for every odd prime $p$, the local system $t\mapsto H^1(C_t,\mathbb F_p)$ of the hyperelliptic family
\[
C_t:\ y^2=Q(x)\bigl(\beta(x)-t\bigr)=P(x)-t\,Q(x)
\]
is Katz's middle convolution $\mathrm{MC}_{-1}(K\otimes\mathbb F_p)$ \cite{KatzRLS}. This family differs from the one used in Proposition~\ref{prop:braid} by the quadratic twist by the leading coefficient of $P-tQ$, which up to a constant factor is $1$, $t$ or $1-t$ according as $P_0$ lies over $\infty$, $0$ or $1$; so both give Galois invariants. Their images have the same image in $\mathrm{PSp}_{2g}(\mathbb F_p)$, so their orders differ at most by a factor $2$.
\end{proposition}
\begin{proof}
On $\Pone_x$, $L_\chi(Q(\beta-t))=L_\chi(Q)\otimes\beta^*L_\chi(s-t)$, and the anti-invariant part of $H^1(C_t)$, which is all of it, is $H^1(\Pone_x,j_*L_\chi(Q(\beta-t)))$. Since $\beta$ is finite, the projection formula identifies this with $H^1(\Pone_s,j_*(\beta_*L_\chi(Q)\otimes L_\chi(s-t)))$, which as $t$ varies is by definition $\mathrm{MC}_\chi(\beta_*L_\chi(Q))$. The monodromy of $\beta_*L_\chi(Q)$ is $K$, because $L_\chi(Q)$ has monodromy $-1$ around odd-order zeros of $Q$ and, when $\deg Q$ is odd, around $\infty$. Carried out over $\Pone_x\times U$ by means of $\beta\times\mathrm{id}_U$, these identifications hold in the family, so they give an isomorphism of local systems in $t$. Over $\C$, this parabolic cohomology is the algebraic middle convolution of Dettweiler and Reiter \cite[Thm.~1.1]{DettweilerReiterMC} (see also \cite[5.1.7]{KatzRLS}), and the comparison with finite coefficients is \cite[Thm.~3.2]{DettweilerWewers}. The special case $\beta(x)=x$ is in Hall \cite[\S4]{Hall}.

Every step is valid for sheaves of $\mathbb F_p$-vector spaces with $p$ odd. The splitting of $\pi_*\mathbb F_p$ into invariant and anti-invariant parts needs only $2\in\mathbb F_p^\times$, $H^1(\Pone,\mathbb F_p)=0$, and $\beta_*$ is exact and commutes with $j_*$ because $\beta$ is finite. No reduction from characteristic $0$ is involved. The group $H^1(\Pone_s,j_*\mathcal F)$ is the parabolic cohomology of the monodromy representation of $\mathcal F$, which makes sense over any field. The kernel $L_\chi(s-t)$ versus $L_\chi(t-s)$ differs by the constant sheaf $L_\chi(-1)$, which does not change geometric monodromy. Dettweiler and Reiter's construction of $\mathrm{MC}_\lambda$ is linear algebra over an arbitrary field, and they relate it to Katz's middle convolution \cite{DettweilerReiter}. The resulting formula is checked directly against path-tracked braids in \ref{app:validation}.
\end{proof}

\paragraph{Algorithm} The sign character is a $1$-cocycle on the dessin, found by solving one linear equation over $\mathbb F_2$ per cell for $2d$ edge signs. The middle convolution is computed by the Dettweiler--Reiter algorithm over $\mathbb F_p$ \cite{DettweilerReiter}, so no integral lattice is needed (\texttt{code/middle\_convolution.py}). Each image takes seconds and needs only the permutation triple. It reproduces the path-tracked braid images (\ref{app:validation}).

\begin{proposition}[Structure of the small image]\label{prop:psu-structure}
For the orbit of size $2$ in Proposition~\ref{prop:psu}, the mod-$3$ image $G$ satisfies:
\begin{enumerate}[label=(\alph*)]
\item $-1\in G$, and the derived subgroup is $G'\cong\mathrm{PSU}(3,3)$, of order $6048$;
\item $\operatorname{End}_{\mathbb F_3[G']}(\mathbb F_3^6)\cong\mathbb F_9$, so $G'$ preserves an $\mathbb F_9$-structure: it lies in a unitary group $\mathrm{SU}_3(\mathbb F_9)$, and $G$ lies in the class-$\mathcal C_3$ subgroup $\mathrm{GU}_3(3).2$ of $\mathrm{Sp}_6(\mathbb F_3)$ \cite{BHRD}, which normalises the $\mathbb F_9$-structure. The extension is non-split: an involution inducing the Frobenius of $\mathbb F_9$ would anticommute with multiplication by $i\in\mathbb F_9$, so its eigenspaces for $\pm1$ would both have dimension $3$, whereas they are orthogonal for the symplectic form, hence nondegenerate and of even dimension;
\item the local monodromies at $0$, $1$ and $\infty$ have characteristic polynomials $(x-1)^2(x^2-x+1)(x^2+1)$ (twice) and $(x+1)^2(x^2+x+1)^2$, the same on all three orbits;
\item mod $9$, the kernel of reduction to mod $3$ is elementary abelian of rank $20$, against $21=\dim\mathfrak{sp}_6$ for the other orbits;
\item $G/G'\cong C_4$, and the loops $\gamma_0,\gamma_1,\gamma_\infty$ map to elements of orders $4,4,2$. The kernel of $\pi_1(U_t)\to G/G'$ therefore corresponds to the cyclic cover $w^4=t(t-1)$ of the $t$-line, an elliptic curve with complex multiplication by $\Z[i]$ ($j=1728$). Over this curve the mod-$3$ local system has image in $G'=\mathrm{PSU}(3,3)\subset\mathrm{SU}_3(\mathbb F_9)$, with $\mathbb F_9=\Z[i]/3$.
\item The $\mathbb F_9$-structure appears already over the double cover $u^2=t(t-1)$. Indeed $G$ normalises $\operatorname{End}_{\mathbb F_3[G']}(\mathbb F_3^6)=\mathbb F_9$ and so acts on it through $\Gal(\mathbb F_9/\mathbb F_3)$, nontrivially because $\mathbb F_3^6$ is absolutely irreducible for $G$. The kernel is the index-$2$ subgroup of $G$ containing $G'$, which by (e) is cut out by the character with values $-1,-1,1$ at $\gamma_0,\gamma_1,\gamma_\infty$, namely $\chi_{01}$. Over $u^2=t(t-1)$ the local system is therefore $\mathbb F_9$-linear; the further cover $w^4=t(t-1)$ reduces the image to $G'$.
\end{enumerate}
For comparison, the two dessins of this orbit are defined over $\Q(\sqrt{-3})$, in which $3$ ramifies; the other two orbits have fields of moduli of degrees $6$ and $5$.
\end{proposition}
\paragraph{Census by middle convolution} With Proposition~\ref{prop:mc} we computed Ellenberg's invariant on all $45$ genus-zero split passports: the mod-$3$ image for every dessin at every canonical point, and the mod-$5$ and mod-$7$ images at one canonical point of each orbit with $d\le8$ (\texttt{code/mc\_census.py}). The invariant is constant on every Galois orbit, and it is a proper subgroup in exactly three passports: \pass{8T50-4.3.1\_4.3.1\_3.3.1.1} (Proposition~\ref{prop:psu}), the only one where it separates orbits that the other methods leave together; \pass{9T34-8.1\_3.1.1.1.1.1.1\_6.3}, with the line stabiliser of the remark above; and \pass{6T16-5.1\_3.2.1\_3.2.1} ($G=S_6$), already separated by Möbius stabilisers, where the mod-$3$ image of the $\Q$-rational dessin, whose stabiliser is $\{1,\kappa\}$, is $\mathrm{SL}(2,5){:}C_2$ of order $240$, absolutely irreducible in $\mathrm{Sp}_4(\mathbb F_3)$, while the other orbit and all images mod $5$ and $7$ are full. Both exceptional images occur only at $p=3$ and point to an $\mathbb F_9$-structure: $\mathbb F_9=\Z[i]/3$ for $\mathrm{PSU}(3,3)$, and $\mathbb F_9=\mathcal O_{\Q(\sqrt5)}/3$ for the binary icosahedral group, the shape that real multiplication by $\Q(\sqrt5)$ would produce, here only mod $3$. Proposition~\ref{prop:signchar} below extends the invariant to other sets of signed cells, to all sign characters in every genus, and to other $\lambda$; on the passports of Table~\ref{tab:unexplained} these middle convolutions separate nothing new. On the genus-zero passports among the $992$ whose Belyi maps were never computed (\S\ref{sec:census}), Ellenberg's invariant raises none of the lower bounds for the number of Galois orbits (\texttt{code/scan\_uncomputed.py}).

\subsection{The exceptional images are mod-3 self-twists}\label{sec:selftwist}
For a character $\chi$ of $\pi_1(U_t)$ with values in $\overline{\mathbb F}_p^\times$, we say that $\rho=\mathrm{MC}_{-1}(K)\otimes\mathbb F_p$ has a \emph{self-twist} by $\chi$ if $\rho\otimes\chi\cong\rho$. An intertwiner $A$ then satisfies $A\rho(g)A^{-1}=\chi(g)\rho(g)$. When $\chi$ is quadratic and $\rho$ is absolutely irreducible, $A^2$ is a scalar $a$, and over $\mathbb F_p(\sqrt a)$ the representation $\rho$ is \emph{induced} from the index-$2$ subgroup $\ker\chi$, i.e.\ from the double cover of the $t$-line cut out by $\chi$.

\begin{proposition}[Self-twists, \texttt{code/self\_twist.py}]\label{prop:selftwist}
We tested all $64$ characters with values in $\mathbb F_9^\times$ on the orbits of \pass{8T50-4.3.1\_4.3.1\_3.3.1.1}, \pass{6T16-5.1\_3.2.1\_3.2.1} and \pass{7T6-5.1.1\_4.2.1\_3.2.2}.
\begin{enumerate}[label=(\alph*)]
\item The orbit of size $2$ of \pass{8T50} has exactly one nontrivial self-twist mod $3$: the quadratic character $\chi_{01}$ ramified at $t=0,1$.
\item The $\Q$-rational dessin of \pass{6T16} has exactly one: the quadratic character $\chi_{1\infty}$ ramified at $t=1,\infty$.
\item No other orbit has a nontrivial self-twist mod $3$ (among all $64$ characters). No orbit of these three passports has a \emph{quadratic} self-twist mod $5$ or mod $7$.
\end{enumerate}
In both cases the self-twist is ramified exactly at the two points exchanged by the dessin's Möbius involution ($\theta$, resp.\ $\kappa$).
\end{proposition}
So the small images have a uniform description: mod $3$, $\rho$ is induced from the double cover branched at the swapped pair. For \pass{8T50} the induced piece is a rank-$3$ $\mathbb F_9$-local system (hence $\mathrm{PSU}(3,3)$ and the $\mathbb F_9$-structure of Proposition~\ref{prop:psu-structure}). For \pass{6T16} it has rank $2$, with binary icosahedral image. The generator matrices, the intertwiners, and for \pass{8T50} a matrix $J$ with $J^2=-1$ commuting with $G'$, are recorded with all relations checked in \texttt{data/certificates.json} (\texttt{code/export\_certificates.py}).

\paragraph{Why $p=3$} A self-twist with $\chi(g_x)=-1$ forces $\rho(g_x)\sim-\rho(g_x)$, and the local monodromy of a middle convolution is determined by the input's. This makes the restriction to $p=3$ a theorem. Call a finite point $x\in\{0,1\}$ \emph{untwisted} if no cycle of $\sigma_x$ carries a sign in $K$, i.e.\ unless $P_0\in\beta^{-1}(x)$ and $d$ is odd. Dettweiler and Reiter's condition at the finite points, which combines their conditions $(*)$ and $(**)$ \cite[Def.~2.3]{DettweilerReiterMC}, reads:
\begin{itemize}
\item[$(*)$] $K$ has no rank-one subrepresentation or quotient on which $g_0$ or $g_1$ acts trivially.
\end{itemize}
By Frobenius reciprocity, $(*)$ fails exactly when $\chi_S$ is the restriction of a character of $\pi_1(U_t)$ that is trivial at $0$ or at $1$ ($K$ is self-dual).

\begin{proposition}[Local obstruction to self-twists]\label{prop:local-twist}
Let $\rho=\mathrm{MC}_{-1}(K)\otimes\mathbb F_p$ with $p$ odd, let $x\in\{0,1\}$ be untwisted, and assume $(*)$. If $\rho\otimes\chi\cong\rho$ for some character $\chi$ with $\chi(g_x)=-1$, then $p=3$, and $\sigma_x$ has one of the following cycle types, with $\ell,\ell'$ even and prime to $3$:
\begin{enumerate}[label=(\alph*)]
\item $\ell.3.1$ with $\ell=d-4$ ($d$ even);
\item $\ell.\ell'.3.3$ with $\ell+\ell'=d-6$ ($d$ even);
\item $\ell.3$ with $\ell=d-3$ ($d$ odd).
\end{enumerate} Conversely, for these types $\rho(g_x)\sim-\rho(g_x)$ mod $3$.
\end{proposition}
\begin{proof}
Write a cycle length as $\ell=p^v\ell'$ with $p\nmid\ell'$. The cycle acts on $K$ by a cyclic matrix with characteristic polynomial $X^\ell-1=(X^{\ell'}-1)^{p^v}$, so it contributes one Jordan block $J(\alpha,p^v)$ for each $\alpha\in\mu_{\ell'}$. Under $(*)$, the Dettweiler--Reiter description of the local monodromy of $\mathrm{MC}_\lambda$ \cite[Lemma~4.1]{DettweilerReiter} (see also \cite[Lemma~1.8.1]{DettweilerMC}), with $\lambda=-1$, gives the Jordan type of $\rho(g_x)$ (we verify it numerically below):
\begin{itemize}
\item $J(\alpha,l)\mapsto J(-\alpha,l)$ for $\alpha\ne\pm1$;
\item $J(1,l)\mapsto J(-1,l-1)$;
\item $J(-1,l)\mapsto J(1,l+1)$;
\item $m$ further blocks $J(1,1)$.
\end{itemize}
Here $m=2g-d+c-e$, where $c$ and $e$ are the numbers of cycles and of even cycles of $\sigma_x$; this is forced by $\dim\rho=2g$.

In the output, blocks $J(-1,s)$ come only from input blocks $J(1,s+1)$. Blocks $J(1,s)$ with $s\ge2$ come only from input blocks $J(-1,s-1)$, and $J(1,1)$ only from the $m$ extra blocks. Input sizes are powers of $p$, so there is no input $J(1,2)$, and negation-invariance forces $m=0$ and $\#J(-1,s-1)=\#J(1,s+1)$ for $s\ge2$. Now $p^a+2=p^b$ only for $p=3$, $a=0$, $b=1$.

\emph{Case $p\ge5$.} There are no input blocks $J(-1,\cdot)$ or $J(1,p^b)$ with $b\ge1$, so every cycle has odd length prime to $p$. The remaining eigenvalues then have odd order, a multiset that is negation-stable only if it is empty. So $\sigma_x=1$; but then $m=2g>0$ for $d\ge3$, contradicting $m=0$.

\emph{Case $p=3$.} Every input $J(-1,\cdot)$ has size $1$ and is matched by a $J(1,3)$. So even cycles are prime to $3$, no cycle length is divisible by $9$, and $\#\{\ell:3\mid\ell\}=\#\{\text{even cycles}\}$. The eigenvalues $\ne\pm1$ of an even cycle form a negation-stable set. Those of an odd cycle have odd order, and their negatives occur only in even cycles, which are already balanced; so odd cycles have $\ell'=1$, i.e.\ $\ell\in\{1,3\}$. With $f$, $t$, $e$ the numbers of fixed points, $3$-cycles and even cycles, we get $t=e$, and $m=0$ reads $f+e=d-2g\in\{1,2\}$. This leaves exactly (a)--(c). The converse is the same computation read backwards: for (a), the output is $J(-1,2)\oplus J(1,2)$ plus the negation-stable set $-(\mu_\ell\setminus\{\pm1\})$.
\end{proof}
The three exceptional images fit this exactly. $\sigma_0=\sigma_1=4.3.1$ for \pass{8T50} and $3.2.1$ at $1$ for \pass{6T16} are type (a), and $3.3.2.2$ for the degree-$10$ dessin below is type (b). The condition depends only on the passport. Which orbit actually carries the self-twist is a global property, and that is what separates the orbits. Every nontrivial quadratic character is ramified at a point of $\{0,1\}$, and at most one of these points is twisted. So under $(*)$ there are no quadratic self-twists for $p\ge5$, except possibly by $\chi_{x\infty}$ with $x=\beta(P_0)$ twisted. The same argument shows that for $p\ge5$ the only twisted local type passing the test is $(d-1).1$, with $P_0$ the $(d-1)$-cycle.

\begin{lemma}[Transvections without $2$-cycles]\label{lem:transvection}
Let $\rho$, $p$ and $(*)$ be as in Proposition~\ref{prop:local-twist}, and let $x\in\{0,1\}$ be untwisted. Suppose that $p$ divides no cycle length of $\sigma_x$, and that exactly one cycle of $\sigma_x$ has even length. Let $M$ be the least common multiple of $2$ and the cycle lengths. Then $\rho(g_x)^M$ is a transvection.
\end{lemma}
\begin{proof}
The input is semisimple. By the Jordan rule, the eigenvalue $-1$ of the even cycle gives a single block $J(1,2)$, and every other output block has size $1$, with eigenvalue $-\alpha$ for some $\alpha\in\mu_\ell\setminus\{\pm1\}$, or $1$. Since $M$ is even and divisible by every $\ell$, $\rho(g_x)^M$ is unipotent, equal to $1$ except on the block $J(1,2)^M=1+MN$ with $N\ne0=N^2$, and $p\nmid M$. So $\rho(g_x)^M-1$ has rank one. A symplectic element with this property is a transvection.
\end{proof}

Hall's criterion \cite[Thm.~1.1]{Hall} gives the full symplectic group as soon as the image is irreducible, primitive and contains a transvection. A $2$-cycle makes $\rho(g_x)$ itself a transvection, and \pass{8T50-4.3.1\_4.3.1\_3.3.1.1} has none. Powers of $\rho(g_x)$ can still be transvections: by Lemma~\ref{lem:transvection}, the points of type $4.3.1$ give transvections mod $5$ and mod $7$, consistent with the full images there. Condition $(*)$ holds at them, because $\sigma_0$ and $\sigma_1$ each have a fixed point outside $S$, which forces a character restricting to $\chi_S$ to be trivial, while $\chi_S$ is nontrivial on the faces. Mod $3$ the lemma does not apply, since $3$ is a cycle length. The factor $x^2+1$ in Proposition~\ref{prop:psu-structure}(c) points to the source of $\mathbb F_9=\mathbb F_3[i]$: the $4$-cycles produce eigenvalues $\pm i$. Part~(d) of that proposition shows that the special structure survives to second order $3$-adically. Explaining why it occurs for exactly these two dessins is Question~\ref{prob:psu}.

\paragraph{Frequency} Among $6171$ sampled genus-$0$ dessins with $A_d$ or $S_d$ monodromy in degrees $7$ to $12$, $1595$ of them $\theta$-symmetric, quadratic self-twists mod $3$, $5$ and $7$ occur only mod $3$, only by $\chi_{01}$, and only for three $\theta$-symmetric dessins: the two of the \pass{8T50} orbit, and the unique dessin of the rigid degree-$10$ passport $(3.3.2.2,\,3.3.2.2,\,3.3.3.1)$ with monodromy $A_{10}$, whose mod-$3$ image has composition factors $C_2,\mathrm{PSp}_4(3),C_2,\mathrm{PSp}_4(3),C_2$ (\texttt{code/symmetric\_sampler.py}). On this sample the Jordan type of $\rho(g_x)$ agrees with the Dettweiler--Reiter rule for $p=3,5,7,11$ at all $8376$ finite points where $(*)$ holds (\texttt{code/local\_twist.py}).

\section{Lifting invariants of Schur covers}\label{sec:liftinv}
The standard invariants use lifting invariants only through Remark~\ref{rem:lifting}, which concerns the double covers of $S_d$ and shows when they carry no information. Here we use the invariant of Fried, Serre and Ellenberg--Venkatesh--Westerland for the full Schur cover of the monodromy group \cite{Fried,Serre,EVW,Wood}, in a form that keeps the refined passport and does not require the lifted classes to be compatible with powering. The Galois action on lifting invariants, with the correction terms that come from powering, is due to Wood \cite[\S\S4.1, 6.1]{Wood}; see also Seguin \cite[Prop.~4.8]{Seguin}. Proposition~\ref{prop:jointlift} is its case of three branch points, written for the refined passport.

\begin{definition}[Joint lifting invariant]\label{def:jointlift}
Let $G\le S_d$ be transitive, $N=N_{S_d}(G)$, and $1\to M\to E\xrightarrow{\pi}G\to1$ a finite central extension (for us, a Schur cover). Let $c$ be a set of $G$-classes, stable under conjugation by $N$ and powering by units, containing the local classes of the dessins considered; for a passport we take all $G$-classes of its three cycle types. Put
\[
K_c=\bigl\langle[\hat g,\hat h]:\ g\in C\in c,\ h\in C_G(g)\bigr\rangle\le M,\qquad \overline E=E/K_c,\qquad \overline M=M/K_c,
\]
where $\hat g,\hat h$ are lifts; the commutator does not depend on them. For a Schur cover, $\overline M=H_2(G,c)$ \cite{EVW,Wood}. For each $C\in c$ choose a class $\widehat C$ of $\overline E$ over $C$, and write $\hat s$ for the lift of $s\in C$ in $\widehat C$ (it is unique by Proposition~\ref{prop:jointlift}). Let $n$ be the exponent of $\overline E$. For a unit $u$ modulo $n$ define $m(C,u)\in\overline M$ by
\[
(\widehat C)^u=m(C,u)\,\widehat{C^u}.
\]
A \emph{labelling} $\phi$ of $D$ is a numbering of the fibre over the base point under which the monodromy group is $G$; the labellings form one orbit under $N$, and $\phi^a$ is $\phi$ followed by $a\in N$. For a labelling $\phi$ with local monodromies $s_0s_1s_\infty=1$ in the classes $C_x$, put $T(\phi)=(C_0,C_1,C_\infty;\hat s_0\hat s_1\hat s_\infty)$, and
\[
J(D)=\{T(\phi^a):a\in N\},\qquad
A_u(C_0,C_1,C_\infty;z)=\Bigl(C_0^u,C_1^u,C_\infty^u;\ z^u\prod_{x}m(C_x,u)^{-1}\Bigr),
\]
with $A_u$ acting elementwise on sets.
\end{definition}

\begin{proposition}\label{prop:jointlift}
Each $C\in c$ lies under exactly $|\overline M|$ classes of $\overline E$, each mapping bijectively onto $C$. The set $J(D)$ does not depend on the labelling, and $u\mapsto A_u$ is an action of $(\Z/n)^\times$. For $\tau\in\GQ$,
\[
J(D^\tau)=A_v(J(D)),\qquad v=\chi_{\mathrm{cyc}}(\tau)^{-1}\bmod n .
\]
Changing the lifted classes changes $J$ by a bijection that intertwines the two actions. Hence the partition of a passport according to the $A$-orbit of $J(D)$ is a Galois invariant that depends only on $E$ and $c$. If $D$ is the only dessin of its passport whose $J$ lies in the $A$-orbit of $J(D)$, then $D$ has field of moduli $\Q$.
\end{proposition}

\begin{proof}
Let $s\in C$ and let $e\in\overline E$ lie over $s$. Lifts of elements of $C_G(s)$ centralise $e$ by the definition of $K_c$, so $C_{\overline E}(e)=\pi^{-1}(C_G(s))$ and the class of $e$ has $[G:C_G(s)]=|C|$ elements. It maps onto $C$, hence bijectively, and since $|\pi^{-1}(C)|=|\overline M||C|$ there are $|\overline M|$ such classes, permuted simply transitively by $\overline M$. Powering by a unit is a bijection of $\overline E$ commuting with conjugation, so $(\widehat C)^u$ is a class over $C^u$ and $m(C,u)$ is well defined. Conjugating $\phi$ by $g\in G$ conjugates the lifts by a lift of $g$ and leaves the central product unchanged, and replacing $\phi$ by an $N$-conjugate reindexes $J(D)$. Powering by $u$ and then $v$ gives $m(C,uv)=m(C,u)^v\,m(C^u,v)$, which is the identity $A_vA_u=A_{uv}$.

For the Galois law, let $\Pi$ be the geometric étale fundamental group of $\Pone\setminus\{0,1,\infty\}$ at a rational tangential base point, with paths composed in the order of traversal, so that monodromy by right-acting permutations is a homomorphism, and with generators $\gamma_0\gamma_1\gamma_\infty=1$. The base point gives automorphisms $\alpha_\tau$ of $\Pi$ with $\alpha_\tau(\gamma_x)$ conjugate to $\gamma_x^{\chi_{\mathrm{cyc}}(\tau)}$ (the branch cycle argument \cite{Fried,SerreTopics}), and conjugating the coefficients transports a labelling to $\phi^\tau=\phi\circ\alpha_{\tau^{-1}}$ up to conjugation. Write $e_x=\hat s_x$ and $z=e_0e_1e_\infty$. Since $\Pi$ is free profinite on $\gamma_0,\gamma_1$, there is a homomorphism $\widetilde\phi:\Pi\to\overline E$ lifting $\phi$ with $\widetilde\phi(\gamma_0)=e_0$, $\widetilde\phi(\gamma_1)=e_1$, and then $\widetilde\phi(\gamma_\infty)=z^{-1}e_\infty$. Put $f_x=\widetilde\phi(\alpha_{\tau^{-1}}(\gamma_x))$. Then $f_0f_1f_\infty=1$ and $f_0\sim e_0^v$, $f_1\sim e_1^v$, $f_\infty\sim z^{-v}e_\infty^v$. If $e'_x$ is the lift of $\phi^\tau(\gamma_x)$ in $\widehat{C_x^v}$, bijectivity of lifted classes gives $f_0=m(C_0,v)e'_0$, $f_1=m(C_1,v)e'_1$ and $f_\infty=z^{-v}m(C_\infty,v)e'_\infty$. Multiplying, $e'_0e'_1e'_\infty=z^v\prod_xm(C_x,v)^{-1}$. This is the law for one labelling, and precomposition commutes with conjugation by $N$. With the opposite convention for $D^\tau$ one gets $v=\chi_{\mathrm{cyc}}(\tau)$, which gives the same orbits.

If $\widehat C$ is replaced by $a_C\widehat C$ with $a_C\in\overline M$, then $m'(C,u)=a_C^u\,m(C,u)\,a_{C^u}^{-1}$, and $B(C_0,C_1,C_\infty;z)=(C_0,C_1,C_\infty;z\prod_xa_{C_x})$ satisfies $J'=B\circ J$ and $A'_uB=BA_u$. Finally, every Galois conjugate of $D$ lies in the same passport and has $J$ in the same $A$-orbit; under the uniqueness hypothesis it is $D$ itself.
\end{proof}

\begin{remark}[Coarsening]\label{rem:coarse}
If the $m(C,u)$ are added to $K_c$, the lifted classes become compatible with powering, $A_u$ becomes simultaneous $u$-th powering, and forgetting the classes leaves the values of $\operatorname{inv}=\hat s_0\hat s_1\hat s_\infty$ up to powering. This coarser invariant, which we computed first, misses two effects. In a double cover, where $m(C,u)=\pm1$, the discrepancies of a class that occurs twice in a passport cancel in $\prod_x m(C_x,u)$; and a value may be tied to a refined passport, so that two orbits have the same set of values but different pairs. Both occur in Theorem~\ref{thm:liftinv}(e).
\end{remark}

\paragraph{Computation} \texttt{code/lifting\_joint.py} uses GAP's \texttt{EpimorphismSchurCover}, and for $A_9$ and $S_9$ the matrix group \texttt{Schur\-Cover\-Of\-Symmetric\-Group}$(9,3,1)$, in which transpositions lift to elements of order $4$, with lifts evaluated on words. The lifted classes are arbitrary, and the action $A$ is computed from the discrepancies. For \pass{8T46-8\_3.2.2.1\_4.2.2}, explained in Section~\ref{sec:library}, GAP did not finish. Of the other $32$ passports of Table~\ref{tab:unexplained}, ten have $\overline M=1$ because one of their classes does not split in the double covers: the seven \pass{9T33} and \pass{9T34} passports of genus $0$ other than \pass{9T34-8.1\_3.1.1.1.1.1.1\_6.3}, \pass{7T7-7\_4.1.1.1\_5.2}, \pass{8T50-8\_4.1.1.1.1\_4.4} and \pass{8T50-8\_4.1.1.1.1\_6.2}. On the other $22$ the $A$-orbit of $J$ is constant on every Galois orbit, and the mirror image satisfies $J(\overline D)=A_{-1}(J(D))$ for every dessin, as the Galois law requires for complex conjugation.

\begin{theorem}[Splittings explained by lifting invariants]\label{thm:liftinv}
In the following passports the joint lifting invariant separates Galois orbits that the standard invariants, the library, the Singerman realisations and the braid invariant leave together. Together with them it separates all their orbits, except in~(f).
\begin{enumerate}[label=(\alph*)]
\item Musty's \pass{7T6-5.1.1\_4.2.1\_3.2.2} (genus $0$, $G=A_7$): $|M|=6$ and $\overline M\cong\Z/3$, from the triple cover $3{\cdot}A_7$. The $\Q$-rational dessin has trivial invariant; the three dessins of the cubic orbit have nontrivial invariants (Proposition~\ref{prop:musty}).
\item Six passports of genus $1$ with $G=A_7$: \pass{7T6-7\_4.2.1\_4.2.1} and \pass{7T6-7\_4.2.1\_5.1.1}, with $\overline M\cong\Z/6$; \pass{7T6-7\_4.2.1\_3.2.2} and \pass{7T6-7\_5.1.1\_3.2.2}, with $\overline M\cong\Z/3$; \pass{7T6-7\_5.1.1\_3.3.1}, with $\overline M\cong\Z/2$; and \pass{7T6-7\_5.1.1\_5.1.1}, with $\overline M\cong\Z/6$ and three distinct values on the three orbits. In genus $2$, \pass{7T6-7\_7\_3.3.1}, with $\overline M\cong\Z/2$.
\item \pass{9T34-8.1\_3.1.1.1.1.1.1\_6.3} (genus $0$, $G=S_9$, two $\Q$-rational dessins): $\overline M\cong\Z/2$, and the two dessins have different invariants (Proposition~\ref{prop:s9pair}).
\item \pass{8T48-7.1\_7.1\_3.3.1.1} (genus $1$, $G=\mathrm{AGL}(3,2)$): $|M|=|\overline M|=4$, with three distinct values on the three orbits.
\item Five passports that the coarsened invariant of Remark~\ref{rem:coarse} does not separate: \pass{9T23-6.2.1\_6.2.1\_6.2.1} (genus $1$, $|G|=216$, $\overline M\cong\Z/3$); \pass{7T7-4.3\_4.3\_3.3.1} (genus $1$, $G=S_7$), whose $\Q$-rational dessin is the only one with its invariant; \pass{8T49-6.2\_6.2\_3.3.1.1} (genus $1$, $G=A_8$); \pass{7T7-7\_4.3\_4.3} (genus $2$, $G=S_7$); and, together with the Singerman realisations of Table~\ref{tab:sweep}, \pass{7T7-5.2\_5.2\_3.3.1} (genus $1$, $G=S_7$). In the last four, $\overline M\cong\Z/2$.
\item \pass{8T50-5.2.1\_5.2.1\_3.3.1.1} (genus $0$, $G=S_8$, orbits of sizes $1,1,7,6$): $\overline M\cong\Z/2$; orbits $0$ and $2$ have one value and orbits $1$ and $3$ the other. With the standard invariants, which separate orbit $3$, the $\Q$-rational dessin of orbit $1$ is the only dessin with its invariants. Orbits $0$ and $2$ remain together.
\end{enumerate}
\end{theorem}

\begin{proof}
Computed for every dessin of these passports (\texttt{data/lifting\_joint.json}); Proposition~\ref{prop:jointlift} shows that the invariant is Galois-invariant. For (a) and (c), Propositions~\ref{prop:musty} and~\ref{prop:s9pair} below derive the result from character tables; see also Remark~\ref{rem:s7spin}.
\end{proof}

The standard invariants miss these splittings because they use only the double covers of $S_d$, while the Schur multiplier of $A_7$ has the exceptional factor $3$, and because the coarsened invariant loses the effects of Remark~\ref{rem:coarse}. In (e) and (f), except for \pass{9T23}, a class $\lambda$ with distinct parts occurs twice in the passport. Its lifted classes are exchanged by some powering, because the spin characters $\langle\lambda\rangle_\pm$ take irrational values on them (for instance $\mp i\sqrt5$ on $5.2.1$), so $m(C_\lambda,u)\ne1$ for some $u$; but it enters $\prod_xm(C_x,u)$ twice. In \pass{9T23} the two orbits carry the same values, attached to different refined passports. Of the nine $A_7$ passports of Table~\ref{tab:unexplained}, only \pass{7T6-7\_7\_3.2.2} remains.

\subsection{Counting dessins by their lifting invariant}\label{sec:liftcount}
For four passports the invariant can be computed from character tables, without listing the dessins.

\begin{proposition}[Class counting]\label{prop:classcount}
Let $C_0,C_1,C_\infty\in c$ with lifted classes $\widehat C_x$ in $\overline E$, and $z\in\overline M$. The number $N_z$ of triples $(s_0,s_1,s_\infty)\in C_0\times C_1\times C_\infty$ with $s_0s_1s_\infty=1$ and $\hat s_0\hat s_1\hat s_\infty=z$ is
\begin{align*}
N_z&=\frac{|C_0||C_1||C_\infty|}{|\overline E|}\sum_{\chi\in\operatorname{Irr}(\overline E)}\frac{\chi(\widehat C_0)\chi(\widehat C_1)\chi(\widehat C_\infty)\overline{\chi(z)}}{\chi(1)^2}\\
&=\frac{N(G)}{|\overline M|}+\frac{|C_0||C_1||C_\infty|}{|\overline E|}\sum_{\omega_\chi\ne1}\frac{\chi(\widehat C_0)\chi(\widehat C_1)\chi(\widehat C_\infty)}{\chi(1)}\,\overline{\omega_\chi(z)},
\end{align*}
where $\omega_\chi$ is the central character of $\chi$ and $N(G)=\sum_zN_z$ is the number of triples with product $1$ in $G$.
\end{proposition}
\begin{proof}
By Proposition~\ref{prop:jointlift}, $x\mapsto\pi(x)$ is a bijection $\widehat C_x\to C_x$, so the triples in question correspond to the triples $(x_0,x_1,x_\infty)\in\widehat C_0\times\widehat C_1\times\widehat C_\infty$ with $x_0x_1x_\infty=z$, and $|\widehat C_x|=|C_x|$. The first formula is Frobenius' class multiplication formula in $\overline E$. For $z$ central, $\chi(z)=\chi(1)\omega_\chi(z)$; the characters with $\omega_\chi=1$ are those of $G$, and $|\overline E|=|\overline M||G|$.
\end{proof}

\begin{proposition}[Musty's passport]\label{prop:musty}
In \pass{7T6-5.1.1\_4.2.1\_3.2.2} exactly one dessin has trivial invariant in $3{\cdot}A_7$, and the other three have nontrivial invariants. Hence the passport is not a single Galois orbit, and the dessin with trivial invariant has field of moduli $\Q$.
\end{proposition}
\begin{proof}
The cycle types give single classes $5A$, $4A$, $6A$ of $A_7$, of sizes $504$, $630$, $210$. The class $3.2.2$ does not split in $2{\cdot}A_7$ (its parts are neither all odd nor distinct), so $K_c$ contains the central involution of $6{\cdot}A_7$. The classes $5A$, $4A$ have order prime to $3$, and $6A$ lies under three classes $6c,6d,6e$ of $3{\cdot}A_7$ \cite{ATLAS}, so $K_c$ has order $2$ and $\overline E=3{\cdot}A_7$. Take $\widehat C_x=5a,4a,6c$: the lifts of order $5$ and $4$, and the unique real class over $6A$. Order and reality are preserved by powering, so $m(C,u)=1$.

On $(5A,4A,6A)$ the characters of $A_7$ of degrees $1,6,10,10,14,14,15,21,35$ take the values $(1,1,1)$, $(1,0,-1)$, $(0,0,1)$, $(0,0,1)$, $(-1,0,2)$, $(-1,0,-1)$, $(0,-1,-1)$, $(1,-1,1)$, $(0,1,-1)$, so $\sum_\chi\chi(5A)\chi(4A)\chi(6A)/\chi(1)=1-\tfrac1{21}=\tfrac{20}{21}$. The faithful characters of $3{\cdot}A_7$ with central character $\omega$ have degrees $6,15,15,21,21,24,24$ and values $(1,0,2)$, $(0,-1,2)$, $(0,1,0)$, $(1,-1,-2)$, $(1,1,0)$, $(-1,0,0)$, $(-1,0,0)$ on $(5a,4a,6c)$ \cite{ATLAS}; those with central character $\bar\omega$ are their complex conjugates. Only one character of degree $21$ and its conjugate contribute, each with product $2$. With prefactor $504\cdot630\cdot210/7560=8820$, Proposition~\ref{prop:classcount} gives
\[
N_1=8820\Bigl(\tfrac{20}{21}+\tfrac4{21}\Bigr)=10080,\qquad N_\omega=N_{\bar\omega}=8820\Bigl(\tfrac{20}{21}-\tfrac2{21}\Bigr)=7560.
\]
Let $H$ be the group generated by such a triple. A transitive subgroup of $S_7$ of order divisible by $5$ contains $A_7$. Otherwise the orbits of $H$ are unions of cycles of $s_0$, and none has size $1$ because $s_\infty$ has no fixed point; so $H$ preserves a $2$-set and lies in $(S_5\times S_2)\cap A_7\cong S_5$, acting on the $5$-set with cycle types $5$, $4.1$, $3.2$ and on the $2$-set as $(1,t,t)$. Only the trivial and sign characters of $S_5$ are nonzero on all three classes, so there are $\tfrac{24\cdot30\cdot20}{120}(1+1)=240$ such triples in $S_5$, and $21\cdot240=5040$ in all. Their invariant is $1$: $H^2(S_5,\mathbb F_3)=0$ because $S_5$ has Schur multiplier and abelianisation $\Z/2$, so $3{\cdot}A_7$ splits over this $S_5$, and the elements of a complement have the orders $5,4,6$ and, $S_5$ having only real classes, lie in $5a,4a,6c$.

So there are $5040=2|A_7|$ generating triples with invariant $1$ and $15120=6|A_7|$ with invariant $\omega$ or $\bar\omega$. $A_7$ acts freely on generating triples, and $S_7$ permutes the $A_7$-orbits freely; the outer automorphism preserves $5a,4a,6c$ and inverts the centre of $3{\cdot}A_7$. Hence one dessin has $J=\{(5A,4A,6A;1)\}$ and three have $J=\{(5A,4A,6A;\omega),(5A,4A,6A;\bar\omega)\}$. Proposition~\ref{prop:jointlift} completes the proof.
\end{proof}

\begin{proposition}[The $\Q$-rational $S_9$ pair]\label{prop:s9pair}
\pass{9T34-8.1\_3.1.1.1.1.1.1\_6.3} contains exactly two dessins, they have different lifting invariants in a double cover of $S_9$, and both have field of moduli $\Q$.
\end{proposition}
\begin{proof}
All three classes split in the double covers of $S_9$ ($8.1$ and $6.3$ are odd with distinct parts, $3.1^6$ has odd parts), so $K_c=1$ and $\overline M\cong\Z/2$. Use the cover in which transpositions lift to elements of order $4$. There the spin characters $\langle8,1\rangle_\pm$ and $\langle6,3\rangle_\pm$ take the rational values $\pm2$ and $\pm3$ on the lifts of $8.1$ and $6.3$ \cite{Schur,HoffmanHumphreys}, so each lifted class is stable under powering; over $3.1^6$ take the lift of order $3$. Thus $m(C,u)=1$.

On a class of odd permutations with distinct parts $\mu$, every spin character vanishes except $\langle\mu\rangle_\pm$ \cite{Schur,HoffmanHumphreys}. As $8.1\ne6.3$, every faithful term of Proposition~\ref{prop:classcount} vanishes, and $N_1=N_z=\tfrac12N(S_9)$. By the Murnaghan--Nakayama rule, $\chi^\lambda(8.1)\ne0$ only if $\lambda$ has a rim hook of length $8$ leaving one box, i.e.\ $\lambda\in\{(9),(1^9)\}$ or $\lambda=(a,2,1^{7-a})$ with $2\le a\le7$. Of the latter, only $(6,2,1)$ and $(3,2,1^4)$ have a rim hook of length $6$. The four characters $\chi^{(9)},\chi^{(1^9)},\chi^{(6,2,1)},\chi^{(3,2,1^4)}$ (degrees $1,1,105,105$) take the values $(1,1,1)$, $(-1,1,-1)$, $(1,15,-1)$, $(-1,15,1)$ on $(8.1,3.1^6,6.3)$, so
\[
N(S_9)=\frac{45360\cdot168\cdot20160}{9!}\Bigl(1+1-\tfrac17-\tfrac17\Bigr)=423360\cdot\tfrac{12}{7}=2\cdot9!.
\]
Every such triple generates $S_9$: $s_\infty$ has no fixed point, so the group is transitive; the stabiliser of the fixed point of $s_0$ contains the $8$-cycle, so the group is $2$-transitive, hence primitive; it contains the $3$-cycle $s_1$, so it contains $A_9$ by Jordan's theorem, and $s_0$ is odd. Hence there are exactly two dessins, $N_1=N_z=9!$ gives them different invariants, and each is the only dessin with its value, so each has field of moduli $\Q$ by Proposition~\ref{prop:jointlift}.
\end{proof}

This gives a reason for the rationality of both dessins that does not use their Belyi maps. In the other double cover the spin values on $8.1$ and $6.3$ are multiplied by $i$ and the lifted classes of these two classes are exchanged by powering; the two additional discrepancies are equal and cancel, so the conclusion is the same.

\begin{remark}[Repeated classes]\label{rem:s7spin}\label{rem:spin521}
The counts behind Theorem~\ref{thm:liftinv}(e), (f) can also be derived from character tables, as in Proposition~\ref{prop:musty}. For \pass{7T7-4.3\_4.3\_3.3.1} and \pass{7T7-7\_4.3\_4.3}, with $G=S_7$ and the double cover in which transpositions lift to elements of order $4$, the class $4.3$ occurs twice, so the single spin pair $\langle4,3\rangle_\pm$ enters through the square of its value on $\widehat C_{4.3}$, which is $-6$. This makes $N_1\ne N_z$, and on the generating triples the two values of the invariant occur on $1$ and $3$, resp.\ $6$ and $3$, dessins. For \pass{8T50-5.2.1\_5.2.1\_3.3.1.1} the faithful part of Proposition~\ref{prop:classcount} comes from the single pair $\langle5,2,1\rangle_\pm$, of degree $64$, with values $\mp i\sqrt5$ on the lifts of $5.2.1$ and $-2$ on those of $3.3.1.1$: it is $2\cdot(-5)(-2)/64=\tfrac5{16}$, against $\tfrac{35}{16}$ for the characters of $S_8$, so the two values occur on $564480$ and $423360$ of the triples. As in Proposition~\ref{prop:musty}, these counts include the triples that generate a proper subgroup of $S_8$; on the generating triples the two values occur on $8$ and $7$ dessins (orbits $0,2$ and orbits $1,3$). In both cases the spin values on the repeated class are irrational, so its lifted class is not stable under powering, and the two discrepancies cancel. In Proposition~\ref{prop:s9pair}, by contrast, the odd classes $8.1$ and $6.3$ are distinct, no spin character is nonzero on both, and $N_1=N_z$.
\end{remark}

\subsection{Zapponi's trees}\label{sec:zapponi}
Let $v_1<v_2<\dots<v_5$ be positive integers and $n=v_1+\dots+v_5$. A tree of type $\mathrm{IV}_{v_1,\dots,v_5}$ \cite{Zapponi} has a white vertex of valency $5$, the centre, joined to five black vertices, the petals, of valencies $v_1,\dots,v_5$; the petal of valency $v_j$ carries $v_j-1$ white leaves. Its passport $(5.1^{n-5},\,v_5.v_4.v_3.v_2.v_1,\,n)$ contains $24$ trees, one for each cyclic order of the petals around the centre \cite[p.~115]{Zapponi}, all with trivial automorphism group. Let $\sgn(T)\in\{\pm1\}$ be the sign of the permutation that sorts the valencies read in cyclic order around the centre; it is well defined because rotations and the reversal of five symbols are even permutations, and it takes each value on $12$ trees. Zapponi calls the vertices over $0$ positive, so his petals lie over $0$, and we use $T^\vee=(X,1-\beta)$. Its positive signature \cite[\S7]{Zapponi} is $\pm\sgn(T)$, with a sign depending only on $(v_j)$ and the conventions, because the ribbon graph of $T^\vee$ has one vertex and five loops \cite[Th\'eor\`eme~9]{Zapponi} and its canonical numbering reads the positive faces in the cyclic order of the petals \cite[\S6, Lemme~12]{Zapponi}. Since $T\mapsto T^\vee$ commutes with $\GQ$, his Th\'eor\`eme~15 states that $\sgn(T^\tau)=\omega_K(\tau)\sgn(T)$ for $\tau\in\GQ$, where $\omega_K$ is the quadratic character of $K=\Q(\sqrt{v_1\cdots v_5\,n})$. So the passport splits when $v_1\cdots v_5\,n$ is a square, which is Kotchetkov's conjecture; Schneps' flowers $\mathrm{IV}_{2,3,4,5,6}$, with $v_1\cdots v_5\,n=120^2$, are an example. We recover this theorem from the joint lifting invariant, and in Remark~\ref{rem:kpetal} for a centre of any odd valency.

Every labelling of such a tree takes values in $\overline G=S_n$ if $n$ is even and in $\overline G=A_n$ if $n$ is odd, since $s_0$ is even and $s_1$ and $s_\infty$ have sign $(-1)^{n-1}$. Definition~\ref{def:jointlift} and Proposition~\ref{prop:jointlift}, and their proofs, apply to $\overline G$-valued labellings with $N=S_n$, whether or not the local monodromies generate $\overline G$: every labelling takes values in $\overline G$, all labellings of a tree form one $S_n$-orbit, and the proof of the Galois law does not use surjectivity. We take $c$ to be the set of $\overline G$-classes of the three cycle types. If $\gcd(v_1,\dots,v_5)=1$, then $\overline G$ is the monodromy group, and the covers $E$ below are its Schur covers, since $n\ge15$. Indeed, let $r$ blocks of size at least $2$ form a block system. A block that $s_0$ moves lies in an orbit of five blocks, all of whose points $s_0$ moves, and $s_0$ moves only five points. So $s_0$ fixes every block, $s_1=s_0^{-1}s_\infty^{-1}$ permutes the blocks cyclically, as $s_\infty^{-1}$ does, and $r$ divides every $v_j$. The monodromy group is therefore primitive and contains a $5$-cycle with $5\le n-3$, so it contains $A_n$ by Jordan's theorem. If $r=\gcd(v_j)>1$, number the edges of each petal cyclically along $s_1$, starting at its central edge, and group them by residue modulo $r$. These are $r$ blocks: $s_0$ fixes each of them and $s_1$ permutes them cyclically. So the monodromy group is imprimitive, and $J$ below is attached to $\overline G$ rather than to a Schur cover of the monodromy group.

\begin{theorem}[Zapponi's trees]\label{thm:fivepetal}
Let $v_1<\dots<v_5$ be positive integers, $n=\sum_jv_j$ and $D=v_1v_2v_3v_4v_5\,n$, with $\overline G$ and $c$ as above. Let $E$ be either double cover of $S_n$ if $n$ is even, and $E=2.A_n$ if $n$ is odd.
\begin{enumerate}[label=(\alph*)]
\item All classes in $c$ split in $E$, so $K_c=1$ and $\overline M\cong\Z/2$.
\item For trees $T,T'$ of type $\mathrm{IV}_{v_1,\dots,v_5}$, $J(T)=J(T')$ if and only if $\sgn(T)=\sgn(T')$.
\item For a unit $u$ modulo the exponent of $E$, let $\chi(u)=\sigma_u(\sqrt D)/\sqrt D$, where $\sigma_u$ raises roots of unity to the $u$-th power. If $n$ is odd, or if $n$ is even and $E=2.S_n^-$, then $A_u$ fixes the two values of $J$ if $\chi(u)=1$ and exchanges them if $\chi(u)=-1$.
\end{enumerate}
Consequently $\sgn(T^\tau)=\omega_K(\tau)\sgn(T)$ for $\tau\in\GQ$, where $K=\Q(\sqrt D)$. If $D$ is a square, the trees with $\sgn(T)=1$ form a Galois-stable set, and so do the others.
\end{theorem}

\begin{proof}
Let $\mathcal C$ be the complex Clifford algebra with generators $u_1,\dots,u_n$, where $u_i^2=1$ and $u_iu_j=-u_ju_i$ for $i\ne j$. Write $\operatorname{sc}(x)$ for the coefficient of $1$ in $x$, so that $\operatorname{sc}(xy)=\operatorname{sc}(yx)$, and $|x|\in\Z/2$ for the parity of a homogeneous element $x$. The elements $t_{ij}=(u_i-u_j)/\sqrt2$ generate a group $P$, and $x^{-1}u_kx=(-1)^{|x|}u_{k^{p(x)}}$ defines a homomorphism $p$ from $P$ onto $S_n$, for permutations acting on the right, with kernel $\{\pm1\}$ and $p(t_{ij})=(i\,j)$. Since $t_{ij}^2=1$ and $(t_{12}t_{34})^2=-1$, $P$ is the double cover $2.S_n^+$ in which transpositions lift to involutions; its even part is $2.A_n$, and $\{i^{|x|}x:x\in P\}$ is $2.S_n^-$ \cite{Schur,HoffmanHumphreys}. Elements $x,y$ of the Clifford algebras of two orthogonal coordinate subspaces satisfy $xy=(-1)^{|x||y|}yx$, so lifts of disjoint permutations commute unless both are odd, in which case they anticommute.

Number the edges $1,\dots,n$. Let $P_j$ be the set of $v_j$ edges at the petal of valency $v_j$, and $e_j\in P_j$ the edge to the centre. Then $s_1=c_1\cdots c_5$ with $c_j$ a $v_j$-cycle on $P_j$, and $s_0$ is a $5$-cycle on $e_1,\dots,e_5$ in their cyclic order around the centre. We fix $s_1$, so that the $24$ trees correspond to the $24$ choices of $s_0$. Recall that a class of $S_n$ in $A_n$ splits into two $A_n$-classes exactly when its parts are distinct and odd. So, for odd $n$, the $n$-cycles form two $A_n$-classes, $5.1^{n-5}$ forms one, and $v_5.v_4.v_3.v_2.v_1$ forms two if all $v_j$ are odd and one otherwise.

(a) An element of odd order has a unique lift of odd order, which is therefore centralised by the lifts of its centraliser. This covers the class $5.1^{n-5}$, the $n$-cycles if $n$ is odd, and $s_1$ if all $v_j$ are odd. If $n$ is even, the centraliser of an $n$-cycle is generated by it. The centraliser of $s_1$ in $S_n$ is $\langle c_1\rangle\times\dots\times\langle c_5\rangle$, because the $v_j$ are distinct, and $\hat c_j\hat s_1\hat c_j^{-1}=(-1)^{|c_j|(|s_1|-|c_j|)}\hat s_1$. If $n$ is even, then $s_1$ is odd and this sign is $1$. If $n$ is odd, then $s_1$ is even and the sign is $(-1)^{|c_j|}$; as $\prod_jc_j^{m_j}$ is even exactly when $\sum_{|c_j|=1}m_j$ is even, the lifts of $C_{A_n}(s_1)$ centralise $\hat s_1$. Conjugation in $2.S_n^-$ is the same as in $P$. Hence $K_c=1$. We also record:
\begin{itemize}
\item[$(\flat)$] if $n$ is odd and some $v_j$ is even, conjugation by an odd element of $P$ maps the $2.A_n$-class of $\hat s_1$ to that of $-\hat s_1$,
\end{itemize}
because $\hat c_j$ anticommutes with $\hat s_1$ when $v_j$ is even, and every odd permutation is $c_j$ times an even one.

(b) Over $5.1^{n-5}$ we choose the lifts of order $5$ as lifted class, over the classes of elements of odd order the lifts of odd order, and arbitrary lifted classes otherwise. By Proposition~\ref{prop:jointlift}, another choice changes $J$ by a bijection. Let $\hat s_x$ be the lift of $s_x$ in the chosen class and $z(T)=\hat s_0\hat s_1\hat s_\infty\in\{\pm1\}$. We work in $P$ and treat $2.S_n^-$ at the end.

Let $f=u_1+\dots+u_n$, $\omega=u_1u_2\cdots u_n$ and $\Phi(x)=\operatorname{sc}(f\omega x)$. For $x\in P$ we have $x^{-1}fx=(-1)^{|x|}f$ and $x^{-1}\omega x=(-1)^{n|x|}\sgn(p(x))\,\omega=(-1)^{(n+1)|x|}\omega$, hence
\begin{equation}\label{eq:phiconj}
\Phi(xyx^{-1})=\operatorname{sc}(x^{-1}f\omega x\,y)=(-1)^{n|x|}\,\Phi(y).
\end{equation}
So $\Phi$ is a class function on $P$ if $n$ is even. If $n$ is odd, it is a class function on $2.A_n$, and conjugation by odd elements of $P$ changes its sign. In both cases $\Phi(-y)=-\Phi(y)$. If $y=w_1\cdots w_{n-1}$ is a product of $n-1$ vectors, its component of degree $n-1$ is $w_1\wedge\dots\wedge w_{n-1}$. Since $f\omega$ has degree $n-1$,
\begin{equation}\label{eq:phidet}
\Phi(w_1\cdots w_{n-1})=(-1)^{(n-1)(n-2)/2}\det(f,w_1,\dots,w_{n-1}),
\end{equation}
because both sides are multilinear and alternating in the $w_i$, and they agree when the $w_i$ are distinct basis vectors.

A $k$-cycle is lifted by $t_{x_1x_2}t_{x_2x_3}\cdots t_{x_{k-1}x_k}$ for a suitable order $x_1,\dots,x_k$ of its support. So $\hat s_0\hat s_1=\eta\,w_1\cdots w_{n-1}$ with $\eta=\pm1$ and $w_i=(u_{a_i}-u_{b_i})/\sqrt2$. Four of the $w_i$ run along the central edges in their cyclic order $y_1,\dots,y_5$ (in one of the two orientations, the same for every tree), and $v_j-1$ along a path through each $P_j$. The pairs $\{a_i,b_i\}$ are the edges of a spanning tree on $\{1,\dots,n\}$. Replacing the first row of the matrix with columns $f,w_1,\dots,w_{n-1}$ by the sum of all rows gives $(n,0,\dots,0)$, because each $w_i$ has coordinate sum $0$. The other rows form, up to the factor $2^{-(n-1)/2}$, a maximal minor of the incidence matrix of a tree, which is $\pm1$. So the determinant is $\pm n\,2^{-(n-1)/2}$, and $\Phi(\hat s_0\hat s_1)\ne0$ by~\eqref{eq:phidet}. The sign $\eta$ does not depend on the tree. Indeed, $\hat s_1$ is fixed, and if $x\in P$ lifts a permutation $w$ of $e_1,\dots,e_5$, then $y\mapsto x^{-1}yx$ maps $\prod_i(u_{y_i}-u_{y_{i+1}})$ to $\prod_i(u_{y_i^w}-u_{y_{i+1}^w})$, and it maps lifts of order $5$ to lifts of order $5$. By multilinearity, the factors that depend on the tree enter~\eqref{eq:phidet} only through
\[
(u_{y_1}-u_{y_2})\wedge\dots\wedge(u_{y_4}-u_{y_5})=\sum_{i=1}^5(-1)^{i-1}\,u_{y_1}\wedge\dots\wedge\widehat{u_{y_i}}\wedge\dots\wedge u_{y_5}.
\]
This is the contraction of $u_{y_1}\wedge\dots\wedge u_{y_5}$ with $f$, so a reordering of the $y_i$ multiplies it by the sign of the reordering. Hence
\begin{equation}\label{eq:phisign}
\Phi(\hat s_0\hat s_1)=\sgn(T)\,\phi,\qquad\phi\ne0\text{ independent of }T.
\end{equation}
Moreover $\hat s_0\hat s_1=z(T)\,\hat s_\infty^{-1}$, where $\hat s_\infty^{-1}$ lies in the inverse of the chosen lifted class over $s_\infty$.

If $n$ is even, then $\overline G=N=S_n$ and $J(T)=\{(C_0,C_1,C_\infty;z(T))\}$. By~\eqref{eq:phiconj}, $\Phi$ is constant on the class of $\hat s_\infty^{-1}$, so~\eqref{eq:phisign} gives $z(T)=\pm\sgn(T)$, with a sign independent of $T$. In $2.S_n^-$ the corresponding lifts are $\hat s_0$, $i\hat s_1$ and $i\hat s_\infty$, so $z(T)$ changes sign for every tree.

If $n$ is odd, let $\epsilon(T)=\pm1$ record the $A_n$-class of $s_\infty$, and $\epsilon_1(T)$ that of $s_1$ when all $v_j$ are odd. The lifts of odd order of the $n$-cycles in the two $A_n$-classes are conjugate by odd elements of $P$, so $\Phi$ takes opposite values on them by~\eqref{eq:phiconj}. Hence~\eqref{eq:phisign} gives $z(T)\epsilon(T)=\pm\sgn(T)$, with a sign independent of $T$. Conjugating a labelling by an odd element of $S_n$ exchanges the two $A_n$-classes of each class that splits in $A_n$. If some $v_j$ is even, it also changes the sign of $z$, by~$(\flat)$; if all $v_j$ are odd, it leaves $z$ unchanged, since all lifts then have odd order. So if some $v_j$ is even,
\[
J(T)=\bigl\{(C_0,C_1,C_\infty^{\epsilon};z),\ (C_0,C_1,C_\infty^{-\epsilon};-z)\bigr\},
\]
which determines and is determined by $z\epsilon=\pm\sgn(T)$. If all $v_j$ are odd, then
\[
J(T)=\bigl\{(C_0,C_1^{\epsilon_1},C_\infty^{\epsilon};z),\ (C_0,C_1^{-\epsilon_1},C_\infty^{-\epsilon};z)\bigr\},
\]
where $\epsilon_1$ is constant because $s_1$ is fixed, and it remains to show that $z$ is constant. The scalar part is a class function on $P$ that changes sign under $y\mapsto-y$. It takes a single value $\varsigma$ on the lifts of odd order of the $n$-cycles, as these are conjugate in $P$, and $\varsigma\ne0$ because the scalar part of $(u_1-u_2)(u_2-u_3)\cdots(u_{n-1}-u_n)$ is $(-1)^{(n-1)/2}$. The element $\hat s_0$ involves only $u_{e_1},\dots,u_{e_5}$, and $\hat s_1$ is a product of even elements of the Clifford algebras of the $P_j$. A monomial $u_S$ of $\hat s_0$ times a product of monomials $u_{S_j}$ with $S_j\subseteq P_j$ of even size has nonzero scalar part only if $S=\bigcup_jS_j$. This forces $S_j\subseteq\{e_j\}$, so $S_j=\emptyset$. Hence $z\varsigma=\operatorname{sc}(\hat s_0\hat s_1)=\operatorname{sc}(\hat s_0)\operatorname{sc}(\hat s_1)$, which is the same for every tree because the lifts of order $5$ of $5$-cycles are conjugate in $P$. So $z$ is constant, and (b) is proved.

(c) Let $n$ be even and $E=2.S_n^-$. The lifted class of order $5$ is stable under powering, so $m(C_0,u)=1$. The classes $C_1$ and $C_\infty$ consist of odd permutations with distinct parts $\mu$. On the two lifted classes over such a class, the spin character $\langle\mu\rangle_+$ of $2.S_n^-$ takes the values $\alpha_\mu$ and $-\alpha_\mu$, and $\langle\mu\rangle_-$ their negatives, where $\alpha_\mu=i^{(n-\ell(\mu)+1)/2}\sqrt{\mu_1\cdots\mu_\ell/2}$ \cite{Schur,HoffmanHumphreys}. Since $\psi(g^u)=\sigma_u(\psi(g))$ for every character $\psi$, we get $m(C,u)=\sigma_u(\alpha_\mu)/\alpha_\mu$. The classes of $S_n$ are rational, so $A_u$ multiplies $z$ by $\sigma_u(\alpha)/\alpha$, where $\alpha=\alpha_{(v_5,\dots,v_1)}\alpha_{(n)}=i^{n-2}\sqrt D/2$.

Let $n$ be odd and $E=2.A_n$, and let $\lambda$ be $(v_5,\dots,v_1)$ or $(n)$. Then $n-\ell(\lambda)$ is even. The spin character $\langle\lambda\rangle$ of $2.S_n$ restricts to $2.A_n$ as a sum of two characters $\langle\lambda\rangle_\pm$, which are exchanged by conjugation by odd elements, and $\Delta_\lambda=\langle\lambda\rangle_+-\langle\lambda\rangle_-$ takes the values $\pm\delta_\lambda$ on the lifts of permutations of cycle type $\lambda$, where $\delta_\lambda=i^{(n-\ell(\lambda))/2}\sqrt{\lambda_1\cdots\lambda_\ell}$ \cite{Schur,HoffmanHumphreys}. Thus $\Delta_\lambda(-y)=-\Delta_\lambda(y)$, and $\Delta_\lambda$ takes opposite values on the lifts of odd order in two $A_n$-classes exchanged by an odd element. Since $\Delta_\lambda(y^u)=\sigma_u(\Delta_\lambda(y))$, powering by $u$ multiplies by $\sigma_u(\delta_\lambda)/\delta_\lambda$ the label $\epsilon$ of an $A_n$-class of type $\lambda$, when that class carries the lifts of odd order, and the lifted class $\pm\widehat C_1$, when $C_1$ is a single $A_n$-class. The lifts of odd order are stable under powering. So in both cases of~(b), $A_u$ multiplies the quantity that determines $J$, namely $z\epsilon$ or $\epsilon_1\epsilon$, by $\sigma_u(\alpha)/\alpha$, where $\alpha=\delta_{(v_5,\dots,v_1)}\delta_{(n)}=i^{n-3}\sqrt D$.

In both cases $\alpha$ is a product of character values of $E$, so it lies in the field of $e$-th roots of unity, $e$ the exponent of $E$, and it is a nonzero rational multiple of $\sqrt D$. Hence $\sqrt D$ lies in that field and $\sigma_u(\alpha)/\alpha=\chi(u)$. This proves (c). Finally, $J(T^\tau)=A_v(J(T))$ with $v=\chi_{\mathrm{cyc}}(\tau)^{-1}$ by Proposition~\ref{prop:jointlift}, and $\chi(v)=\omega_K(\tau)$.
\end{proof}

For Schneps' flowers $\mathrm{IV}_{2,3,4,5,6}$ we have $n=20$ and $D=120^2$. In $2.S_{20}^-$ the spin values are $\pm6\sqrt{10}$ on the lifts of $6.5.4.3.2$ and $\mp\sqrt{10}$ on those of $20$; the two discrepancies agree for every unit, so $A_u$ is trivial, and each value of $J$ is carried by a Galois-stable set of $12$ trees. A direct computation of $J$ in a spinor representation, which uses neither the determinant nor the character values, confirms (b) and (c) (\ref{app:validation}).

\begin{remark}[Centres of odd valency]\label{rem:kpetal}
The proof uses the number $5$ only through its oddness. Let the centre have odd valency $k\ge3$ and the petals distinct valencies $v_1<\dots<v_k$, and read the cyclic order of the petals counterclockwise (for $k\equiv3\pmod 4$ the reversal of $k$ symbols is odd). Then each sign is taken by $(k-1)!/2$ trees, and (a) and (b) hold as stated. In (c), the exponent of $i$ in $\alpha$ becomes $n-\frac{k-1}2$ for even $n$ and $n-1-\frac{k-1}2$ for odd $n$. So $\sgn(T^\tau)=\omega_K(\tau)\sgn(T)$ with $K=\Q(\sqrt{D_k})$, $D_k=(-1)^{(k-1)/2}v_1\cdots v_k\,n$. This is Zapponi's Th\'eor\`eme~15 for these trees, and the passport splits when $k\equiv1\pmod 4$ and $D_k$ is a square. For $k\equiv3\pmod4$, $K$ is imaginary and the two signs are exchanged by complex conjugation. The same direct computation confirms (b) and (c) for $k=3$ and $k=7$.
\end{remark}

\subsection{Sign characters and lifts}\label{sec:lifts}
Let $D$ have genus $h$. Call a \emph{packet} the set of cells of $D$ of a given length over a given point $0$, $1$ or $\infty$. Galois conjugation preserves packets, so a union $S$ of packets is a Galois-canonical set of cells.

\begin{proposition}[Sign-character invariants]\label{prop:signchar}
Let $S$ be a union of packets with an even number of cells. The characters $\chi:\pi_1(X^\circ)\to\{\pm1\}$ that take the value $-1$ exactly on the loops around the cells of $S$ form a torsor under $H^1(X,\mathbb F_2)$, with $2^{2h}$ elements. For each $\chi$ let $K_\chi=\operatorname{Ind}_{\pi_1(X^\circ)}^{\pi_1(U)}\chi$, a signed permutation representation of rank $d$; as a permutation group on $2d$ letters, its image is the monodromy group of the cover of degree $2d$ obtained by lifting $D$ along the double cover $X_\chi\to X$ defined by $\chi$ (a dessin unless $\chi=1$). The following multisets, taken over $\chi$ and with groups up to conjugacy, are Galois invariants of $D$:
\begin{enumerate}[label=(\alph*)]
\item the monodromy groups of the lifted covers, as permutation groups of degree $2d$;
\item for an odd prime $p$ and $r\ge2$ prime to $p$, the images of $\mathrm{MC}_\lambda(K_\chi\otimes\overline{\mathbb F}_p)$, taken jointly over $\chi$ and over the $\lambda$ of exact order $r$.
\end{enumerate}
\end{proposition}
\begin{proof}
In $\pi_1(X^\circ)$ the product of the loops around the punctures is a product of commutators, so prescribed signs on these loops extend to a character iff their product is $1$, i.e.\ iff $|S|$ is even. Two extensions differ by a character of $\pi_1(X)$, which gives the torsor. A character is an étale double cover of $X^\circ$. For $\tau\in\GQ$, conjugation carries $(D,X_\chi)$ to $(D^\tau,X_\chi^\tau)$. It maps the cells of $D$ to those of $D^\tau$ preserving fibre and length, hence $S$ to the corresponding union, and it maps the loop around a puncture to a conjugate of an odd power of the loop around its image, so the signs are preserved. This gives a bijection between the torsors of $D$ and of $D^\tau$, under which the lifted covers correspond; this proves (a). For (b), $\mathrm{MC}_\lambda(K_\chi)$ is the parabolic cohomology of $K_\chi\otimes\mathcal L_\lambda(s-t)$ \cite{KatzRLS}, which is compatible with transport of structure, and conjugation by $\tau$ carries $\mathcal L_\lambda(s-t)$ to $\mathcal L_{\lambda^u}(s-t)$, where $u$ is the cyclotomic character of $\tau$ modulo $r$. This permutes the $\lambda$ of exact order $r$. Changing the identifications of fundamental groups and fibres conjugates the images.
\end{proof}

For $h=0$, $\lambda=-1$ and $S$ as in Proposition~\ref{prop:mc}, (b) is Ellenberg's invariant. For $h=1$ and $S=\emptyset$, the three nontrivial characters are the unramified double covers of the curve $E=X$, i.e.\ the three $2$-isogenies onto $E$, and (a) compares the dessins $D$ pulled back along them. The Weil pairing identifies $H^1(E,\mathbb F_2)$ with $E[2]$ as Galois modules. So a lift type that occurs exactly once in the multiset (a) singles out a $2$-torsion point of $E$ that is rational over every field of definition of $D$. Conversely, $D$ itself factors through an isogeny when it has a block system with $c(\sigma_x)=m\,c(\bar\sigma_x)$ at $x=0,1,\infty$, for blocks of size $m$ and induced permutations $\bar\sigma_x$. Among all genus-one dessins of the database with orbit data, only the $\Q$-rational dessins \pass{6T4-3.3\_3.3\_3.3} and \pass{8T2-4.4\_4.4\_2.2.2.2} have such a block system, in each case a single $2$-isogeny between curves with complex multiplication (\texttt{code/genus\_one.py}).

For alternating and symmetric groups, lifts carry no information. Write $\beta:X^\circ\to U$ for the Belyi map, $F=\pi_1(U)$ and $H=\pi_1(X^\circ)$.

\begin{theorem}[Lifts of alternating and symmetric dessins]\label{thm:liftrigid}
Let $G=A_d$ or $S_d$ in its natural action, $d\ge5$, and let $p$ be a prime with $(G,p)\ne(A_5,3),(A_6,3)$. Let $D$ have monodromy group $G$, and let $\chi:H\to\mathbb F_p$ be a nonzero character with local exponents $r_c$ on the cells $c$. Put $V=\mathbb F_p^d$, $\Delta=\mathbb F_p(1,\dots,1)$, $W_0=\{v:\sum_iv_i=0\}$, $t_x=\sum_{c\text{ over }x}r_c$, and for $q_0,q_1\in\mathbb F_p$ let $Q(q_0,q_1)=\langle(q_0,\sigma_0),(q_1,\sigma_1)\rangle\le\mathbb F_p\times G$. Up to conjugacy, the monodromy group $L\le V\rtimes G$ of the cover of degree $pd$ obtained by lifting $D$ along $\chi$ is
\[
L=\begin{cases}q^{-1}\bigl(Q(t_0,t_1)\bigr),&\chi\text{ not of the form }\beta^*\psi,\\[2pt] \{(b(1,\dots,1),g):(b,g)\in Q(b_0,b_1)\},&\chi=\beta^*\psi,\ b_x=\psi(\gamma_x),\end{cases}
\]
where $q(v,g)=(\sum_iv_i,g)$. The characters $\beta^*\psi$ with exponents $r$ correspond bijectively to the triples $(b_0,b_1,b_\infty)\in\mathbb F_p^3$ with $b_0+b_1+b_\infty=0$ and $r_c=|c|\,b_x$ for every cell $c$ over $x$. Consequently the multiset of lifted monodromy groups over the characters with prescribed local exponents depends only on the passport and the exponents, and the invariants of Proposition~\ref{prop:signchar}(a), and their analogues for characters of order $p$, are constant on passports.
\end{theorem}
\begin{proof}
The lifted monodromy is a homomorphism $F\to V\rtimes G$ with image $L$, and $N=L\cap V$ is a $G$-submodule of $V$. Suppose $v\in N$ is not constant, and choose a $3$-cycle $a\in A_d$ with $w=v-v^a\ne0$. The support of $w$ has at most three elements; choose $i$ with $w_i\ne0$ and $j,k$ outside the support, which is possible as $d\ge5$. For $b=(i\,j\,k)$, $w-w^b=w_i(e_i-e_j)\in N$, and the $A_d$-conjugates of $e_i-e_j$ span $W_0$. So $N\subseteq\Delta$ or $N\supseteq W_0$, for every $p$.

If $N\supseteq W_0$, then $L=q^{-1}(q(L))$, and $q(L)=Q(t_0,t_1)$ because the coordinate sum of the translation part of the lift of $\gamma_x$ is $t_x$.

If $N\subseteq\Delta$, the image of $L$ in $(V/\Delta)\rtimes G$ is a complement to $V/\Delta$. By Shapiro's lemma $H^i(G,V)\cong H^i(G_1,\mathbb F_p)$, with $G_1$ a point stabiliser, and $0\to\Delta\to V\to V/\Delta\to0$ gives the exact sequence
\[
H^1(G,\mathbb F_p)\xrightarrow{\ \mathrm{res}\ }H^1(G_1,\mathbb F_p)\to H^1(G,V/\Delta)\to H^2(G,\mathbb F_p)\xrightarrow{\ \mathrm{res}\ }H^2(G_1,\mathbb F_p).
\]
The first restriction is onto: $S_m^{\mathrm{ab}}=\Z/2$ for $m\ge4$ and $A_m^{\mathrm{ab}}=1$ for $m\ge5$, the sign restricts to the sign, and the only exception is $(A_5,3)$, where $A_4^{\mathrm{ab}}=\Z/3$. The second restriction is injective. For $p=2$, the Schur multipliers \cite{Schur} show that $H^2(A_d,\mathbb F_2)$ is spanned by $w_2$ and $H^2(S_d,\mathbb F_2)$ by $w_2,w_1^2$, the Stiefel--Whitney classes of the permutation representation. Restricted to the group generated by a double transposition, $(w_1^2,w_2)=(0,t^2)$, and to the group generated by a transposition (for $S_d$), $(w_1^2,w_2)=(t^2,0)$; both subgroups lie in $G_1$ as $d-1\ge4$. For $p=3$, $H^2(G,\mathbb F_3)\ne0$ only for $A_6$ and $A_7$; since $\operatorname{cor}\circ\operatorname{res}=[G:G_1]=d$, restriction is injective when $3\nmid d$, in particular for $A_7$. For $p\ge5$, $H^2(G,\mathbb F_p)=0$. So $H^1(G,V/\Delta)=0$, the complement is conjugate to $G$ by an element of $V/\Delta$, and after a change of sheet labels $L\subseteq\Delta\times G$, i.e.\ $\chi=\beta^*\psi$ for a character $\psi$ of $F$. Conversely, for $\chi=\beta^*\psi$ the lift is the displayed subgroup of $\Delta\times G$, and $N\not\supseteq W_0$.

A character of $F$ that vanishes on $H$ factors through $G$ and vanishes on $G_1$, hence is $0$; so $\psi$ is determined by $\chi$. A loop around a cell $c$ over $x$ is conjugate in $F$ to $\gamma_x^{|c|}$, so $\beta^*\psi$ has exponents $r_c=|c|\psi(\gamma_x)$, which gives the stated bijection. Finally, a subgroup of $\mathbb F_p\times G$ projecting onto $G$ is the whole group or the graph of a homomorphism $G\to\mathbb F_p$, i.e.\ of $0$ or (for $S_d$, $p=2$) of the sign; so $Q(q_0,q_1)$ is determined by $q_0,q_1$ and the cycle types. The characters with exponents $r$ form a torsor of size $p^{2h}$ (or none), of which those of the form $\beta^*\psi$ are listed by the triples above, and all others have the first group.
\end{proof}

\begin{remark}\label{rem:liftrigid}
The pairs excluded in Theorem~\ref{thm:liftrigid} are genuine. For the $A_5$-dessin $\sigma_0=(1\,2\,3\,4\,5)$, $\sigma_1=(1\,2\,4\,5\,3)$ (passport $(5,5,5)$, genus $2$) and $p=3$, the class in $H^1(G,V/\Delta)\cong H^1(A_4,\mathbb F_3)$ gives two unramified characters with lifted group $A_5$ of order $60$, while the other $78$ give $W_0\rtimes A_5$. For the $A_6$-dessin $\sigma_0=(1\,2\,3\,4\,5)$, $\sigma_1=(2\,4\,6\,3\,5)$ (passport $(5.1,5.1,4.2)$, genus $1$), the triple cover $3{\cdot}A_6$, which splits over $A_5$, appears as the lifted group of two unramified characters; the other six give $W_0\rtimes A_6$. (\texttt{code/liftrigid\_examples.py}.)
\end{remark}

For other groups the same exact sequence describes what lifts can see: lifted groups with $N\subseteq\Delta$ that are not conjugate into $\Delta\times G$ come from $H^1(G,V/\Delta)$, which is built from the cokernel of $H^1(G,\mathbb F_p)\to H^1(G_1,\mathbb F_p)$ and the kernel of $H^2(G,\mathbb F_p)\to H^2(G_1,\mathbb F_p)$. The latter consists of the central extensions of $G$ by $\Z/p$ that split over $G_1$, and for such an extension the lift realises its lifting invariant.

\paragraph{Computation} \texttt{code/mc\_cells.py} computes (a) for every union $S$ and every $\chi$. For (b), with $\lambda=-1$ and $p=3,5,7$, and with $\lambda$ of order $3,4,6$ and $p=7,5,7$, it computes the dimension, the composition factors, absolute irreducibility and $\dim\operatorname{End}$ (MeatAxe), $\dim\operatorname{Hom}(\rho,\rho\otimes\chi')$ for the three quadratic characters $\chi'$, and the order when $p^{\dim}\le3^8$. On all $268$ dessins of the $33$ passports of Table~\ref{tab:unexplained}, every invariant is constant on every Galois orbit, and lifts along characters of order $3$ add nothing (\texttt{code/cyclic\_lifts.py}). Only two passports are refined, both of genus one, by (a) with $S=\emptyset$, and both are explained by Theorem~\ref{thm:liftinv} as well. No passport with $G\in\{A_d,S_d\}$ is refined, as Theorem~\ref{thm:liftrigid} predicts for (a); for (b), where the order was not computed, this means only that the other invariants agree.

\section{The fourteen remaining passports}\label{sec:fourteen}

After Sections~\ref{sec:census}--\ref{sec:liftinv}, fourteen split passports remain. Table~\ref{tab:fourteen} lists, for each, the Galois orbits that no invariant separates and their fields of moduli, read from BelyiDB (\texttt{code/unexplained\_fields.py}). Every monodromy group is $A_d$ or $S_d$ with $7\le d\le9$, so $5$ and $7$ divide $|G|$ exactly once. We show that these splittings are invisible to a large class of group-theoretic constructions (Theorem~\ref{thm:extensions}), that seven of them are separated by Hurwitz curves (Proposition~\ref{prop:hurwitz}), and that all of them are visible at $p=5$ or $7$.

\begin{table}[ht]\centering\footnotesize
\begin{tabular}{@{}r>{\ttfamily}lccll@{}}
\toprule
& \textrm{passport} & $G$, $g$ & orbits & fields of moduli & $p$\\\midrule
1 & 8T50-5.2.1\_5.2.1\_3.3.1.1 & $S_8$, 0 & $1,7$ & $\Q$; septic ($S_7$) & $5,7$\\
2 & 9T33-5.2.2\_5.2.2\_4.2.1$^3$ & $A_9$, 0 & $4,2$ & quartic ($D_4$); $\Q(\sqrt{-7})$ & $5$\\
3 & 9T34-5.2.1.1\_4.3.2\_3.2.2.2 & $S_9$, 0 & $1,8$ & $\Q$; octic ($S_8$) & $5,7$\\
4 & 9T34-7.2\_4.3.2\_2.2.2.1$^3$ & $S_9$, 0 & $1,8$ & $\Q$; octic ($S_8$) & $5,7$\\
5 & 9T34-7.2\_3.3.1$^3$\_3.2.2.2 & $S_9$, 0 & $1,2$ & $\Q$; $\Q(\sqrt{21})$ & $7$\\
6 & 9T34-5.3.1\_5.4\_2.2.2.1$^3$ & $S_9$, 0 & $1,7$ & $\Q$; septic ($A_7$) & $5$\\
7 & 9T34-5.4\_4.2.1$^3$\_3.2.2.2 & $S_9$, 0 & $4,2$ & quartic ($S_4$); $\Q(\sqrt7)$ & $5$\\
8 & 9T34-7.1.1\_7.2\_4.1$^5$ & $S_9$, 0 & $1,1$ & $\Q$; $\Q$ & $5$ (cells)$^{a}$\\
9 & 7T7-5.1.1\_4.3\_4.3 & $S_7$, 1 & $2,2$ & $\Q(\sqrt{105})$; $\Q(\sqrt{-5})$ & $7$\\
10 & 7T7-6.1\_6.1\_5.1.1 & $S_7$, 1 & $3,3$ & cubics, discriminants $-135$, $-140$ & $7$\\
11 & 7T7-7\_4.1$^3$\_5.2 & $S_7$, 1 & $6,2$ & sextic ($S_6$); $\Q(\sqrt{14})$ & $5$\\
12 & 8T50-8\_4.1$^4$\_4.4 & $S_8$, 1 & $1,4$ & $\Q$; quartic, ramified only at $2$ & $7$ (curves)$^{b}$\\
13 & 8T50-8\_4.1$^4$\_6.2 & $S_8$, 1 & $4,7$ & quartic ($D_4$); septic ($S_7$) & $7$\\
14 & 7T6-7\_7\_3.2.2 & $A_7$, 2 & $1,2$ & $\Q$; $\Q(\sqrt7)$ or $\Q(\sqrt{21})$$^{c}$ & $7$\\
\bottomrule
\end{tabular}

\smallskip
{\raggedright
$^{a}$\,Both fields are $\Q$; the fields generated by the cells differ at $5$ (Proposition~\ref{prop:charp}).\\
$^{b}$\,The fields differ only at $2$; $j$ is non-integral at a prime above $7$ on the quartic orbit and not on the $\Q$-rational dessin (Proposition~\ref{prop:row12}).\\
$^{c}$\,The data do not say which of the two fields belongs to the orbit; both are ramified at $7$.\par}
\caption{The fourteen passports not explained by Sections~\ref{sec:census}--\ref{sec:liftinv}: the sizes and fields of moduli of the orbits that remain together (Galois groups of the Galois closures in brackets). The column $p$ gives a prime dividing $|G|$ exactly once at which exactly one of the two fields is ramified.}\label{tab:fourteen}
\end{table}

\subsection{Finite extensions carry no new information}
Let $\pi:E\to G$ be a surjection of finite groups. For a labelling $\psi$ of $D$ (Definition~\ref{def:jointlift}), the lifts of $\psi$ to $E$, that is, all homomorphisms $\hat\psi$ with $\pi\hat\psi=\psi$, surjective or not, form the fibre over $D$ of the forgetful map from $E$-torsors over $\Pone\setminus\{0,1,\infty\}$, possibly disconnected, to $G$-covers, and this map is defined over $\Q$. So the multiset of triples of $E$-classes of $(\hat\psi(\gamma_0),\hat\psi(\gamma_1),\hat\psi(\gamma_\infty))$ over all lifts, collected over the labellings of $D$, is a Galois invariant up to simultaneous powering. Central extensions give the lifting invariants of Section~\ref{sec:liftinv}, and $V\rtimes G$ with $V$ the permutation module gives the lifts of Section~\ref{sec:lifts}. Theorem~\ref{thm:extensions} shows that for every extension it is determined by the refined passport and the lifting invariant modulo the subgroup $K_{\mathrm{loc}}$ defined below.

Let $\widetilde G\to G$ be a Schur cover with kernel $M$. For a class $C$ of $G$ let $K_C\le M$ be the subgroup of Definition~\ref{def:jointlift} for $c=\{C\}$, generated by the commutators $[\hat g,\hat h]$ with $g\in C$ and $h\in C_G(g)$, and for a labelling with local classes $C_0,C_1,C_\infty$ put $K_{\mathrm{loc}}=K_{C_0}K_{C_1}K_{C_\infty}$. For a passport, $K_{C^u}=K_C$ for every unit $u$, since $[\hat g^u,\hat h]=[\hat g,\hat h]^u$; so the subgroup $K_c$ of Definition~\ref{def:jointlift} equals $K_{\mathrm{loc}}$ whenever the classes in $c$ arise from the local classes by $N_{S_d}(G)$-conjugation and powering, and these automorphisms preserve $K_{\mathrm{loc}}$. This holds for $A_d$ and $S_d$ in their natural actions, where the $G$-classes of a cycle type form one $N_{S_d}(G)$-orbit and $M$ is cyclic. In general $K_c$ can be larger, because $c$ contains all classes of the three cycle types. For $S_7$ in its regular action, the dessins with local classes $(6.1,6.1,7)$ have $K_{\mathrm{loc}}=1$, while $K_c=M$: the elements of order $6$ include $(1\,2\,3)(4\,5)$, which commutes with $(6\,7)$, and lifts of disjoint transpositions anticommute. Replacing $K_c$ by $K_{\mathrm{loc}}$ of each triple of local classes gives a Galois invariant by the proof of Proposition~\ref{prop:jointlift}, since $K_{\mathrm{loc}}$ is unchanged by powering, and it is finer: in either double cover it takes two values on these $38$ dessins, on $23$ and on $15$ of them, while $J$ is constant (\texttt{code/kloc\_s7\_regular.py}).

In the character expansion of the number of lifts, only the irreducible characters of the kernel that are invariant under $E$ survive, and they contribute through the lifting invariant. For closed surfaces of positive genus and lifts without conditions on local classes, the corresponding formula is due to Turaev \cite[Thm.~1.1]{Turaev}, who notes that it extends to surfaces with boundary. He treats surfaces with boundary through topological quantum field theory in \cite[\S5]{TuraevSections}; his explicit character formula there \cite[Lemma~5.2]{TuraevSections} assumes positive genus and that the monodromy is injective on the subgroup generated by the boundary loops, which fails for finite quotients of punctured spheres. We need the version for the thrice-punctured sphere with prescribed local classes, which has an elementary proof.

\begin{theorem}\label{thm:extensions}
Let $\pi:E\to G$ be a surjection of finite groups with kernel $K$, let $\widetilde G\to G$ be a Schur cover with kernel $M$, and let $\psi$ be a labelling with $\langle\sigma_0,\sigma_1\rangle=G$. Choose lifts $t_x\in\widetilde G$ of the $\sigma_x$ and put $z=t_0t_1t_\infty\in M$. Let $\widehat C_x$ be $E$-classes over the classes of the $\sigma_x$ and $A_x=\widehat C_x\cap\pi^{-1}(\sigma_x)$. Then the number of lifts $\hat\psi$ of $\psi$ to $E$ with $\hat\psi(\gamma_x)\in\widehat C_x$ is
\[
N_\psi(\widehat C_0,\widehat C_1,\widehat C_\infty)=\sum_{\theta}\frac{\theta(1)^2}{|K|}\,\mu_0(\theta)\,\mu_1(\theta)\,\mu_\infty(\theta)\,\omega_\theta(z),
\]
where $\theta$ runs over the $E$-invariant irreducible characters of $K$, $\omega_\theta:M\to\C^\times$ is the character attached to $\theta$ below, and $\mu_x(\theta)$ depends only on $\sigma_x$, $t_x$, $\widehat C_x$ and an extension $\Theta$ of $\theta$ fixed in the proof, whose choice does not affect the product $\mu_0\mu_1\mu_\infty$. Each $\mu_x(\theta)$ is unchanged when $(\sigma_x,t_x)$ is conjugated by an element of $E\times_G\widetilde G$, and vanishes unless $\omega_\theta$ is trivial on $K_{C_x}$. Consequently, if the $t_x$ are obtained from fixed lifts of class representatives by conjugation, $N_\psi$ depends only on the refined passport of $\psi$ and on $z$ modulo $K_{\mathrm{loc}}$.
\end{theorem}
\begin{proof}
A lift is a triple $(\hat s_0,\hat s_1,\hat s_\infty)\in A_0\times A_1\times A_\infty$ with $\hat s_0\hat s_1\hat s_\infty=1$, so by the orthogonality relations
\[
N_\psi=\frac1{|E|}\sum_{\chi\in\operatorname{Irr}(E)}\chi(1)\operatorname{tr}\bigl(P_0^\chi P_1^\chi P_\infty^\chi\bigr),\qquad P_x^\chi=\sum_{s\in A_x}\rho_\chi(s).
\]
Since $A_x$ is stable under conjugation by $K$, $P_x^\chi$ commutes with $\rho_\chi(K)$. Every $s\in A_x$ maps the isotypic component of a constituent $\theta'$ of $\chi|_K$ to that of its conjugate by $\sigma_x$, and a $K$-equivariant map between isotypic components of distinct constituents is $0$. So $P_x^\chi$ annihilates the components of the constituents moved by $\sigma_x$. Hence $\operatorname{tr}(P_0^\chi P_1^\chi P_\infty^\chi)=0$ unless a constituent is fixed by $\sigma_0$ and $\sigma_1$, hence by $G$. As the constituents form one orbit (Clifford), only the $\chi$ over $E$-invariant $\theta$ contribute.

Fix such a $\theta$ and put $\widetilde E=E\times_G\widetilde G$. The obstruction to extending $\theta$ to $E$ is a class in $H^2(G,\C^\times)$, and its inflation to $\widetilde G$ is $0$. Indeed, $\widetilde G$ is a stem extension, so in the exact sequence $\operatorname{Hom}(\widetilde G,\C^\times)\to\operatorname{Hom}(M,\C^\times)\to H^2(G,\C^\times)\to H^2(\widetilde G,\C^\times)$ the first map is $0$; the transgression is then injective between groups of order $|M|$, hence bijective, and the inflation is $0$. This holds for every Schur cover, also when $G$ is not perfect. So $\theta$ extends to a representation $\Theta$ of $\widetilde E$, on which the central subgroup $1\times M$ acts by scalars $\omega_\theta(m)^{-1}$. The character $\omega_\theta$ does not depend on the choice of $\Theta$, since two choices differ by a linear character of $\widetilde G$, which is trivial on $M\subseteq[\widetilde G,\widetilde G]$. By Gallagher's theorem the inflations to $\widetilde E$ of the representations of $E$ over $\theta$ are the $\Theta\otimes\tau$, each once, with $\tau\in\operatorname{Irr}(\widetilde G)$ and $\tau(m)=\omega_\theta(m)\,\mathrm{id}$ for $m\in M$. For $s\in A_x$ we have $\rho_\chi(s)=\Theta(s,t_x)\otimes\tau(t_x)$. Conjugation by $K\times1$ permutes the summands of $\sum_{s\in A_x}\Theta(s,t_x)$, so by Schur's lemma this sum is $\mu_x\,\mathrm{id}$ with
\[
\mu_x=\mu_x(\theta)=\theta(1)^{-1}\sum_{s\in A_x}\operatorname{tr}\Theta(s,t_x).
\]
Replacing $\Theta$ by $\Theta\otimes\lambda$, for a linear character $\lambda$ of $\widetilde G$, multiplies $\mu_x$ by $\lambda(t_x)$, and $\prod_x\lambda(t_x)=\lambda(z)=1$; so the product of the $\mu_x$ does not depend on the choice of $\Theta$, which we fix. Hence $P_x^\chi=\mu_x\,(\mathrm{id}\otimes\tau(t_x))$, $\operatorname{tr}(P_0^\chi P_1^\chi P_\infty^\chi)=\mu_0\mu_1\mu_\infty\,\theta(1)\tau(1)\,\omega_\theta(z)$, and $\chi(1)=\theta(1)\tau(1)$. As $\sum\tau(1)^2=|\widetilde G|/|M|=|G|$ over the $\tau$ with central character $\omega_\theta$, summing over $\tau$ gives the formula.

The trace of $\Theta$ is a class function on $\widetilde E$, so $\mu_x$ is unchanged when $(A_x,t_x)$ is conjugated by an element of $\widetilde E$. Let $h\in C_G(\sigma_x)$ with a lift $(e,\tilde h)\in\widetilde E$. Conjugation by it fixes $A_x$ and replaces $t_x$ by $mt_x$ with $m=\tilde ht_x\tilde h^{-1}t_x^{-1}\in K_{C_x}$, which multiplies $\mu_x$ by $\omega_\theta(m)^{-1}$. So $\mu_x=0$ unless $\omega_\theta(m)=1$. If $\psi'$ has the same refined passport, then $\sigma'_x=g_x\sigma_xg_x^{-1}$, and the lifts $t'_x=\tilde g_xt_x\tilde g_x^{-1}$ give the same $\mu_x$. Then $N_{\psi'}=N_\psi$ whenever $z'\equiv z$ modulo $K_{\mathrm{loc}}$.
\end{proof}

\begin{corollary}\label{cor:invisible}
Let $G$ be a finite group and $E\to G$ a surjection. The invariant above is determined by the multiset, over the labellings, of the refined passport and the lifting invariant in $M/K_{\mathrm{loc}}$. So is the multiset of the images $\hat\psi(\pi_1(U))\le E$ of all lifts, each with its triple of $E$-classes. When $K_c=K_{\mathrm{loc}}$, as for $A_d$ and $S_d$ in their natural actions and so for all passports of Table~\ref{tab:fourteen} (but not for the regular action of $S_7$ above), this datum is the joint lifting invariant of Definition~\ref{def:jointlift}; for $A_d$ and $S_d$ every dessin has the same number of labellings up to conjugation by $G$, one or two, so the multiset is determined by the set $J(D)$.
\end{corollary}
\begin{proof}
The first statement is Theorem~\ref{thm:extensions} for each labelling. For the second, let $H\le E$ with $\pi(H)=G$. The lifts with image in $H$ and given $E$-classes are counted by Theorem~\ref{thm:extensions} for $H\to G$, summed over the $H$-classes contained in the given $E$-classes; the Schur cover and $K_{\mathrm{loc}}$ are those of $G$. Möbius inversion over the subgroups $H$ with $\pi(H)=G$ gives the number of lifts with image exactly $H$.
\end{proof}
The corollary also covers invariants built in several steps. Let $H\le E$ be the image of a lift $\hat\psi$, with $H$-classes $\widehat C_x$, and let $\overline H$ be the quotient of a Schur cover of $H$ by the subgroup $K_{\mathrm{loc}}$ of the $\widehat C_x$. Fix classes $\widetilde C_x$ of $\overline H$ over the $\widehat C_x$. Then $\hat\psi$ has lifting invariant $m\in M(H)/K_{\mathrm{loc}}$ exactly when it has a lift to $\overline H$ with classes $\widetilde C_0,\widetilde C_1,m^{-1}\widetilde C_\infty$, and this lift is unique. So the corollary, applied to $\overline H\to G$, determines the multiset of lifting invariants of the lifts of $\psi$ to $E$. By induction, the same holds for the lifts along a tower $E_k\to\dots\to E_1\to G$.

The trivial character contributes $|K|^{-1}\prod_x|\widehat C_x|/|C_x|$. If $K$ is an elementary abelian $p$-group on which $G$ acts irreducibly and nontrivially, it is the only $E$-invariant irreducible character of $K$, since an invariant linear character of $K$ is a nonzero $G$-fixed vector of the dual module; so in this case the number of lifts depends only on the local classes. The images of lifts include the monodromy groups of Section~\ref{sec:lifts}; for instance, the genus-$1$ $\mathrm{AGL}(3,2)$ passport separated there by a lift along a $2$-isogeny is also separated by its lifting invariant (Theorem~\ref{thm:liftinv}). The dependence statement of Theorem~\ref{thm:extensions} is checked numerically in \ref{app:validation}.

\begin{remark}[More branch points]\label{rem:rpoint}
The proofs of Theorem~\ref{thm:extensions} and Corollary~\ref{cor:invisible} use only that the local monodromies generate $G$ and have product $1$. So they hold for covers of $\Pone$ branched at $r\ge3$ points, with $\prod_{i=1}^r\mu_i(\theta)$ in place of $\mu_0\mu_1\mu_\infty$, $z=t_1\cdots t_r$, and $K_{\mathrm{loc}}$ generated by $K_{C_1},\dots,K_{C_r}$; then $M/K_{\mathrm{loc}}$ is Wood's reduced Schur multiplier $H_2(G,c)$ \cite[\S2.1]{Wood}. For every $r$, not only in the stable range of \cite{EVW,Wood}, the number of lifts of a $G$-cover to $E$ with prescribed local classes and image therefore depends only on its local classes and its lifting invariant, and it is the same on all components of a Hurwitz space with the same lifting invariant. The number of components of the Hurwitz space of $E$-covers above a component can still differ. For the benchmark passport with the two branch points of type $6.1.1.1$ unordered, the components of the Hurwitz space are the $\iota$-orbits $\{D_0,D_3\}$, $\{D_1\}$, $\{D_2\}$, all with trivial lifting invariant. For $E=\{\pm1\}\times S_9$ each dessin has exactly two lifts with $E$-classes $(1,6.1.1.1)$, $(-1,6.1.1.1)$, $(-1,5.2.2)$, namely $(\pm1,\sigma_0)$, $(-1,\sigma_1)$, $(\mp1,\sigma_\infty)$, both surjective, and $\iota$, which exchanges $0$ and $\infty$, exchanges the two lifts of $D_1$, and those of $D_2$. So there is one component of $E$-covers above $\{D_1\}$ and one above $\{D_2\}$, but two above $\{D_0,D_3\}$, and this count distinguishes the two Galois orbits.
\end{remark}

By Corollary~\ref{cor:invisible}, no invariant determined by the numbers of lifts to a finite extension of the monodromy group, with their local classes and images, explains Table~\ref{tab:fourteen}: the two orbits of each row have the same refined passports and the same joint lifting invariant. The numbers of components of Hurwitz spaces of lifts are not of this kind (Remark~\ref{rem:rpoint}), and neither are the invariants of the next subsection.

\subsection{Hurwitz curves}\label{sec:hurwitz}
Splitting one branch point, $\sigma_x=g_\lambda g'$ with prescribed classes for $g_\lambda$ and $g'$, gives a Nielsen class of $4$-tuples with product $1$ that generate a group $H\supseteq A_d$, taken modulo conjugation by $S_d$. So $H$ is $A_d$ or $S_d$ according to the parities of the classes, and it can be larger than $G$, for instance when $G=A_d$ and $g_\lambda$ is a transposition; braids preserve $H$, and we only use the cusps whose coalesced triple lies in the original passport. Its reduced Hurwitz space, with the four branch points ordered and three of them at $0,1,\infty$, is a curve over the $\lambda$-line. As a moduli problem it is defined over $\Q$, because classes of $S_d$ are stable under powering \cite{Fried}, and its components correspond to the orbits of the pure braids $Q_2Q_1^2Q_2^{-1}$, $Q_2^2$, $Q_3^2$ around $\lambda=0,1,\infty$. By the theory of admissible covers \cite{HarrisMumford}, a cusp over the point where $\lambda$ meets $x$, that is, a point of the normalisation of the compactified curve, is a cover of a two-component nodal curve. Its restriction to the component that carries the other two branch points is a dessin of the passport, or a cover with smaller monodromy or other classes, and its width is the length of the orbit of the pure braid. Galois conjugation permutes the components of the curve, which need not be defined over $\Q$, and preserves their degree over the $\lambda$-line and their genus. It maps the cusps that coalesce to $D$ to those that coalesce to $D^\tau$, preserving widths. So the multiset of triples (degree, genus of the component, width) over the cusps that coalesce to $D$ is a Galois invariant.

\begin{proposition}\label{prop:hurwitz}
In rows $1$ and $9$--$14$ of Table~\ref{tab:fourteen}, the invariant attached to the Hurwitz curve in Table~\ref{tab:hurwitzsep} separates the two orbits that no other invariant separates. In rows $2$--$8$, no Hurwitz curve obtained by splitting one branch point with $g_\lambda$ of type $2$, $3$, $2.2$, $4$, $3.2$ or $5$ separates them.
\end{proposition}
\begin{proof}
We split each of the three branch points of the fourteen passports, with $g_\lambda$ of the stated types and every possible class for $g'$, which gives about $2100$ curves (\texttt{code/hurwitz\_coalesce.py}, \texttt{code/hurwitz2\_analyse.py}; computed on the Fir cluster, \texttt{data/hurwitz\_fir/}, \texttt{data/hurwitz\_fir2/}). The invariant is constant on every Galois orbit. With $g_\lambda$ a transposition all $194$ curves, of degrees $14$ to $2390$, are irreducible, and the invariant is constant on each passport. The curves of Table~\ref{tab:hurwitzsep} separate the two orbits in their rows: in rows $1$, $11$, $12$, $13$ and $14$ the cusps of the two orbits lie on different components, and in rows $9$ and $10$ partly on different components. In row~$14$ the four orbits of the passport lie on components of the four types listed in the table (the two dessins of one orbit on the two components of type $(84,12)$), so it does not matter which quadratic orbit belongs to the row. In row~$11$, for instance, writing the $7$-cycle as a product of two $4$-cycles gives a Nielsen class of $300$ tuples in two components, of degrees $60$ and $240$; the cusps of the sextic orbit lie on the second and those of the orbit over $\Q(\sqrt{14})$ on the first. All curves in the table were recomputed with an independent implementation, which enumerates the Nielsen class differently and checks the branch-cycle relation of the three pure braids; it gives the same invariant for every dessin (\texttt{code/hurwitz\_table\_verify.py}). In rows $2$--$8$ none of the curves separates the two orbits.
\end{proof}

\begin{table}[ht]\centering\footnotesize
\begin{tabular}{@{}rccccl@{}}
\toprule
row & split & $g_\lambda$ & $g'$ & $|\mathrm{Ni}|$ & components (degree, genus)\\\midrule
$1$ & $5.2.1$ at $0$ & $4.1^4$ & $2^4$ & $260$ & $(100,12)$, $(160,21)$\\
$9$ & $5.1.1$ at $0$ & $4.1^3$ & $4.1^3$ & $696$ & $(28,3)$, $(52,5)$, $(80,12)$, $(536,89)$\\
$10$ & $5.1.1$ at $\infty$ & $4.1^3$ & $4.1^3$ & $1984$ & $(40,4)$, $(72,4)$, $(144,20)$, $(1728,259)$\\
$11$ & $7$ at $0$ & $4.1^3$ & $4.1^3$ & $300$ & $(60,7)$, $(240,25)$\\
$12$ & $8$ at $0$ & $4.1^4$ & $2^4$ & $37$ & $(5,0)$, $(32,2)$\\
$13$ & $8$ at $0$ & $4.1^4$ & $2^4$ & $62$ & $(20,0)$, $(42,1)$\\
$14$ & $3.2.2$ at $\infty$ & $2.2.1^3$ & $2.2.1^3$ & $469$ & nine, among them $(28,3)$, $(63,8)$, $(84,11)$, $(84,12)$\\
\bottomrule
\end{tabular}
\caption{Hurwitz curves that separate the two remaining orbits of rows $1$ and $9$--$14$ of Table~\ref{tab:fourteen}, one for each row; $|\mathrm{Ni}|$ is the size of the Nielsen class.}\label{tab:hurwitzsep}
\end{table}

In rows $2$--$8$, all of degree $9$ and genus $0$, only $18$ of about $1100$ curves are reducible. This is to be expected: the dessins have trivial centraliser, so the cusp widths over $D$ depend only on the classes of the split permutation and its two factors, and only the distribution of the cusps among components of different types can separate orbits. Spin explains ten of the eighteen reducible curves, and why they cannot separate. In rows $5$, $6$ and $8$ the classes of $\sigma_0$ and $\sigma_1$ split in the double covers of $S_9$ while that of $\sigma_\infty$ does not, so $K_{C_\infty}=M$. The ten curves come from $\sigma_\infty=g_\lambda g'$ with $g_\lambda$ a $3$- or $5$-cycle and $g'$ of type $5.4$, $6.3$, $7.2$ or $8.1$. All four classes of the $4$-tuple then split, so its lifting invariant $z\in M$ is defined and constant on components. The cusps of $D$ correspond to the orbits of conjugation by $\sigma_\infty$ on the factorisations $\sigma_\infty=g_\lambda g'$, and as $K_{C_\infty}=M$, conjugation by a suitable $h\in C_{S_9}(\sigma_\infty)$ permutes them and changes $z$ to $-z$. So $D$ has as many cusps of each width with $z=1$ as with $z=-1$. Each of the ten curves has exactly two components, which are therefore the two fibres of $z$ (checked directly on the two smallest, \texttt{code/hurwitz\_spin\_flip.py}), and the invariant is constant on the passport. In rows $2$, $3$, $4$ and $7$ at least two of the three classes do not split, so the $4$-tuple keeps a class with $K_C=M$; rows $3$, $4$ and $7$ have no reducible curves. The other eight reducible curves, four in row $2$ and four in row $8$, have other causes.

\paragraph{Beyond the computed passports} These invariants also apply to the $992$ passports of \S\ref{sec:census} whose Belyi maps were never computed. For them we take the Nielsen class of all transitive $4$-tuples with the prescribed classes of $S_d$ and product $1$, modulo conjugation by $S_d$, without requiring the generated group to contain $A_d$. This set is again stable under $\GQ$, since the classes are rational and Galois conjugation preserves transitivity, so the invariant is still a Galois invariant. With one branch point split and $g_\lambda$ of type $4$, $3$, $2.2$, $3.2$ or $5$, they raise the lower bound for the number of Galois orbits for $85$ passports, for instance from $9$ to $13$ for \pass{9T33-5.3.1\_5.3.1\_5.3.1} ($185$ dessins in genus $1$), and show that $232$ of the $992$ passports have at least two Galois orbits (\texttt{code/hurwitz\_lowerbound.py}, run for all $917$ passports whose bound was below their number of dessins, omitting configurations with more than $2.5\cdot10^7$ pairs or Nielsen classes of more than $150\,000$ tuples). Each raised bound was recomputed with an independent implementation (\texttt{code/hurwitz\_lb\_verify.py}).

\subsection{The splittings are visible at $5$ and $7$}
Fix a prime $\mathfrak P$ of $\overline\Q$ above $p$, let $R$ be the completion of the ring of integers of the maximal unramified extension of $\Q_p$, $K^{\mathrm{ur}}$ its fraction field and $k=\overline{\mathbb F}_p$, and embed $\overline\Q$ in an algebraic closure of $K^{\mathrm{ur}}$ inducing $\mathfrak P$. A dessin $D$ of degree $d$ has \emph{potentially good reduction} at $\mathfrak P$ if, over the valuation ring $\mathcal O_L$ of a finite extension $L$ of $K^{\mathrm{ur}}$, its Belyi map extends to a finite morphism from a smooth proper $\mathcal O_L$-curve to $\Pone_{\mathcal O_L}$ whose special fibre is separable of degree $d$ and étale outside $0,1,\infty$ \cite{Raynaud,Wewers}. If three cells of $D$ have labels (fibre and cycle length) that occur only once, the \emph{canonical normalisation} puts them at $0,1,\infty$.

\begin{lemma}\label{lem:redcrit}
Let $D$ be a genus-$0$ dessin and $\mathfrak P$ a prime above $p$.
\begin{enumerate}[label=(\alph*)]
\item If $p$ divides a cycle length of $D$, then $D$ does not have potentially good reduction at $\mathfrak P$. If $D$ has potentially good reduction at $\mathfrak P$, then specialisation is injective on its cells.
\item If $D$ is canonically normalised and $p$ divides no cycle length, then $D$ has potentially good reduction at $\mathfrak P$ if and only if its $d+2$ cells remain distinct modulo $\mathfrak P$ in the canonical coordinate.
\end{enumerate}
\end{lemma}
\begin{proof}
(a) Let $\bar\beta:\bar X\to\Pone_k$ be the special fibre of a good model, so $\bar X\cong\Pone_k$. Specialising the divisors $\beta^*(x)=\sum_{c}e_c\,c$ ($c$ the cells over $x$) gives $\bar\beta^*(\bar x)=\sum_ce_c\,\mathrm{sp}(c)$, so the ramification index of $\bar\beta$ at a point $Q$ over $\bar x$ is the sum of the $e_c$ with $\mathrm{sp}(c)=Q$. Let $\delta_Q$ be the length of $\Omega^1_{\bar X/\Pone_k}$ at $Q$; then $\delta_Q\ge\bar e_Q-1$, with $\delta_Q\ge\bar e_Q$ if $p\mid\bar e_Q$. Riemann--Hurwitz for the separable map $\bar\beta$, étale outside $0,1,\infty$ \cite[IV, Prop.~2.2 and Cor.~2.4]{Hartshorne}, gives
\[
2d-2=\sum_x\sum_{Q\mapsto\bar x}\delta_Q\ \ge\ \sum_x\bigl(d-|\mathrm{sp}(\beta^{-1}(x))|\bigr)\ \ge\ \sum_x\bigl(d-c(\sigma_x)\bigr)=2d-2 .
\]
So all inequalities are equalities: specialisation is injective on cells and $\delta_{\mathrm{sp}(c)}=e_c-1$, hence $p\nmid e_c$ for every cell.

(b) If $D$ has potentially good reduction, the equality case of (a) shows that the $d+2$ cells have distinct reductions on the special fibre $\Pone_k$; the Möbius transformation putting three of them at $0,1,\infty$ is then defined over $\mathcal O_L$ and preserves distinctness. Conversely, suppose the cells are distinct modulo $\mathfrak P$ in the canonical coordinate $z$. Composing $\beta$ with the permutation of $0,1,\infty$ in the target that moves the image of $z=\infty$ to $\infty$, which is defined over $\Z$ and preserves good reduction, we may assume that $z=\infty$ lies over $\infty$. Then the finite cells $\alpha$ are integral with unit differences, and $\beta=u\,P_0/P_\infty$, $\beta-1=u'P_1/P_\infty$ with $P_x=\prod(z-\alpha)^{e_\alpha}$ over the finite cells over $x$; $P_0$ and $P_1$ have degree $d$, so the fibres over $0$ and $1$ contain finite cells. Evaluating at a finite cell over $1$, respectively $0$, shows that $u,u'$ are units. The homogeneous forms of degree $d$ attached to $\bar u\bar P_0$ and $\bar P_\infty$ have no common zero, so $\beta$ extends to a finite morphism $\Pone_{\mathcal O_L}\to\Pone_{\mathcal O_L}$ whose special fibre $\bar\beta=\bar u\bar P_0/\bar P_\infty$ has degree $d$. Its fibres over $0,1,\infty$ are the $d+2$ distinct reduced cells with multiplicities $e_c$ prime to $p$, so $\bar\beta$ is separable and tame there; since $\sum_c(e_c-1)=2d-2$, Riemann--Hurwitz shows that $\bar\beta$ is étale elsewhere.
\end{proof}

\begin{proposition}\label{prop:unrammodel}
Let $D$ be a genus-$0$ dessin with potentially good reduction at $\mathfrak P$.
\begin{enumerate}[label=(\alph*)]
\item $D\otimes\overline{K^{\mathrm{ur}}}$ has a model $\beta_R:\Pone_R\to\Pone_R$ over $R$, tamely ramified along $0,1,\infty$ and étale elsewhere, unique up to isomorphism; this holds also when $p$ divides $|G|$.
\item The field of moduli of $D$ is unramified at $\mathfrak P$.
\item In the canonical normalisation, the Belyi map of $D$ and all its cell coordinates are defined over $K^{\mathrm{ur}}$; in particular the field generated by the cell coordinates is unramified at $\mathfrak P$.
\end{enumerate}
\end{proposition}
\begin{proof}
(a) By Lemma~\ref{lem:redcrit}(a) the ramification indices are prime to $p$. By Grothendieck's theory of tame covers \cite[Thm.~4.3.2]{GrothendieckMurre} (see also \cite[Thm.~3.4]{EsnaultKindler}), together with Grothendieck's existence theorem for proper formal schemes, and \cite[Exp.~XIII]{SGA1}, for a complete discrete valuation ring with algebraically closed residue field, restriction to the special fibre is an equivalence between finite covers of $\Pone$ over the ring, tamely ramified along $0,1,\infty$ and étale elsewhere, and the corresponding covers over the residue field; restriction to the generic fibre is fully faithful. This requires only that the ramification indices be prime to $p$. Let $\bar\beta$ be the special fibre of a good model of $D$ over $\mathcal O_L$, and $\beta_R$ its lift to $R$. Over $\mathcal O_L$ the given model and $\beta_R\otimes\mathcal O_L$ have the same special fibre, hence are isomorphic, and so are their generic fibres. The source of $\beta_R$ is smooth over $R$ of genus $0$ with a section, hence $\Pone_R$.
(b) By (a), every element of the inertia group at $\mathfrak P$ maps $D$ to an isomorphic dessin, so the field of moduli is unramified at $\mathfrak P$.
(c) In the model $\beta_R$ the reduced fibres over $0,1,\infty$ are finite étale over $R$, hence unions of sections with distinct reductions. The Möbius transformation putting the three canonical cells at $0,1,\infty$ therefore lies in $\mathrm{PGL}_2(R)$, and after applying it all cells are sections over $R$. The canonical normal form is unique, so it is this one.
\end{proof}

\begin{remark}\label{rem:highergenus}
Lemma~\ref{lem:redcrit}(a) and Proposition~\ref{prop:unrammodel}(a), (b) hold for dessins of any genus $g$. In the proof of Lemma~\ref{lem:redcrit}(a), Riemann--Hurwitz for the special fibre of a good model now gives $\sum_x\sum_{Q\mapsto\bar x}\delta_Q=2g-2+2d$. In characteristic $0$, $\sum_x(d-c(\sigma_x))=2g-2+2d$ as well. So the same chain of inequalities shows that $p$ divides no cycle length and that the cells specialise injectively. The proof of Proposition~\ref{prop:unrammodel}(a) then gives a model over $R$ whose source is a smooth proper curve of genus $g$, not necessarily $\Pone_R$, and (b) follows as before. In particular, a dessin whose field of moduli is ramified at $\mathfrak P$ does not have potentially good reduction at $\mathfrak P$.
\end{remark}

The \emph{reduction profile} of $D$ at $\mathfrak P$ records whether the reduction is good and, for each label, how many cells with that label reduce to each of the three normalising cells. Let $R_p(D)$ be the set of profiles at the primes above $p$; Galois conjugation permutes these primes, so $R_p$ is constant on Galois orbits. We compute the profiles exactly, from the Belyi map over the field of moduli, with Newton polygons of the cell polynomials and of resultants of their differences (\texttt{code/padic\_reduction.py}).

\begin{proposition}\label{prop:padic}
In each of rows $1$ to $8$ of Table~\ref{tab:fourteen}, the two orbits have different $R_p$ for $p=5$ or $p=7$ (the labels $T$, $T'$ of profiles are local to each row):
\begin{center}\footnotesize
\resizebox{\textwidth}{!}{\begin{tabular}{@{}rcll@{}}
\toprule
row & $p$ & first orbit & second orbit\\\midrule
1 & 7 & bad, profile $T$ & profile $T$ at the ramified prime, good at the other two\\
2 & 5 & profiles $T$ and $T'$ & profile $T'$ only\\
3 & 7 & bad, profile $T$ & profile $T$, a second profile, and good\\
4 & 5 & good & bad at the ramified prime, good at the other\\
5 & 5 & good & bad at one prime, good at the other\\
6 & 5 & bad, profile $T$ & profile $T$ at one prime, another profile at the other\\
7 & 7 & profile $T$ at one prime, good at the other & profile $T$ only\\
8 & 5 & bad (cell field $\Q(\sqrt{105})$) & good (cell field $\Q(\sqrt{-7})$)\\
\bottomrule
\end{tabular}}
\end{center}
\end{proposition}
\begin{proof}
Computed exactly for every orbit and every prime above $5$ and $7$; the data are in \pass{data/padic\_reduction.log}.
\end{proof}

In the tame case the good-reduction dessins can be counted in characteristic $p$.

\begin{proposition}\label{prop:charpbij}
Let $\mathcal P$ be a genus-$0$ passport with group $G$ in which $p$ divides no cycle length, and fix $\mathfrak P$. Reduction of the model of Proposition~\ref{prop:unrammodel}(a) is a bijection between the dessins of $\mathcal P$ with potentially good reduction at $\mathfrak P$ and the isomorphism classes of tame covers of $\Pone_{\overline{\mathbb F}_p}$ branched at $0,1,\infty$ with the same ramification data and monodromy group $G$. If $\mathcal P$ has three canonical cells and every characteristic-$0$ Belyi map with its ramification data has monodromy group $G$, their number is the number of $\overline{\mathbb F}_p$-points of the normal-form scheme outside the degenerate locus.
\end{proposition}
\begin{proof}
The bijection is the equivalence of Proposition~\ref{prop:unrammodel}(a) together with the full faithfulness of restriction to the generic fibre; covers of $\Pone\setminus\{0,1,\infty\}$ over an algebraic closure of $K^{\mathrm{ur}}$ are defined over $\overline\Q$, since the fundamental group does not change under extension of algebraically closed fields of characteristic $0$ \cite{SGA1}. The model has the same ramification data in both fibres (the reduced fibres over $0,1,\infty$ are disjoint unions of sections with constant multiplicities). It also has the same monodromy group in both fibres. Put $U=\Pone\setminus\{0,1,\infty\}$. The specialisation morphism $\mathrm{sp}:\pi_1(U_{\overline{K^{\mathrm{ur}}}})\to\pi_1^t(U_k)$ is surjective \cite[Exp.~XIII, 2.10 and the proof of Cor.~2.12]{SGA1}, and the monodromy actions of the two fibres on a geometric fibre of the model satisfy $\rho_\eta=\rho_s\circ\mathrm{sp}$, so $\rho_\eta$ and $\rho_s$ have the same image. Surjectivity matters here: $\mathrm{sp}$ is in general not injective, only the induced map of maximal prime-to-$p$ quotients is an isomorphism, and $p$ may divide $|G|$. In the canonical normalisation, a point of the normal-form scheme over $\overline{\mathbb F}_p$ outside the degenerate locus is a rational function with the prescribed fibres and multiplicities prime to $p$, hence, by Riemann--Hurwitz as in Lemma~\ref{lem:redcrit}(b), a tame cover with these ramification data; conversely every such cover has a unique normal form. Its lift has the same ramification data, so its monodromy group is $G$ by hypothesis.
\end{proof}

Applied to row~$8$, the count re-proves the entry of Proposition~\ref{prop:padic} at $5$ from the normal forms, adds the prime $3$, and is the input for Proposition~\ref{prop:row8split}.

\begin{proposition}\label{prop:charp}
The passport $(7.1.1,\,7.2,\,4.1^5)$ of row~$8$ has exactly one tame Belyi map in characteristic $3$ and exactly one in characteristic $5$, against two in characteristic $0$, $11$ and $13$. Hence exactly one of its two $\Q$-rational dessins has good reduction at $3$ and at $5$: the one whose two simple points over $0$ generate $\Q(\sqrt{-7})$. For the other they generate $\Q(\sqrt{105})$, which is ramified at $3$ and $5$.
\end{proposition}
\begin{proof}
The cells of length $7$ over $0$, $7$ over $1$ and $4$ over $\infty$ are unique, so every dessin has exactly one normal form with these cells at $0,1,\infty$: $\beta=N/(N-M)$ with $N=x^7(x^2+ax+b)$, $M=(x-1)^7(x-r)^2$ and $\deg(N-M)=5$. Comparing the coefficients of $x^8,x^7,x^6$ gives, over any field,
\[
a=-2r-7,\qquad b=r^2+14r+21,\qquad 7(r+1)(r+5)=0 .
\]
In characteristic $0$ the solutions are $(a,b,r)=(-5,8,-1)$ and $(3,-24,-5)$, for which $x^2+ax+b$ has discriminant $-7$ and $105$; both are non-degenerate and give the two dessins, with monodromy $S_9$ (a transitive group of degree $9$ containing a $7$-cycle is primitive, and the seventh power of an element of type $7.2$ is a transposition). In characteristic $p\notin\{2,7\}$ the same two values of $r$ remain, and they are distinct. With $D=N-M$, a solution is non-degenerate, that is, its $11$ cells are distinct and the fibre over $\infty$ consists of $x=\infty$ and five simple zeros of $D$, if and only if $\operatorname{lc}(D)$, $\operatorname{disc}(D)$, $\operatorname{Res}(N,M)$, $\operatorname{disc}(x^2+ax+b)$, $b$ and $r-1$ are nonzero. For the two solutions these are
\[
\begin{array}{r@{\quad}cccccc}
(-5,8,-1): & 2\cdot7, & 2^{11}7^3, & -2^{16}7^2, & -7, & 2^3, & -2,\\
(3,-24,-5): & -2\cdot3\cdot5\cdot7, & 2^{11}3^45^87^3, & 2^{16}5^{21}7^2, & 3\cdot5\cdot7, & -2^3\cdot3, & -2\cdot3.
\end{array}
\]
So the first is non-degenerate in every characteristic other than $2$ and $7$, and the second in every characteristic other than $2$, $3$, $5$ and $7$; modulo $3$ it has $r\equiv1$, and modulo $5$ it has $r\equiv0$. This gives the counts $1$ in characteristic $3$ and $5$, and $2$ in characteristic $11$ and $13$ (indeed in every characteristic $p\ge11$); \texttt{code/charp\_count.py} confirms them from the minimal associated primes of the normal-form scheme. Since $3$ and $5$ divide no cycle length, Proposition~\ref{prop:charpbij} shows that exactly one of the two dessins has good reduction at $3$ and at $5$, and by Proposition~\ref{prop:unrammodel}(c) it is not the one whose cell field $\Q(\sqrt{105})$ is ramified there.
\end{proof}

\begin{remark}\label{rem:row8red}
The degenerations can be read off the normal forms. For $(a,b,r)=(3,-24,-5)$, $N=x^7(x^2+3x-24)$, $M=(x-1)^7(x+5)^2$ and $N-M=-210x^5+546x^4-672x^3+456x^2-165x+25$. Modulo $3$, $N\equiv x^9$, $M\equiv(x-1)^9$ and $N-M\equiv1$: the cells over each of $0,1,\infty$ come together. Modulo $5$, $N\equiv x^7(x-1)^2$, $M\equiv x^2(x-1)^7$ and $N-M\equiv x^2(x-1)^2$: the double point over $1$ meets the $7$-fold point over $0$, and the two simple points over $0$ meet the $7$-fold point over $1$. For $(a,b,r)=(-5,8,-1)$ the cells stay distinct modulo $3$ and $5$. Modulo $7$, for both, $N-M\equiv(x-r)^2$, consistent with Lemma~\ref{lem:redcrit}(a). Which triple is which follows from complex conjugation: on the fibre over a point of $(0,1)$ it acts on a real dessin by an involution $g$ with $g\sigma_0g=\sigma_0^{-1}$ and $g\sigma_1g=\sigma_1^{-1}$. For these dessins $g$ is unique, since two such permutations differ by an element of $C_{S_9}(\langle\sigma_0,\sigma_1\rangle)=C_{S_9}(S_9)=1$. For $\sigma_0=(1\,7\,6\,5\,4\,3\,2)$ and $\sigma_1=(1\,9\,3\,4\,5\,6\,7)(2\,8)$ it is $g=(1\,3)(4\,7)(5\,6)$, which fixes the simple points $8,9$ over $0$, so they are real and generate $\Q(\sqrt{105})$; for $\sigma_1=(1\,9\,8\,4\,5\,6\,7)(2\,3)$ it is $g=(1\,4)(2\,3)(5\,7)(8\,9)$, which exchanges them, so they generate $\Q(\sqrt{-7})$.
\end{remark}

As a check of the method, the same count for row~$1$ gives $15$ tame Belyi maps in characteristic $0$, $11$ and $13$, and $6$ in characteristic $7$; Proposition~\ref{prop:padic} finds exactly six dessins with good reduction at a given prime above $7$, namely the $\Q$-rational dessin separated by Theorem~\ref{thm:liftinv}(f) and five of the seven dessins of the septic orbit.

In rows $9$ to $14$ the fields of moduli, or the elliptic curves, differ at $5$ or $7$; a field of moduli ramified at a prime forces bad reduction there (Remark~\ref{rem:highergenus}), but an unramified one does not force good reduction when $p$ divides $|G|$. For these rows we need the converse of Remark~\ref{rem:highergenus}, and the reduction of the curve $X_D$ of the dessin. For a dessin of positive genus there is no canonical normalisation, and we let $R_p(D)$ record only, for each prime $\mathfrak P$ above $p$ of the field of moduli, whether $D$ has potentially good reduction at $\mathfrak P$. Let $R^X_p(D)$ record, for each such $\mathfrak P$, whether $X_D$ has potentially good reduction at $\mathfrak P$; like $R_p$, it is constant on Galois orbits.

\begin{lemma}\label{lem:redcritg}
Let $D$ be a dessin of any genus and $\mathfrak P$ a prime above $p$, where $p$ divides no cycle length of $D$. Then $D$ has potentially good reduction at $\mathfrak P$ if and only if $X_D$ has potentially good reduction at $\mathfrak P$ and the cells of $D$ specialise to distinct points of a smooth model of $X_D$.
\end{lemma}
\begin{proof}
Necessity is Remark~\ref{rem:highergenus}. Conversely, let $\mathcal X$ be a smooth proper model of $X_D$ over $\mathcal O_L$, with $L$ large enough that the cells are $L$-rational, and let $D_x$ be the closure of $\sum_ce_c\,c$ over the cells $c$ above $x$. The $D_x$ are pairwise disjoint, and $\operatorname{div}(\beta)=D_0-D_\infty+m\bar X$ with $\bar X$ the special fibre. If $m>0$, then $\beta-1$ is a unit at the generic point of $\bar X$, so its divisor is $D_1-D_\infty$ and its restriction to $\bar X$ has a zero; but $\beta-1$ restricts to the constant $-1$. If $m<0$, the same argument applies to $1-\beta^{-1}$, with divisor $D_1-D_0$. So $m=0$, and $\beta$ extends to a finite morphism $\mathcal X\to\Pone_{\mathcal O_L}$ with $\bar\beta^*(\bar x)=\sum_ce_c\,\mathrm{sp}(c)$, of degree $d$. As $p\nmid e_c$, $\bar\beta$ is separable and tamely ramified at the $\mathrm{sp}(c)$, with indices $e_c$. Riemann--Hurwitz then leaves no ramification outside $0,1,\infty$, as in characteristic~$0$.
\end{proof}

\begin{proposition}\label{prop:posgenus}
In rows $9$, $10$, $11$, $13$ and $14$ of Table~\ref{tab:fourteen}, the two orbits differ in $R_7$ (row $9$), in $R^X_5$ (rows $10$, $11$, $13$) or in $R^X_7$ (row $14$).
\begin{enumerate}[label=(\alph*)]
\item Row $9$: the dessins of the orbit over $\Q(\sqrt{105})$ have bad reduction at the prime above $7$; those over $\Q(\sqrt{-5})$ have potentially good reduction at one of the two primes above~$7$.
\item Rows $10$, $11$, $13$ (genus $1$): at the primes above $5$, with ramification index $e$ and residue degree $f$, the $j$-invariants have the valuations
\begin{center}\footnotesize
\begin{tabular}{@{}rll@{}}
\toprule
row & orbit $A$ & orbit $B$\\\midrule
$10$ & disc.\ $-135$: $(1,1)$: $-12$; $(2,1)$: $-7$ & disc.\ $-140$: $(2,1)$: $-7$; $(1,1)$: $1$\\
$11$ & sextic: $(2,1)$: $-9$; $(1,1)$: $2$; $(3,1)$: $0$ & $\Q(\sqrt{14})$: $(1,1)$: $2$; $(1,1)$: $1$\\
$13$ & quartic: $(2,1)$: $-18$; $(2,1)$: $-8$ & septic: $(2,2)$: $-8$; $(1,3)$: $0$\\
\bottomrule
\end{tabular}
\end{center}
so the sets $R^X_5$ differ: in rows $10$ and $13$ only one orbit has a prime above $5$ at which its curve has potentially good reduction, and in row $11$ only one has a prime at which its curve has potentially bad reduction.
\item Row $14$ (genus $2$): the curve of the $\Q$-rational dessin has potentially good reduction at $7$, and the curves of both orbits with real quadratic fields, $\Q(\sqrt7)$ and $\Q(\sqrt{21})$, have potentially bad reduction at the prime above $7$. So the row is separated at $7$ whichever of the two fields belongs to it.
\end{enumerate}
\end{proposition}
\begin{proof}
(a) The field $\Q(\sqrt{105})$ is ramified at $7$, so Remark~\ref{rem:highergenus} applies. Over $\Q(\sqrt{-5})$, where $7$ splits, the Belyi map is $(A(x)y+B(x))/C(x)$ on an elliptic curve $y^2=x^3+a_4x+a_6$, with $\deg A=3$, $\deg B=2$, $\deg C=7$. Its seven cells are the origin (a zero of order $5$), two simple zeros, two poles of orders $4$ and $3$ over the roots of $C$, and their reflections $(x,-y)$, which are the cells over $1$. At one prime above $7$ the curve has good reduction over $\Q_7$, and the seven cells reduce to seven distinct points of the minimal model (\texttt{code/row9\_reduction.py}). Lemma~\ref{lem:redcritg} applies, since $7$ divides no cycle length.

(b) A genus-$1$ curve has potentially good reduction at $\mathfrak P$ if and only if $v_{\mathfrak P}(j)\ge0$ \cite[Prop.~VII.5.5]{Silverman}. The valuations are computed from the curves of the Belyi maps in BelyiDB (\texttt{code/positive\_genus\_curves.py}).

(c) The curves are $y^2=f(x)$ with $\deg f=6$. If such a curve has good reduction over $\mathcal O_L$, its smooth model is unique, so the hyperelliptic involution extends; as $p$ is odd, the quotient is $\Pone_{\mathcal O_L}$ and the six branch points specialise to six distinct points. Then every cross-ratio of four branch points is a unit. For the two quadratic orbits, $f$ reduces modulo the prime above $7$, up to a unit, to $(x^2+4x+5)^3$, and $x^2+4x+5$ is separable over $\mathbb F_7$. So the roots of $f$ form two clusters $\{a,b,c\}$ and $\{a',b',c'\}$: the $15$ differences of roots have valuation $\frac12$ for the six pairs inside a cluster and $0$ otherwise. The cross-ratio $\frac{(a-b)(a'-b')}{(a-b')(a'-b)}$ has valuation $1$, so the curve has potentially bad reduction. For the $\Q$-rational curve, five roots have mutual differences of valuation $\frac15$, and the sixth is at valuation $0$ from them. The substitution $x=r+7^{1/5}x'$, with $r$ one of the five, moves the six roots to six points of $\Pone$ that remain distinct modulo $\mathfrak P$, one of them at $\infty$; this gives good reduction over a finite extension. Igusa invariants give the same conclusions (\texttt{code/positive\_genus\_curves.py}).
\end{proof}

For a prime $p$ dividing $|G|$ exactly once, Wewers \cite{Wewers} describes the bad reduction of the Galois closure of a dessin by finite data, a special $G$-map, whose lifts to characteristic $0$ are in Galois-equivariant bijection with its patching data \cite[Thm.~4.5]{Wewers}. The part of these data determined by the passport is the same for all orbits, and we know no combinatorial method that computes the reduction profile of an individual dessin from its triple. Simple statistics of the triples do not suffice: in row~$1$ the subgroup generated by the two $5$-cycles is intransitive for the $\Q$-rational dessin with bad reduction at $7$ and transitive for the one with good reduction, but it is transitive for two dessins of the sextic orbit, which has bad reduction at every prime above $7$, and it is not constant on the septic orbit. The shape of the bad reduction is, however, constrained by the passport, as we now show; this also settles row~$12$ (Proposition~\ref{prop:row12}).

\subsection{The shape of bad reduction}\label{sec:shape}
The proof of Proposition~\ref{prop:charpbij} gives an exact criterion for good reduction. Put $U=\Pone\setminus\{0,1,\infty\}$.

\begin{proposition}\label{prop:spcrit}
Let $D$ be a dessin in which $p$ divides no cycle length, with monodromy $\rho:\pi_1(U_{\overline{K^{\mathrm{ur}}}})\to S_d$. Then $D$ has potentially good reduction at $\mathfrak P$ if and only if $\ker\rho$ contains the kernel of the specialisation morphism $\mathrm{sp}:\pi_1(U_{\overline{K^{\mathrm{ur}}}})\to\pi_1^t(U_k)$.
\end{proposition}
\begin{proof}
If $D$ has potentially good reduction, then $\rho=\rho_s\circ\mathrm{sp}$ as in the proof of Proposition~\ref{prop:charpbij}. Conversely, if $\rho=\rho'\circ\mathrm{sp}$, then $\rho'$ defines a tame cover of $\Pone_k$ branched at $0,1,\infty$. Its formal lift over $R$ \cite[Thm.~4.3.2]{GrothendieckMurre}, algebraised by Grothendieck's existence theorem, has smooth source by Abhyankar's lemma, and generic monodromy $\rho'\circ\mathrm{sp}=\rho$, so it is a model of $D$ with good reduction.
\end{proof}

\begin{figure}[ht]\centering
\begin{tikzpicture}[x=1cm,y=1cm,
    orig/.style={line width=1.1pt},
    tail/.style={line width=0.6pt},
    bp/.style={circle,fill,inner sep=1.2pt},
    sig/.style={above,font=\footnotesize},
    who/.style={below,text width=3.5cm,align=center,font=\footnotesize}]
  \newcommand{\panel}[6]{%
    \begin{scope}[xshift=#1 cm]
      \draw[orig] (0,0) -- (3.3,0);
      \foreach \x/\p/\s in {0.5/0/#3, 1.3/1/#4, 2.1/\infty/#5} {
        \draw[tail] (\x,-0.3) -- (\x,1.2);
        \node[bp] at (\x,0.85) {};
        \node[right,font=\footnotesize] at (\x,0.85) {$\p$};
        \node[sig] at (\x,1.2) {$\s$};
      }
      \node[who] at (1.65,-0.45) {\textbf{#2}\\ #6};
    \end{scope}}
  \panel{0}{A}{\frac12}{\frac16}{\frac13}{sextic orbit, at one prime above $7$}
  \panel{4}{B}{\frac16}{\frac12}{\frac13}{sextic orbit, at the other prime}
  \panel{8}{C}{\frac16}{\frac16}{\frac23}{septic orbit, at its ramified prime}
  \panel{12}{D}{\frac16}{\frac16}{\frac13}{the $\Q$-rational dessin}
  \draw[tail] (14.9,-0.3) -- (14.9,1.2);
  \node[sig] at (14.9,1.2) {$\frac43$};
\end{tikzpicture}
\caption{Bad reduction of row~$1$ at a prime above $7$ (Proposition~\ref{prop:row1at7}): the special fibre of the base $\Pone$ in the stable reduction of the Galois closure, for the signatures A--D. The original component is horizontal; each tail is labelled with its invariant $\sigma_j$, and the dots mark the specialisations of $0$, $1$, $\infty$. In D the fourth tail is new.}\label{fig:signatures}
\end{figure}
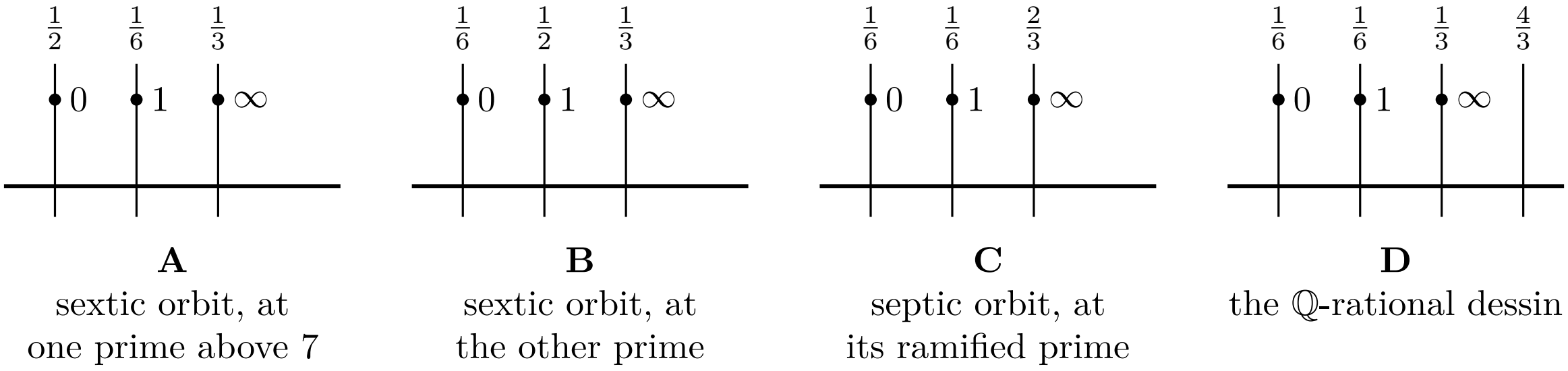

We know no explicit description of the kernel of $\mathrm{sp}$ in terms of the generators $\gamma_0,\gamma_1$; only the induced map of maximal prime-to-$p$ quotients is an isomorphism. The kernel also depends on $\mathfrak P$: in row~$1$ a dessin of the septic orbit has good reduction at some primes above $7$ and bad reduction at another. So Proposition~\ref{prop:spcrit} is not a combinatorial criterion. What the passport does determine, when $p$ divides $|G|$ exactly once, is a short list of possible shapes of the bad reduction. We use Wewers' description \cite{Wewers}. If $D$ has bad reduction at $\mathfrak P$ and $p$ divides no cycle length, the stable reduction of its Galois closure is not exceptional and consists of the original component and tails \cite[Thm.~2.6]{Wewers} (Figure~\ref{fig:signatures} shows the cases of row~$1$ at $7$): a primitive tail for each of $0,1,\infty$, and possibly new tails. For a tail $j$ let $G_j$ be the decomposition group of a component over it, and $J_j=I\rtimes H_j$ the inertia group at a point over its attaching point, conjugated so that it contains a fixed subgroup $I$ of order $p$. Let $\sigma_j=h_j/m_j$ be the upper ramification jump of $J_j$, where $m_j=|H_j|$ and $h_j$ is the lower jump \cite[\S1.4]{Wewers}; the fraction need not be reduced. Let $G_0$ be the decomposition group of a component over the original component.

\begin{proposition}\label{prop:skeleton}
Let $D$ be a genus-$0$ dessin of degree $d$ with monodromy group $G$ acting on $\Omega=\{1,\dots,d\}$. Suppose that $p$ divides $|G|$ exactly once and divides no cycle length, and that $D$ has bad reduction at $\mathfrak P$. Let $a$ be the number of $p$-cycles of a generator of $I$. For a tail $j$ let $r_j$ and $t_j$ be the numbers of orbits of $G_j$ and $J_j$ on $\Omega$, and for a primitive tail let $c_j$ be the number of cycles of the corresponding $\sigma_x$. Then
\[
\sigma_j=\frac{c_j+t_j-2r_j}{a(p-1)}\ \ (j\text{ primitive}),\qquad \sigma_j=\frac{d+t_j-2r_j}{a(p-1)}\ \ (j\text{ new}),
\]
\[
\sum_{j\text{ primitive}}\sigma_j+\sum_{j\text{ new}}(\sigma_j-1)=1,\qquad |G_0\backslash\Omega|+\sum_jr_j-\sum_jt_j=1,
\]
and $0<\sigma_j<1$ for primitive tails, $1<\sigma_j<2$ for new tails.
\end{proposition}
\begin{proof}
The sum and the inequalities are \cite[(6), (7)]{Wewers}. Divide the stable model of the Galois closure by a point stabiliser. The special fibre of the quotient has arithmetic genus $0$, so its components are rational and its dual graph is a tree. Its components over the original component, over the tail $j$, and its points over the attaching point of the tail $j$ correspond to the orbits of $G_0$, $G_j$ and $J_j$ on $\Omega$. This gives the last identity. Over the tail $j$ the cover is separable. In Riemann--Hurwitz for the $r_j$ components over it, of total degree $d$, the tame branch point contributes $d-c_j$. At the attaching point the different is the Artin conductor of the permutation representation of $J_j$ \cite[Ch.~VI]{SerreLocal}, which is $(d-t_j)+\sigma_j(d-|I\backslash\Omega|)$, since the upper ramification groups of $J_j$ are $J_j$ at $0$ and $I$ on $(0,\sigma_j]$. As $d-|I\backslash\Omega|=a(p-1)$, we get $-2r_j=-2d+(d-c_j)+(d-t_j)+\sigma_ja(p-1)$; for a new tail the term $d-c_j$ is absent.
\end{proof}

For $d=p$ all three orbit counts are $1$, and the formula becomes $\sigma_j=(c_j-1)/(p-1)$ \cite[Lemma~4.10]{Wewers}. In the cases below $d<2p$, so $a=1$. Each $G_j$ then has one orbit $O_j$ on which $I$ acts nontrivially. The other components over the tail $j$ are tame covers of $\Pone$ branched at most at the specialisations of $x$ and of the attaching point. Such a cover is cyclic, so each of these components carries a single cycle of $\sigma_x$ and has its length as degree. Writing $b_j$ for the number of cycles of $\sigma_x$ on $O_j$ and $q_j$ for the number of $J_j$-orbits on $O_j\setminus\mathrm{supp}(I)$, the formula for a primitive tail reads $\sigma_j=(b_j+q_j-1)/(p-1)$.

The same computation applies without the restriction to genus $0$ and to tame $p$. Let $D$ have genus $g$, and let $p$ divide $|G|$ exactly once. A wild branch point specialises to the original component, and its index $j$ has $\sigma_j=0$. Let $G_j$ be the sum of the genera of the components over the tail $j$. Then
\[
2G_j-2r_j=-c_j-t_j+\sigma_ja(p-1)\ \ (j\text{ primitive}),\qquad 2G_j-2r_j=-d-t_j+\sigma_ja(p-1)\ \ (j\text{ new}),
\]
and $g$ is the sum of the genera of all components plus $b_1=\sum_jt_j-|G_0\backslash\Omega|-\sum_jr_j+1$. Since $G_j\ge0$, each $\sigma_j$ is at least its value for the smallest admissible orbit data. This gives a criterion for good reduction that needs only the passport.

\begin{corollary}\label{cor:minsigma}
Let $p$ divide $|G|$ exactly once and divide no cycle length. If, for every choice of admissible orbit data, the minimal invariants of the three primitive tails sum to more than $1$, then every dessin of the passport has potentially good reduction at every prime above $p$.
\end{corollary}

For row~$6$ at $p=7$ the minimal invariants are $\frac13,\frac13,\frac12$, with sum $\frac76>1$. So every dessin of row~$6$ has potentially good reduction at every prime above $7$, as the data of Proposition~\ref{prop:padic} show; its orbits are separated at $5$ only.

We computed the reduction at every tame prime $p$ dividing $|G|$ for the genus-$0$ passports of the database (\texttt{code/reduction\_census.py}, run on the Trillium cluster). The criterion of Lemma~\ref{lem:redcrit}(b) needs three cells rational over the field of moduli; of the $725$ orbits in $678$ passports, $675$ orbits in $629$ passports have them, and the other $50$ are not covered. Good reduction never occurs at a prime where the field of moduli is ramified, and the field of moduli is never wildly ramified at a prime $p\parallel|G|$, as Wewers' theorem requires. Bad reduction with field of moduli $\Q$ is frequent: in $72$ of the $140$ pairs (a $\Q$-rational dessin, a tame prime $p\parallel|G|$) the reduction is bad. Corollary~\ref{cor:minsigma} applies to $96$ of the $795$ pairs (passport, tame $p\parallel|G|$) with $d<2p$. In each of them every dessin has good reduction, and these are $96$ of the $135$ pairs in which every dessin has good reduction (\texttt{code/minsigma\_test.py}).

The conditions of Proposition~\ref{prop:skeleton} are necessary conditions on the shape; they do not say which dessins have bad reduction. For row~$8$ the splitting, known from the stored maps (\S\ref{sec:census} and Proposition~\ref{prop:padic}), can also be proved without the Belyi maps in characteristic~$0$, by a local-global argument.

\begin{proposition}[Row~$8$ from the triples]\label{prop:row8split}
The two dessins of row~$8$ are not Galois conjugate. This follows from their triples, Beckmann's theorem and the counts in characteristic $3$ and $5$ of Proposition~\ref{prop:charp}.
\end{proposition}
\begin{proof}
Both dessins are real: the involutions of Remark~\ref{rem:row8red} conjugate $\sigma_0,\sigma_1$ to their inverses. Suppose the two dessins were conjugate, and let $K$ be the field of moduli of one of them, a quadratic field. Then complex conjugation fixes both dessins, so $K$ is real. By Beckmann's theorem \cite{Beckmann}, $K$ is unramified outside $2,3,5,7$. For $p=3,5$, $p$ divides no cycle length, and exactly one tame cover exists in characteristic $p$ (Proposition~\ref{prop:charp}). So, by Proposition~\ref{prop:charpbij}, exactly one of the two dessins has potentially good reduction at a given $\mathfrak P$ above $p$. The decomposition group of $\mathfrak P$ preserves this set, so it fixes both dessins, and $p$ splits in $K$. Hence $K$ is a real quadratic field unramified outside $\{2,7\}$, that is $\Q(\sqrt2)$, $\Q(\sqrt7)$ or $\Q(\sqrt{14})$, in which $3$ and $5$ split. But $(\frac23)=(\frac{14}3)=-1$ and $(\frac75)=-1$.
\end{proof}

For row~$1$ at $p=7$, $G=S_8$ and $I$ fixes one letter. The same formula gives $\sigma\in\{\frac16,\frac12\}$ at the two branch points of type $5.2.1$ and $\sigma\in\{\frac13,\frac23\}$ at $3.3.1.1$, and $\sigma=\frac43$ for a new tail. So the possible signatures are
\[
(\tfrac12,\tfrac16,\tfrac13),\quad(\tfrac16,\tfrac12,\tfrac13),\quad(\tfrac16,\tfrac16,\tfrac23),\quad(\tfrac16,\tfrac16,\tfrac13;\tfrac43),
\]
the last with one new tail; we call them A, B, C and D (Figure~\ref{fig:signatures}). By Proposition~\ref{prop:padic} and Proposition~\ref{prop:charpbij}, $9$ of the $15$ dessins of the passport have bad reduction at a given prime above $7$, in inertia orbits of sizes $1,2,3,3$: the $\Q$-rational dessin of Table~\ref{tab:fourteen}, two dessins of the septic orbit at its ramified prime, and the sextic orbit. Wewers' count of lifts \cite[Cor.~4.8]{Wewers} decides which of them has which signature.

\begin{proposition}\label{prop:row1at7}
For row~$1$ and $p=7$, each of the signatures A, B, C, D is the signature of exactly one special $S_8$-map whose tails have the local monodromy of the passport. The numbers of lifts of these maps \cite[Cor.~4.8]{Wewers}, \cite[Thm.~1]{Selander} are $3,3,2,1$, and the lifts of each form one orbit of the inertia group. Hence, at a prime above $7$, the $\Q$-rational dessin with bad reduction has signature D, the septic orbit has signature C at its ramified prime, and the sextic orbit has signature A at one of its two primes above $7$ and B at the other.
\end{proposition}
\begin{proof}
We use the notation of \cite[\S\S1--2, \S4]{Wewers}, with $k=\overline{\mathbb F}_7$ and $A_j=|\mathrm{Aut}_{G_j}(\bar f_j)|$ for the pointed tail covers.

\emph{The original component.} Up to conjugation $I_0=\langle(1\,2\,\cdots\,7)\rangle$, and $N_{S_8}(I_0)=\mathrm{AGL}(1,7)=I_0\rtimes\langle c\rangle$, where $c$ acts on $\{1,\dots,7\}=\mathbb F_7$ by $x\mapsto3x$; moreover $C_{S_8}(I_0)=I_0$. So the character of $H_0$ on $I_0$ is faithful, each $\sigma_j=h_j/m_j$ is in lowest terms, and since every signature contains $\frac16$, $H_0=\langle c\rangle$. Also $N_{S_8}(I_0)\cap C_{S_8}(H_0)=H_0$. On a cyclic cover $z^6=f(x)$ of $\Pone_x$ with $c^*z=3z$, the differentials in the eigenspace of the character have the form $zR(x)\,dx$, and at a finite point where $f$ has order $a\in\{0,\dots,5\}$ and $R$ has order $r$, the invariant is $\sigma=\frac a6+r+1$. As $\sigma_j>0$ at the critical points and $\sum_j(\sigma_j-1)=-2$, $R$ has no zeros or poles outside the branch points, and the signature determines $f$ and $R$: $\omega=\kappa\eta$ with $\eta=z\,dx/(x(x-1))$, and
\[
f=x^3(x-1),\quad x(x-1)^3,\quad x(x-1),\quad x(x-1)(x-\lambda)^2
\]
in the cases A, B, C, D. The Cartier operator gives $\mathcal C(\eta)=\varepsilon\eta$ with $\varepsilon=3,3,5$ in the cases A--C. In case D, $\mathcal C(\eta)=(c_6^{1/7}+c_{13}^{1/7}x)(x-\lambda)^{-1}\eta$, where $c_n$ is the coefficient of $x^n$ in $(x(x-1)(x-\lambda))^5$, and
\[
c_6+\lambda^7c_{13}=3\lambda^4(\lambda-1)^4(\lambda-4),
\]
so $\mathcal C(\kappa\eta)=\kappa\eta$ forces $\lambda=4$, and then $\varepsilon=c_{13}(4)=4$. An exact $\omega$ would need $c_6=c_{13}=0$, which has no solution with $\lambda\ne0$. The six solutions of $\kappa^6=\varepsilon$ are related by the automorphisms $z\mapsto\epsilon z$, $\epsilon\in\mathbb F_7^\times$. So in each case the special deformation datum is unique, and in case D the new tail is attached above $x=4$.

\emph{The tails.} On a tail the quotient by a point stabiliser is, on the orbit $O_j$ of $G_j$ that contains $\mathrm{supp}(I_0)$, a rational map with a pole of order $7$ over the attaching point, the cycle type of $\sigma_x$ on $O_j$ over $0$ (no branch point for the new tail), and no other critical points. Computing the derivative shows that up to affine changes of the variables there is exactly one such map in each case:
\[
\begin{array}{llll}
\text{I: }\sigma=\frac16,\ 5.2.1 & y^5(y+1)^2 & G_j=S_7 & A_j=1\\
\text{II: }\sigma=\frac12,\ 5.2.1 & y^5(y-1)^2(y-3)/(y-5) & G_j=S_8 & A_j=1\\
\text{III: }\sigma=\frac13,\ 3.3.1.1 & y(y^2-1)^3 & G_j=7{:}3 & A_j=1\\
\text{IV: }\sigma=\frac23,\ 3.3.1.1 & (y^8+y^4-y^2+4)/y & G_j=\mathrm{A\Gamma L}(1,8) & A_j=2\\
\text{V: }\sigma=\frac43,\ \text{new} & z^7+1/z & G_j=\mathrm{PSL}_2(7) & A_j=4
\end{array}
\]
The groups of types I and II are primitive and contain a transposition. In type III, $y=v^3$ gives $(v^7-v)^3$, so the Galois closure is $k(v)$, with group $\{v\mapsto av+b:a^3=1\}$. In type IV the group is $2$-transitive of degree $8$, and it has the quotient $7{:}3$: the resolvent of the squares of the sums of four roots has the factor $U^7+U^5-U^4+4U^3+5u^2$, which becomes $0$ under $U=4w^3+3$, $u=4s^3$, $w^7-w=s^2$. Among the transitive groups of degree $8$ of order divisible by $7$, only $\mathrm{A\Gamma L}(1,8)$ has a quotient of order $21$. In type V the substitution $Z=z_1w/(w-1)$ turns the equation of the other roots over $k(z_1)$ into $w^7-z_1^8w=1$, whose splitting field has degree $21$; so $|G_j|=168$, and $G_j$ is not $\mathrm{A\Gamma L}(1,8)$, whose quotient of order $3$ would give a connected tame cover of the affine line. A $G_j$-equivariant automorphism of a tail cover acts faithfully on the tail, as $G_j$ has trivial centre, by an automorphism $y\mapsto\mu y$ of the rational map. For types I and II only $\mu=1$ occurs. For types III and IV, $\mu=\pm1$; $\mu=-1$ induces conjugation by $c^3$ on $7{:}3$, an outer automorphism, but an inner one of $\mathrm{A\Gamma L}(1,8)$, which has no outer automorphisms. For type V, $\mu^8=1$; the discriminant of $Z^8-uZ+1$ is $1$ and $\zeta_8^{28}=-1$, so $\mu=\zeta_8$ permutes the roots by an odd permutation and induces an outer automorphism of $\mathrm{PSL}_2(7)$, and $\mu^2$ an inner one. A $G_j$-equivariant automorphism fixes $\eta_j$, the only point above the attaching point with inertia group $I_{\eta_j}$ (in types III--V, $N_{G_j}(I_{\eta_j})=I_{\eta_j}$). This gives the values of $A_j$.

\emph{Embeddings and gluing.} The group of type I is the symmetric group on $\mathrm{supp}(I_0)$. The groups of types III--V contain $I_0\rtimes\langle c^2\rangle$, which is the whole group in type III, lies in exactly two conjugates of $\mathrm{A\Gamma L}(1,8)$, exchanged by $c^3$, and lies in exactly one conjugate of $\mathrm{PSL}_2(7)$, normalised by $c$. In each case $G_0$ and the tail groups generate $S_8$: there is a tail with group $S_8$, or the group generated contains $S_7$ and is transitive. The remaining choices are the points of the original component above the attaching points ($6/m_j$ of them), the pointing of a tail of type II ($3$ choices, permuted by $c^2$), and the embedding in type IV. The maps $(g,y)\mapsto(gc^i,y)$ on the cover induced from the original component, the automorphism $y\mapsto-y$ of type III and the conjugation by $c^3$ of the embedding of type IV identify all these choices, so each signature has exactly one special $S_8$-map. Its lifts have the local monodromy of the passport and genus $0$; since $\mathrm{Out}(S_8)=1$, they are dessins of the passport.

\emph{Counts.} Let $\mathrm{Aut}^0_G(\bar Y)$ be the group of $G$-equivariant automorphisms of $\bar Y$ inducing the identity on $\bar X_0$, and let $r_0$ be its restriction to the inverse image of $\bar X_0$. Wewers' description of $\mathrm{Aut}^0_G(\bar Y)$ in terms of the tails \cite[Lemma~2.17]{Wewers} contains a mistake. Selander \cite[Prop.~3]{Selander} gives a correct description, and shows that the formulas of \cite[Cor.~4.8]{Wewers} hold with $n'=|\mathrm{im}\,r_0|/|Z(G)|$ and with $A_j$ the number of $G_j$-equivariant automorphisms of $\bar Y_j$ fixing $\eta_j$ \cite[(6) and Thm.~1]{Selander}. Here $Z(S_8)=1$, and we compute $\mathrm{im}\,r_0$ directly, as in \cite[Lemma~5]{Selander}. Since $N_{S_8}(I_0)=G_0$ and $I_0$ acts trivially on $\bar Y_0$, an element of $\mathrm{im}\,r_0$ acts on $\mathrm{Ind}_{G_0}^{G}\bar Y_0$ as $(g,y)\mapsto(gc^i,y)$ for some $i$ \cite[Lemma~3]{Selander}. On the tail $j$ it must then send $(g,\eta_j)$ to $(gc^i,\eta_j)$. The $G$-equivariant automorphisms of $\mathrm{Ind}_{G_j}^{G}\bar Y_j$ are the maps $(g,y)\mapsto(gl^{-1},\psi(y))$, where $l\in N_G(G_j)$ and $\psi$ is an automorphism of $\bar Y_j$ inducing the same automorphism of $G_j$ as $l$, and $(l,\psi)$ is determined up to replacing it by $(\gamma l,\gamma\psi)$ with $\gamma\in G_j$ \cite[Prop.~2]{Selander}. So the required extension exists if and only if $c^i$ normalises $G_j$ and some automorphism $\varphi$ of $\bar Y_j$ fixing $\eta_j$ satisfies $\varphi\alpha\varphi^{-1}=c^{-i}\alpha c^i$ for $\alpha\in G_j$; then $(g,y)\mapsto(gc^i,\varphi(y))$ is one. We check this condition tail by tail. Write $J_j=I_0\rtimes H_j$ for the stabiliser of $\eta_j$ in $G_j$, with $H_j=\langle c^{6/m_j}\rangle$. If $c^i\in J_j$, the action of $c^{-i}$ on $\bar Y_j$ fixes $\eta_j$ and induces conjugation by $c^{-i}$, so $c^i$ is allowed. Every $\varphi$ fixing $\eta_j$ normalises $J_j$, and so does conjugation by $c$; so if $\varphi$ induces the same outer automorphism of $G_j$ as $c^{-i}$, the two induced automorphisms differ by conjugation by an element of $N_{G_j}(J_j)$, and composing $\varphi$ with the action of that element, which fixes $\eta_j$ when it lies in $J_j$, gives the required automorphism.
\begin{itemize}
\item Type I ($m_j=6$): $c\in H_j$, so every $i$ is allowed.
\item Type II ($m_j=2$): $G_j=S_8$ has trivial centre and no outer automorphisms, and the rational map has no nontrivial automorphism, so every automorphism of $\bar Y_j$ that normalises $G_j$ is the action of an element $g\in G_j$, and it fixes $\eta_j$ only if $g\in J_j$. It induces conjugation by $c^{-i}$ only if $g=c^{-i}$. So exactly $i\in\{0,3\}$ are allowed.
\item Type III ($m_j=3$): $G_j=J_j=I_0\rtimes\langle c^2\rangle$, so even $i$ are allowed. Conjugation by $c^3$, which acts on $\mathbb F_7$ by $x\mapsto-x$, is an outer automorphism of $7{:}3$, as is the automorphism induced by $y\mapsto-y$, which fixes $\eta_j$; and $N_{G_j}(J_j)=J_j$. So every $i$ is allowed.
\item Type IV ($m_j=3$): $c^i$ must normalise $G_j=\mathrm{A\Gamma L}(1,8)$, whose normaliser in $S_8$ is itself and lies in $A_8$. As $c$ is odd, $i$ is even, and then $c^i\in H_j=\langle c^2\rangle$. So exactly the even $i$ are allowed.
\item Type V ($m_j=3$): even $i$ are allowed as $c^2\in H_j$. The odd element $c$ normalises $G_j=\mathrm{PSL}_2(7)$ and induces its outer automorphism, as does $z\mapsto\zeta_8z$, which fixes $\eta_j$; and $N_{G_j}(J_j)=J_j$, because $7{:}3$ is self-normalising in $\mathrm{PSL}_2(7)$. So every $i$ is allowed.
\end{itemize}
The signatures A and B have tails of types I, II and III, C has two of type I and one of type IV, and D has two of type I, one of type III and one of type V. So $\mathrm{im}\,r_0$ has order $2,2,3,6$, and $n'=2,2,3,6$ in the cases A, B, C, D, and \cite[Thm.~1]{Selander} gives
\[
|\tilde L(\bar f)|=\frac{6}{n'}\prod_j\frac{h_j}{A_j}=3,\ 3,\ 2,\ 1,
\]
with $h_j=1$ except $h_j=2$ in type IV and $h_j=4$ in type V. By the same theorem, as every $h_j/A_j$ equals $1$, the field of moduli of each lift has ramification index $N'=|\tilde L(\bar f)|$ over $K_0$, so the lifts of each special map form one inertia orbit. The lifts number $9$, the number of dessins with bad reduction at the given prime, so they are exactly these dessins, and comparing the sizes $3,3,2,1$ with the inertia orbits $1,2,3,3$ above gives the assignment.
\end{proof}

The rational maps, the Cartier computation and the group-theoretic facts are checked in \texttt{code/row1\_wewers\_check.py}. The resolvent factor is checked exactly: the polynomial of the $70$ sums of four roots is computed over $\Z[u]$ from power sums, reduced modulo $7$, and its quotient by $Y\mapsto Y^2$ is divisible by the stated factor in $\mathbb F_7[u][U]$ (\texttt{code/row1\_resolvent.py}). As a further check, every Frobenius cycle type of the five tail maps over $\mathbb F_{7^k}$, $k\le3$, is a cycle type of $S_7$, $S_8$, $7{:}3$, $\mathrm{A\Gamma L}(1,8)$ and $\mathrm{PSL}_2(7)$ respectively, and for the last three groups every cycle type occurs.

For the $\Q$-rational dessin the new tail, and its position $x=4$, can also be seen directly in its Belyi map $\beta=N/D$ from the database. The substitution $x=\frac{17}{23}+\pi^9y$, $t=4+\pi^7\tilde t$ with $\pi^8=7$ reduces $N(x)-tD(x)=0$ to $3y^8-2\tilde ty-1\equiv0$ modulo $\pi$. Putting $y=\alpha z$ and $T=5\alpha\tilde t$ with $\alpha^8=2$ in $\mathbb F_{49}$ turns this into $T=z^7+1/z$, a cover of degree $8$ of the $T$-line that is étale over the affine line, with invariant $\sigma=\frac43$. Correspondingly, the $28$ differences of the roots of $N-4D$ all have valuation $\frac98$, against $\frac76$ and $1$ for $t=2,3,5,6$ (\texttt{code/row1\_newtail.sage}, \texttt{code/row1\_newtail\_rescale.sage}). This agrees with Proposition~\ref{prop:row1at7}.

\begin{proposition}\label{prop:row12}
The orbits of row~$12$ ($\pass{8T50-8\_4.1.1.1.1\_4.4}$, genus $1$) differ in their reduction at $7$. The $\Q$-rational dessin has potentially good reduction at $7$. The quartic orbit, with field $\Q(\alpha)$, $\alpha^4-2\alpha^2-1=0$, has bad reduction at exactly one of the three primes above $7$ (of residue degree $1$), and potentially good reduction at the other two.
\end{proposition}
\begin{proof}
Here $p=7$ divides $|S_8|$ exactly once and no cycle length, $d=8$ and $a=1$. The orbit $O_0$ containing $\mathrm{supp}(I)$ is the $8$-cycle, with $q_0=1$, so $\sigma_0\ge\frac16$. For $4.1^4$, $O_1$ contains the $4$-cycle, so $\sigma_1\ge\frac12$, attained by the $4$-cycle and three fixed points with $q_1=0$. For $4.4$, $O_\infty$ is both $4$-cycles, with $q_\infty=1$, so $\sigma_\infty\ge\frac13$. A new tail would have $\sigma=\frac43$. As $\frac16+\frac12+\frac13=1$, bad reduction at a prime $\mathfrak P$ above $7$ has signature $(\frac16,\frac12,\frac13)$, no new tails, and all components of genus $0$. The orbit counts are $|G_0\backslash\Omega|=2$, $(r_0,r_1,r_\infty)=(1,2,1)$ and $t_0=t_1=t_\infty=2$, so $b_1=1$. So the curve $X$ of the dessin acquires a semistable model whose special fibre is a cycle of rational curves, and $v_{\mathfrak P}(j(X))<0$. Conversely, good reduction of the dessin gives good reduction of $X$, so $v_{\mathfrak P}(j(X))\ge0$. The $j$-invariants (\texttt{code/row12\_j.py}) are $j=2^23^313^3/5^4$ for the $\Q$-rational dessin, and on the quartic orbit $v_{\mathfrak P}(j)=-12$ at one prime of residue degree $1$ and $0$ at the other prime of degree $1$ and the prime of degree $2$.
\end{proof}

\paragraph{Middle convolutions of Specht modules} We return to the middle convolutions of \S\ref{sec:mc}, with the permutation representation replaced by other representations of $S_d$. For an integral Specht module $S^\mu$, the multiset of the images of $\mathrm{MC}_\lambda$ of the local system with fibre $S^\mu\otimes\mathbb F_p$ defined by the monodromy of $D$, over the $\lambda$ of a given order, is a Galois invariant by the argument of Proposition~\ref{prop:signchar}(b); for $\lambda=-1$ this is the image itself. We took $\mu=(8,1),(7,2),(7,1,1),(6,3),(6,2,1)$ on rows $2$ to $8$ of Table~\ref{tab:fourteen} and $\mu=(7,1),(6,2),(6,1,1),(5,3),(5,2,1)$ on row~$1$, with $p\in\{3,5,7,11\}$ and $\lambda=-1$, and also $\lambda$ of order $3$ for $p=7$ and of order $4$ for $p=5$. In every case the following data of the image are the same for all dessins of the row: the dimension, absolute irreducibility, the dimensions and multiplicities of the composition factors, the dimension of the endomorphism algebra, the type of invariant bilinear form (tested when the image is absolutely irreducible) and the quadratic self-twists (\texttt{code/mc\_specht.py}).

\paragraph{Status of the fourteen passports} No invariant determined by the numbers of lifts to finite extensions separates the remaining orbits (Corollary~\ref{cor:invisible}), and on rows $1$ to $8$ none of the computed data of the middle convolutions above separates them either. Hurwitz curves separate rows $1$ and $9$--$14$ (Proposition~\ref{prop:hurwitz}). In every row the orbits differ in their reduction at $5$ or $7$ (Propositions~\ref{prop:padic}, \ref{prop:posgenus} and~\ref{prop:row12}). For row~$8$ this also follows from the triples alone, by Beckmann's theorem and two counts in characteristic $p$ (Proposition~\ref{prop:row8split}). The passport determines the possible shapes of the bad reduction (Proposition~\ref{prop:skeleton}), but not which orbit takes which; for row~$1$ at $7$, Wewers' numbers of lifts and the sizes of the inertia orbits decide this (Proposition~\ref{prop:row1at7}), and the sizes still come from the Belyi maps. What is missing for rows $2$ to $8$ is a way to read the reduction from the permutation triples (Question~\ref{prob:goodreduction}).

\section{Questions}\label{sec:open}
We consider some questions arising from this work. The first two concern the fourteen passports of Table~\ref{tab:fourteen}.

\begin{question}[Reduction from the triple]\label{prob:goodreduction}
Given a dessin $D$ with monodromy $G$ and a prime $p$ dividing $|G|$ exactly once, compute its reduction profiles $R_p(D)$ directly from the permutation triple, without Belyi maps. In particular, decide whether $D$ has potentially good reduction at some prime above $p$, and whether at every prime above $p$. By Proposition~\ref{prop:spcrit} this asks which of the possible shapes of Proposition~\ref{prop:skeleton} each Galois orbit takes, which is a question about the kernel of the specialisation morphism. A positive answer would give a combinatorial explanation of rows $2$ to $8$ of Table~\ref{tab:fourteen}; row~$1$ is already separated by a Hurwitz curve (Table~\ref{tab:hurwitzsep}). A first step is the passport-level count: the number of dessins with bad reduction, as a sum over the possible shapes of Wewers' numbers of lifts \cite[Cor.~4.8]{Wewers}, \cite[Thm.~1]{Selander}.
\end{question}

\begin{question}[The seven open passports]\label{prob:genus0}
For each of rows $2$ to $8$ of Table~\ref{tab:fourteen}, find a Galois invariant, computable from the permutation triples, that separates its two orbits. All dessins of these passports have trivial Möbius stabiliser, so Theorem~\ref{thm:impossible} rules out the monodromy groups of composites with Belyi-extending maps satisfying (H). Table~\ref{tab:braid} rules out Ellenberg's symplectic invariant at the primes tested, Corollary~\ref{cor:invisible} rules out lifts to finite extensions, and Proposition~\ref{prop:hurwitz} rules out the Hurwitz curves of small splittings. The simplest target is row~$8$, \pass{9T34-7.1.1\_7.2\_4.1.1.1.1.1}: two $\Q$-rational $S_9$ dessins, where $H_2(S_9,c)=1$.
\end{question}
Avenues we have not tried include Belyi-extending maps for which (H$'$) fails, which needs degree $>d$ (Remark~\ref{rem:Hprime}); the full braid-monodromy homomorphism up to the twisted Galois action, rather than its symplectic image; and Dolgushev's GT-shadows \cite{Dolgushev}, whose orbits contain the Galois orbits. For a dessin $D$ with labelling $\psi$ these are computed in a finite quotient $F_2/N_{F_2}$ with $N_{F_2}\subseteq\ker\psi$, where $N_{F_2}=N_{PB_3}\cap F_2$ for a normal subgroup $N_{PB_3}$ of $B_3$ contained in $PB_3=F_2\times\langle c\rangle$. As $[N_{PB_3},F_2]\subseteq N_{F_2}$ and $G$ has trivial centre, the projection of $N_{PB_3}$ to $F_2$ lies in $\ker\psi$, and it is stable under the automorphisms $\alpha$ of $F_2$ permuting $0,1,\infty$; so $N_{F_2}\subseteq\bigcap_\alpha\ker(\psi\circ\alpha)$. For three distinct cycle types these six kernels are distinct, so by Goursat's lemma $|F_2/N_{F_2}|\ge|A_d|^6$, about $3.6\cdot10^{31}$ for $d=9$. We did not attempt this computation.

Lemma~\ref{lem:deficit} and Theorems~\ref{thm:pullback} and~\ref{thm:enumeration} describe completely the pullback structures that Belyi-extending maps satisfying (H) can detect on the $27$ passports of Theorem~\ref{thm:impossible}. Beyond (H) the following remains.

\begin{question}[Pullbacks beyond (H)]\label{prob:beyondH}
Lemma~\ref{lem:deficit} and Theorem~\ref{thm:enumeration} describe the pullback structures of dessins of every genus whose group is non-solvable and not $A_5$; non-honest ones exist, e.g.\ in \pass{9T33-5.3.1\_5.3.1\_2.2.2.2.1}. For the unexplained passports of genus $1$ and $2$ Theorem~\ref{thm:enumeration}(d) decides which candidates are realised. Two questions remain:
\begin{enumerate}[label=(\roman*)]
\item Treat Belyi-extending maps for which (H$'$) fails, i.e.\ $D|_V$ is an intermediate cover of $W^\circ\to V$ (Remark~\ref{rem:Hprime}). This needs $\deg\varphi>d$, and failure of (H) alone does not suffice (Example~\ref{ex:Hprime}).
\item Treat solvable groups, where $E$ may be Euclidean.
\end{enumerate}
\end{question}

\begin{question}[The hidden unitary structure]\label{prob:psu}
Explain Propositions~\ref{prop:psu} and~\ref{prop:psu-structure} geometrically. Why does the hyperelliptic family attached to the two dessins of the small orbit of \pass{8T50-4.3.1\_4.3.1\_3.3.1.1} have mod-$3$ monodromy in $\mathrm{PSU}(3,3){:}C_4$? Why is it $\mathbb F_9$-linear over the double cover $u^2=t(t-1)$ cut out by $\chi_{01}$ (Proposition~\ref{prop:psu-structure}(f)), and why does it reduce to $\mathrm{PSU}(3,3)$ over the CM elliptic curve $w^4=t(t-1)$? Is there a geometric source, such as a correspondence defined over that curve that induces $\Z[i]$-action on $J[3]$ but not on $J$? And is the fact that these dessins are defined over $\Q(\sqrt{-3})$, where $3$ ramifies, relevant?
\end{question}

\begin{question}[Rigid pullbacks as a source of rational dessins]
Proposition~\ref{prop:w5} exhibits $\Q$-rational dessins in split passports as pullbacks of rigid dessins along rigid inclusions. How many $\Q$-rational dessins in the LMFDB arise this way? Is there a $\Q$-rational dessin in a split passport with $G\in\{A_d,S_d\}$ that is not explained by Möbius symmetry, pullback, or rigidity? Lifting invariants explain several: Musty's $\Q$-rational dessin and both dessins of \pass{9T34-8.1\_3.1.1.1.1.1.1\_6.3} (Propositions~\ref{prop:musty} and~\ref{prop:s9pair}), and the $\Q$-rational dessins of \pass{7T7-4.3\_4.3\_3.3.1} and of orbit~$1$ of \pass{8T50-5.2.1\_5.2.1\_3.3.1.1} (Theorem~\ref{thm:liftinv}): each is the only dessin of its passport with its invariants. The pair in \pass{9T34-7.1.1\_7.2\_4.1.1.1.1.1}, where $\overline M=1$, and the dessin of orbit~$0$ of \pass{8T50-5.2.1\_5.2.1\_3.3.1.1} remain candidates.
\end{question}

\appendix
\section{Validation of the computations}\label{app:validation}

The computations of the paper are of the three kinds described in the introduction. We list here the checks of those that use numerical input, the independent recomputations of exact results, and the proof that the stored orbits of the database are Galois orbits. The archive lists the script behind each statement.
\begin{itemize}
\item \textbf{Normal forms versus triples.} For each of the four complex embeddings of the exact maps of Theorem~\ref{thm:benchmark}, the monodromy computed by adaptive path lifting identifies a unique enumerated triple: $\Q(\sqrt{-35})$ with $q=\tfrac32\mp\tfrac{\sqrt{35}}{10}i$ gives $D_2$ and $D_1$, and $\Q(\sqrt{15})$ with $q=2\mp\tfrac{2\sqrt{15}}5$ gives $D_0$ and $D_3$ (\texttt{data/benchmark\_validation.json}). Our enumeration and BelyiDB agree on the four triples and their orbit partition.
\item \textbf{Wreath recursions.} All $1049$ recursions used (the $18$ maps of Table~\ref{tab:maps}, the $983$ library maps and the $48$ Singerman realisations) pass the exact test of Lemma~\ref{lem:peripheral}; this takes eight minutes (\texttt{code/biset\_certificate.py}). The test rejects every recursion we altered by inverting, exchanging or extending a word. Independently, the tracking was repeated in ball arithmetic with Krawczyk's test on every step: on each step, disjoint boxes avoiding $0$ and $1$ each contain exactly one root for every point of the step, and small certified boxes join consecutive steps; a box is convex and avoids $0$ and $1$, so the root path inside it is homotopic to a segment, whose crossings with the cuts are read off from the boxes (\texttt{code/certified\_words.py}). A point of the fibre over $b$ whose box meets one of the lines $\operatorname{Re}z=0$, $\operatorname{Re}z=1$ is located exactly: the unique root of $\varphi-\frac12$ in the box is found in $\overline{\Q}$, and it lies on the line in all $138$ cases. Such a point is treated as lying just to the right of the line; if it lies on a cut, this deforms the cut slightly near the point and leaves the identification of $\pi_1(U,b)$ with $F_2$ unchanged (\texttt{code/cut\_line\_check.py}). For the $18$ maps of Table~\ref{tab:maps}, the $983$ library maps and $45$ of the Singerman realisations (the other three, of degree $9$, exceeded the time limit of half an hour) this reproduces the floating-point recursions, up to renumbering the fibre for two library maps.
\item \textbf{Wreath recursions versus direct lifting.} For $\varphi\in\{\iota,\mu_2,\alpha,B_{2,1},W_4,\xi\}$ and three benchmark dessins, the monodromy of $\varphi\circ\beta$ predicted by Lemma~\ref{lem:wreath} agrees up to conjugacy with the monodromy obtained by tracking the fibre of $\varphi$ and then the fibres of $\beta$ along each lifted path, with no words involved. All $18$ checks agree.
\item \textbf{Braids.} Every path-tracked braid of Section~\ref{sec:braid} has the exponent sum predicted by the cycle type of $\sigma_x$, corrected by $-(e-1)-2(d-e)$ when the canonical point of ramification $e$ lies over the encircled point. In one orbit of \pass{9T34-5.4\_4.2.1.1.1\_3.2.2.2} path tracking failed at one canonical point, and Table~\ref{tab:braid} uses the other four. The exact middle convolution of Proposition~\ref{prop:mc} reproduces the braid images on all $13$ dessins and six canonical points of \pass{8T50-4.3.1\_4.3.1\_3.3.1.1} (full $\mathrm{Sp}_6(\mathbb F_3)$ on the two large orbits, order $24\,192$ on the small one) and on \pass{7T6-5.1.1\_4.2.1\_3.2.2}, and gives dimension $2g$ in every case; at the point ``$0{:}e1$'' of \pass{9T34-8.1\_3.1.1.1.1.1.1\_6.3} it gives exactly half the braid order, as the twist by $t$ predicts. The sign-character computation of Section~\ref{sec:lifts} reproduces all $126$ mod-$3$ orders of Section~\ref{sec:mc}.
\item \textbf{Lifting invariants.} The counts of Proposition~\ref{prop:classcount} agree with an enumeration of all triples and with the database (\texttt{code/lifting\_counts.py}). For Theorem~\ref{thm:fivepetal}, \texttt{code/five\_petal\_check.py} computes $J$ for all trees in a spinor representation, using neither the determinant nor the character values, for eleven valency sets with $n\le30$ that cover the three parity cases of the proof, square and non-square $D$, and the imprimitive case $(2,4,6,8,10)$, and for centres of valency $3$ (five valency sets) and $7$ ($(1,\dots,7)$ and $(1,\dots,6,8)$, $720$ trees each). It confirms~(b), and~(c) for sampled units; for even $n$ it works in $2.S_n^+$, where the discrepancies of the two odd classes both change by the factor $i^{u-1}$, which cancels. For Schneps' flowers, \texttt{code/zapponi\_lifting.py} also computes $J$ in the Pin group.
\item \textbf{Counting formulas.} The dependence statement of Theorem~\ref{thm:extensions} holds for all lifts to $45$ extensions of $A_5$, $\mathrm{PSL}(2,7)$ and $S_5$, among them the perfect groups $2^n\cdot A_5$ with nonabelian kernels of order up to $128$: over $1082$ generating pairs, the counts agree whenever the refined passport and the lifting invariant agree, and for the Schur cover itself they differ whenever these data differ (\texttt{code/extension\_counts.g}). The invariants of the two row-$8$ solutions in the proof of Proposition~\ref{prop:charp} are recomputed in \texttt{code/row8\_nondegeneracy.py}.
\item \textbf{Exact verifications.} Belyi-extendingness of the maps in Table~\ref{tab:maps} and of the $983$ library maps (images of $0,1,\infty$ and critical values over splitting fields), the Gröbner basis, primary decomposition and ramification of the benchmark maps, and the tail maps, Cartier operator and group identifications of Proposition~\ref{prop:row1at7} are checked symbolically in Sage. Group orders come from GAP with deterministic stabiliser chains.
\item \textbf{Hurwitz curves.} The seven curves of Table~\ref{tab:hurwitzsep} and all $85$ raised lower bounds of \S\ref{sec:hurwitz} were recomputed with an implementation that shares no code with the sweep: it fixes a different entry of the tuple, identifies tuples by a breadth-first relabelling, and checks that the product of the three pure braids around $0,1,\infty$ acts trivially (\texttt{code/hurwitz\_table\_verify.py}, \texttt{code/hurwitz\_lb\_verify.py}). The invariants agree for every dessin.
\item \textbf{Database: completeness and the Belyi check.} All $5136$ BelyiDB triples satisfy the product convention of Remark~\ref{rem:db}, and the $88$ passports of the census are complete (\S\ref{sec:census}). The Belyi check is exact. In genus $0$, a map of degree $d$ is a Belyi map if and only if its fibres over $0,1,\infty$ have $d+2$ points in total. In genus $1$ and $2$ the map is first written as $(A(x)y+B(x))/Q(x)$ on $y^2+h(x)y=f(x)$ with $\gcd(A,B,Q)=1$; then, in the charts $x$ and $1/x$, every multiple root of the polynomial in $x$ whose roots are the $x$-coordinates of a fibre, over a value other than $0,1,\infty$, is shown to come from two distinct points with the same $x$, each unramified. Perturbed maps $\beta+1/7$ are rejected in all three genera and $\beta^2$ is accepted (\texttt{code/negative\_controls.py}).
\item \textbf{Orbit partition without path tracking.} For each stored map we compute exactly an invariant $v$ of the Belyi pair. In genus $0$ we use the coefficients of the map in the coordinate fixed by three points, each the only point of its ramification index in its fibre, or, when there are only two such points, the monomials in the coefficients that are invariant under the remaining scaling. In genus $1$ we use the $j$-invariant and, when the point at infinity is the only point of its ramification index in its fibre, the monomials in the coefficients of a short Weierstrass model and of the map that are invariant under $(x,y)\mapsto(u^2x,u^3y)$. In genus $2$ we use the absolute Igusa--Clebsch invariants and the invariants of genus $0$ of $\beta+\iota^*\beta$ and $\beta\,\iota^*\beta$, where $\iota$ is the hyperelliptic involution. Then $[\Q(v):\Q]$ divides the size of the Galois orbit of the map, which divides $[K:\Q]$, and distinct minimal polynomials of $v$ show that two orbits are distinct. A real embedding of $K$ gives a real dessin in the orbit, and the cyclic order of the real points of the three fibres, computed exactly from the map, must be realised by a real structure of a dessin of the orbit; if the orbit has size $[K:\Q]$, its real dessins correspond to the real embeddings. Each orbit lies in one class of the invariants R, A, M, C, W and the joint lifting invariant; in one passport the class also uses a composite with the degree-$4$ Belyi-extending map $(2z-1)^4/(16z(z-1))$. For $81$ passports, every placement of the orbits of the maps compatible with these constraints gives the stored partition (\texttt{code/orbit\_partition\_exact.py}, about a minute). For example, in \pass{7T7-6.1\_6.1\_3.2.2} the stored maps form two families, over fields of degrees $10$ and $3$, on which $j$ has degrees $5$ and $3$; the orbit of the first family lies in the class of Möbius stabiliser of size $10$, which contains no dessin fixed by complex conjugation, so its size is even, hence $10$ (also \texttt{code/genus1\_partition\_exact.py}). The invariants are unchanged under a change of coordinates on all $202$ models used (\texttt{code/orbit\_partition\_invariance.py}), and for all $199$ real embeddings tracked numerically, among them all $31$ in the nine passports that need the real points, the dessin found admits the computed cyclic order (\texttt{code/real\_profiles\_check.py}).

\item \textbf{Orbit partition by path tracking.} For the seven passports not settled without path tracking (one of genus $0$, five of genus $1$ and one of genus $2$) we computed the monodromy of one stored map per orbit under every embedding of its field, with Krawczyk's test in ball arithmetic on every step (\texttt{code/certified\_db\_rest.py}). In genus $1$ and $2$, with the map written as $(A(x)y+B(x))/Q(x)$ as above, the $x$-coordinates of the points over $t$ are the roots of $(R_0+tR_1+t^2R_2)/G$, where $R_0=B^2-hAB-fA^2$, $R_1=(hA-2B)Q$, $R_2=Q^2$ and $G=\gcd(R_0,R_1,R_2)$, a polynomial of degree $d$ in $x$. On every step $d$ disjoint boxes each contain exactly one simple root for every $t$ of the step, so the points of the fibre keep distinct $x$-coordinates along the loops, and the permutation of the roots is the monodromy. For the stored map over $\Q$ of the passport of genus $2$, the fibre over $\frac12$ contains two points with the same $x$-coordinate; there we track $1/\beta$ instead and recover the dessin of $\beta$ with the wreath recursion of $z\mapsto1/z$. All $79$ embeddings tracked were certified, and in every orbit the embeddings of one map realise exactly the stored dessins, each once.

Two further computations confirm the partition. For the $185$ stored orbits of the $82$ passports of the census that are in the LMFDB, the certified monodromy of the LMFDB Belyi maps computed by Guillemot and Voight \cite{GuillemotVoight}, which need not be the stored maps, gives the stored orbit from one map per orbit, after one relabelling of $\{0,1,\infty\}$ by a Möbius transformation applied to all its embeddings, which commutes with $\GQ$ (\texttt{code/gv\_crosswalk.py}, with their repository at commit \texttt{213afa1}). Their own check, which compares embeddings and stored triples one by one, fails for one map in each of \pass{7T6-7\_5.1.1\_5.1.1} and \pass{7T7-6.1\_6.1\_3.2.2}, although the sets of triples agree; our certified tracking of the stored maps of these two passports agrees with the database (\texttt{code/certified\_genus1.py}). For the other six passports, all of genus $0$, certified tracking of one stored map per orbit confirms the stored orbits; $75$ of the $77$ embeddings tracked were certified (\texttt{code/certified\_genus0\_db.py}).
\end{itemize}

\section*{Full census}
{\footnotesize\setlength{\tabcolsep}{4pt}\begin{longtable}{>{\ttfamily\footnotesize}l c r l l l l}
\caption{All 88 BelyiDB passports with at least two Galois orbits (bad-orbit passports excluded). Columns: genus, $|G|$, orbit sizes, number of real (achiral) dessins per orbit; ``standard'' gives the first family of standard invariants (in the order R, A, M, C, R+M, R+M+C, W, all) whose values are pairwise distinct across the orbits, and ``---'' means that the standard invariants do not separate all orbits (classes/orbits in parentheses); ``final'' says what separates the orbits in that case: Belyi-extending maps (Section~\ref{sec:library}), the braid invariant (Section~\ref{sec:braid}), lifting invariants (``lift'', Section~\ref{sec:liftinv}) or Hurwitz curves (Proposition~\ref{prop:hurwitz}), or ``open'', with the row of Table~\ref{tab:fourteen} in brackets.}\label{tab:census}\\
\toprule passport & $g$ & $|G|$ & orbits & real & standard & final\\ \midrule\endfirsthead
\toprule passport & $g$ & $|G|$ & orbits & real & standard & final\\ \midrule\endhead
\bottomrule\endfoot
5T1-5\_5\_5 & 2 & 5 & 1,1,1 & 1,1,1 & R & \\
5T4-5\_5\_3.1.1 & 1 & 60 & 1,1 & 1,1 & R & \\
6T12-5.1\_5.1\_3.3 & 1 & 60 & 1,1 & 1,1 & R & \\
6T15-5.1\_4.2\_4.2 & 1 & 360 & 2,2 & 0,2 & M & \\
6T15-5.1\_5.1\_4.2 & 1 & 360 & 4,4 & 0,2 & R & \\
6T15-5.1\_5.1\_5.1 & 1 & 360 & 2,2,2,2 & 0,0,0,0 & R & \\
6T16-5.1\_3.2.1\_3.2.1 & 0 & 720 & 1,6 & 1,2 & M & \\
6T16-6\_6\_5.1 & 2 & 720 & 1,6 & 1,2 & M & \\
7T5-7\_7\_3.3.1 & 2 & 168 & 2,2 & 0,0 & R & \\
7T6-4.2.1\_4.2.1\_3.2.2 & 0 & 2520 & 2,4 & 2,0 & M & \\
7T6-5.1.1\_4.2.1\_4.2.1 & 0 & 2520 & 3,8 & 1,2 & M & \\
7T6-5.1.1\_4.2.1\_3.2.2 & 0 & 2520 & 1,3 & 1,1 & --- (1/2) & lift\\
7T6-5.1.1\_3.2.2\_5.1.1 & 0 & 2520 & 2,2 & 2,0 & M & \\
7T6-7\_4.2.1\_4.2.1 & 1 & 2520 & 8,12,2 & 2,2,2 & --- (2/3) & lift\\
7T6-7\_4.2.1\_5.1.1 & 1 & 2520 & 12,6 & 0,0 & --- (1/2) & lift\\
7T6-7\_4.2.1\_3.2.2 & 1 & 2520 & 2,6 & 2,2 & --- (1/2) & lift\\
7T6-7\_5.1.1\_3.3.1 & 1 & 2520 & 3,5 & 1,1 & --- (1/2) & lift\\
7T6-7\_5.1.1\_5.1.1 & 1 & 2520 & 8,2,2 & 2,0,2 & --- (2/3) & lift\\
7T6-7\_5.1.1\_3.2.2 & 1 & 2520 & 1,6 & 1,2 & --- (1/2) & lift\\
7T6-7\_7\_2.2.1.1.1 & 1 & 2520 & 1,2 & 1,2 & R & \\
7T6-7\_7\_3.1.1.1.1 & 1 & 2520 & 2,3 & 2,1 & R & \\
7T6-7\_7\_3.3.1 & 2 & 2520 & 1,5,2 & 1,1,2 & --- (2/3) & lift\\
7T6-7\_7\_3.2.2 & 2 & 2520 & 1,2,2,2 & 1,0,2,2 & --- (3/4) & Hurw.~(14)\\
7T7-5.2\_5.2\_3.3.1 & 1 & 5040 & 1,1,1,3 & 1,1,1,1 & --- (2/4) & maps+lift\\
7T7-5.2\_5.2\_5.1.1 & 1 & 5040 & 1,3,6 & 1,1,0 & --- (2/3) & maps\\
7T7-5.2\_5.2\_3.2.2 & 1 & 5040 & 2,2 & 0,2 & M & \\
7T7-4.3\_4.3\_3.3.1 & 1 & 5040 & 1,3 & 1,1 & --- (1/2) & lift\\
7T7-5.1.1\_4.3\_4.3 & 1 & 5040 & 4,2,2 & 4,2,0 & --- (2/3) & Hurw.~(9)\\
7T7-6.1\_6.1\_3.3.1 & 1 & 5040 & 6,4 & 0,0 & M & \\
7T7-6.1\_6.1\_5.1.1 & 1 & 5040 & 12,3,3 & 0,1,1 & --- (2/3) & Hurw.~(10)\\
7T7-6.1\_6.1\_3.2.2 & 1 & 5040 & 10,3 & 0,1 & M & \\
7T7-7\_4.3\_4.3 & 2 & 5040 & 1,4,2,2 & 1,0,0,2 & --- (2/4) & lift\\
7T7-7\_4.1.1.1\_5.2 & 1 & 5040 & 6,2 & 2,2 & --- (1/2) & Hurw.~(11)\\
7T7-7\_3.2.1.1\_3.2.1.1 & 0 & 5040 & 3,6 & 1,0 & M & \\
8T33-6.2\_6.2\_3.3.1.1 & 1 & 96 & 1,1 & 1,1 & --- (1/2) & maps\\
8T37-7.1\_7.1\_3.3.1.1 & 1 & 168 & 1,1 & 1,1 & R & \\
8T42-6.2\_6.2\_3.3.1.1 & 1 & 288 & 3,2 & 1,2 & M & \\
8T46-4.2.2\_4.2.2\_3.2.2.1 & 0 & 576 & 1,2 & 1,2 & M & \\
8T46-8\_3.2.2.1\_4.2.2 & 1 & 576 & 1,2 & 1,2 & --- (1/2) & maps\\
8T48-7.1\_3.3.1.1\_4.4 & 1 & 1344 & 4,4 & 0,0 & R & \\
8T48-7.1\_4.2.1.1\_4.4 & 1 & 1344 & 4,4 & 0,0 & R & \\
8T48-7.1\_7.1\_3.3.1.1 & 1 & 1344 & 4,2,2 & 0,0,0 & --- (2/3) & lift\\
8T49-5.3\_5.3\_2.2.1.1.1.1 & 0 & 20160 & 1,2 & 1,2 & R & \\
8T49-5.3\_4.2.1.1\_4.2.1.1 & 0 & 20160 & 1,14 & 1,2 & M & \\
8T49-5.3\_3.2.2.1\_3.2.2.1 & 0 & 20160 & 1,8 & 1,2 & M & \\
8T49-5.1.1.1\_5.1.1.1\_5.3 & 0 & 20160 & 1,2 & 1,2 & M & \\
8T49-6.2\_6.2\_3.3.1.1 & 1 & 20160 & 2,3 & 2,1 & --- (1/2) & lift\\
8T49-7.1\_3.2.2.1\_3.2.2.1 & 0 & 20160 & 1,16 & 1,4 & M & \\
8T50-5.2.1\_5.2.1\_3.3.1.1 & 0 & 40320 & 1,1,7,6 & 1,1,1,0 & --- (2/4) & lift+Hurw.~(1)\\
8T50-5.2.1\_5.2.1\_3.2.2.1 & 0 & 40320 & 1,22 & 1,4 & M & \\
8T50-4.3.1\_4.3.1\_3.3.1.1 & 0 & 40320 & 6,5,2 & 2,1,0 & --- (2/3) & braid\\
8T50-5.1.1.1\_5.2.1\_5.2.1 & 0 & 40320 & 8,3 & 2,1 & M & \\
8T50-6.1.1\_6.1.1\_3.2.2.1 & 0 & 40320 & 10,2 & 2,0 & M & \\
8T50-8\_4.1.1.1.1\_4.4 & 1 & 40320 & 1,4 & 1,2 & --- (1/2) & Hurw.~(12)\\
8T50-8\_4.1.1.1.1\_6.2 & 1 & 40320 & 4,7 & 2,1 & --- (1/2) & Hurw.~(13)\\
9T23-6.2.1\_6.2.1\_6.2.1 & 1 & 216 & 2,2 & 0,2 & --- (1/2) & lift\\
9T25-9\_9\_2.2.1.1.1.1.1 & 1 & 324 & 1,1 & 1,1 & R & \\
9T27-7.1.1\_7.1.1\_2.2.2.2.1 & 0 & 504 & 1,1 & 1,1 & R & \\
9T27-7.1.1\_7.1.1\_3.3.3 & 1 & 504 & 1,1,1 & 1,1,1 & R & \\
9T29-9\_4.2.2.1\_4.2.2.1 & 1 & 648 & 1,8 & 1,2 & M & \\
9T29-9\_4.2.2.1\_3.2.2.2 & 1 & 648 & 1,1 & 1,1 & R & \\
9T32-9\_3.3.1.1.1\_3.3.1.1.1 & 0 & 1512 & 2,2 & 0,0 & R & \\
9T33-5.2.2\_5.2.2\_4.2.1.1.1 & 0 & 181440 & 4,2 & 4,0 & --- (1/2) & open~(2)\\
9T33-5.2.2\_5.2.2\_3.2.2.1.1 & 0 & 181440 & 8,3 & 0,3 & M & \\
9T33-4.3.2\_4.3.2\_3.3.1.1.1 & 0 & 181440 & 6,6 & 6,2 & M & \\
9T33-5.3.1\_5.3.1\_2.2.2.2.1 & 0 & 181440 & 1,1,5 & 1,1,1 & W & \\
9T33-5.3.1\_5.3.1\_3.3.1.1.1 & 0 & 181440 & 8,8 & 4,0 & R & \\
9T33-5.3.1\_5.3.1\_5.1.1.1.1 & 0 & 181440 & 8,3 & 2,1 & R & \\
9T33-5.1.1.1.1\_4.3.2\_4.3.2 & 0 & 181440 & 8,3 & 4,3 & M & \\
9T33-3.2.2.1.1\_4.4.1\_4.4.1 & 0 & 181440 & 3,10 & 1,0 & M & \\
9T33-6.2.1\_6.2.1\_3.3.1.1.1 & 0 & 181440 & 4,12 & 0,2 & M & \\
9T33-6.2.1\_6.2.1\_5.1.1.1.1 & 0 & 181440 & 8,3 & 2,1 & M & \\
9T33-9\_4.2.1.1.1\_4.2.1.1.1 & 0 & 181440 & 12,3 & 2,1 & M & \\
9T34-5.2.1.1\_5.2.1.1\_3.3.3 & 0 & 362880 & 5,2 & 1,2 & M & \\
9T34-5.2.1.1\_4.3.2\_3.2.2.2 & 0 & 362880 & 1,8 & 1,4 & --- (1/2) & open~(3)\\
9T34-5.2.2\_4.2.2.1\_4.2.2.1 & 0 & 362880 & 12,3 & 4,3 & M & \\
9T34-5.2.2\_3.3.2.1\_3.3.2.1 & 0 & 362880 & 8,3 & 2,1 & M & \\
9T34-7.2\_4.3.2\_2.2.2.1.1.1 & 0 & 362880 & 1,8 & 1,2 & --- (1/2) & open~(4)\\
9T34-7.2\_3.3.1.1.1\_3.2.2.2 & 0 & 362880 & 1,2 & 1,2 & --- (1/2) & open~(5)\\
9T34-5.3.1\_5.4\_2.2.2.1.1.1 & 0 & 362880 & 1,7 & 1,3 & --- (1/2) & open~(6)\\
9T34-5.4\_5.2.2\_2.2.2.1.1.1 & 0 & 362880 & 1,3 & 1,1 & W & \\
9T34-5.4\_4.2.1.1.1\_3.2.2.2 & 0 & 362880 & 4,2 & 2,2 & --- (1/2) & open~(7)\\
9T34-4.2.2.1\_4.2.2.1\_4.4.1 & 0 & 362880 & 10,6 & 2,0 & M & \\
9T34-6.1.1.1\_5.2.2\_6.1.1.1 & 0 & 362880 & 2,2 & 0,2 & M & \\
9T34-3.3.2.1\_3.3.2.1\_4.4.1 & 0 & 362880 & 10,6 & 2,0 & M & \\
9T34-7.1.1\_7.2\_2.2.2.1.1.1 & 0 & 362880 & 1,5 & 1,1 & W & \\
9T34-7.1.1\_7.2\_4.1.1.1.1.1 & 0 & 362880 & 1,1 & 1,1 & --- (1/2) & open~(8)\\
9T34-8.1\_3.1.1.1.1.1.1\_6.3 & 0 & 362880 & 1,1 & 1,1 & --- (1/2) & lift\\
\end{longtable}
}

\section*{Acknowledgements}
This research was enabled in part by support provided by the Digital Research Alliance of Canada (\url{https://alliancecan.ca}). This research did not receive any specific grant from funding agencies in the public, commercial, or not-for-profit sectors.

\section*{Declaration of competing interest}
The author declares no competing interests.

\section*{Data availability}
The code and data that support the findings of this article are openly available at \url{https://github.com/V-k-h/separating-galois-orbits}. The Belyi maps and orbit data are from BelyiDB \cite{BelyiDB}, commit \texttt{aa663d2}.

\section*{Declaration of generative AI and AI-assisted technologies in the manuscript preparation process}
The author directed this research and takes full responsibility for its content. During the preparation of this work, the author used Claude Code (Anthropic) as an assistive tool for coding support, verification of proofs and computations, and drafting assistance. Every proof was independently checked by the author. After using the tool, the author thoroughly reviewed and edited the content as needed.


\begin{thebibliography}{99}\small
\bibitem{ACampo} N.~A'Campo, \emph{Tresses, monodromie et le groupe symplectique}, Comment.\ Math.\ Helv.\ \textbf{54} (1979), 318--327.
\bibitem{AchterPries} J.~Achter and R.~Pries, \emph{The integral monodromy of hyperelliptic and trielliptic curves}, Math.\ Ann.\ \textbf{338} (2007), 187--206.
\bibitem{ATLAS} J.~H.~Conway, R.~T.~Curtis, S.~P.~Norton, R.~A.~Parker and R.~A.~Wilson, \emph{Atlas of Finite Groups}, Oxford University Press, 1985.
\bibitem{Beckmann} S.~Beckmann, \emph{Ramified primes in the field of moduli of branched coverings of curves}, J.\ Algebra \textbf{125} (1989), 236--255.
\bibitem{BKN} A.~Behajaina, J.~König and D.~Neftin, \emph{Monodromy groups of polynomials of composition length 2}, preprint, arXiv:2603.27609 (2026).
\bibitem{Bond} J.~Bond, \emph{Compositions of Belyi maps and their extended monodromy groups}, preprint, arXiv:2203.00912 (2022).
\bibitem{BHRD} J.~N.~Bray, D.~F.~Holt and C.~M.~Roney-Dougal, \emph{The Maximal Subgroups of the Low-Dimensional Finite Classical Groups}, LMS Lecture Note Ser.\ 407, CUP, 2013.
\bibitem{BouwWewers} I.~I.~Bouw and S.~Wewers, \emph{Reduction of covers and Hurwitz spaces}, J.\ Reine Angew.\ Math.\ \textbf{574} (2004), 1--49.
\bibitem{DettweilerMC} M.~Dettweiler, \emph{On the middle convolution of local systems}, with an appendix by M.~Dettweiler and S.~Reiter, preprint, arXiv:0810.3334 (2008).
\bibitem{DettweilerReiter} M.~Dettweiler and S.~Reiter, \emph{An algorithm of Katz and its application to the inverse Galois problem}, J.\ Symbolic Comput.\ \textbf{30} (2000), 761--798.
\bibitem{DettweilerReiterMC} M.~Dettweiler and S.~Reiter, \emph{On the middle convolution}, preprint, arXiv:math/0305311 (2003).
\bibitem{DettweilerWewers} M.~Dettweiler and S.~Wewers, \emph{Variation of local systems and parabolic cohomology}, Israel J.\ Math.\ \textbf{156} (2006), 157--185.
\bibitem{EsnaultKindler} H.~Esnault and L.~Kindler, \emph{Lefschetz theorems for tamely ramified coverings}, Proc.\ Amer.\ Math.\ Soc.\ \textbf{144} (2016), 5071--5080.
\bibitem{FriedAlt} M.~D.~Fried, \emph{Alternating groups and moduli space lifting invariants}, Israel J.\ Math.\ \textbf{179} (2010), 57--125.
\bibitem{GrothendieckMurre} A.~Grothendieck and J.~P.~Murre, \emph{The Tame Fundamental Group of a Formal Neighbourhood of a Divisor with Normal Crossings on a Scheme}, Lecture Notes in Math.\ \textbf{208}, Springer, 1971.
\bibitem{GTTW} E.~Girondo, D.~Torres-Teigell and J.~Wolfart, \emph{Fields of definition of uniform dessins on quasiplatonic surfaces}, in: Riemann and Klein Surfaces, Automorphisms, Symmetries and Moduli Spaces, Contemp.\ Math.\ \textbf{629}, Amer.\ Math.\ Soc., 2014, 155--170.
\bibitem{GuillemotVoight} A.~Guillemot and J.~Voight, \emph{Belyi map verification using certified path tracking}, preprint, arXiv:2604.15562 (2026); data at \url{https://gitlab.inria.fr/aguillem/belyi-monodromy}.
\bibitem{HarrisMumford} J.~Harris and D.~Mumford, \emph{On the Kodaira dimension of the moduli space of curves}, Invent.\ Math.\ \textbf{67} (1982), 23--88.
\bibitem{Hall} C.~Hall, \emph{Big symplectic or orthogonal monodromy modulo $\ell$}, Duke Math.\ J.\ \textbf{141} (2008), 179--203.
\bibitem{Hartshorne} R.~Hartshorne, \emph{Algebraic Geometry}, Graduate Texts in Math.\ \textbf{52}, Springer, 1977.
\bibitem{Hoshino} K.~Hoshino, \emph{The Belyi functions and dessin d'enfants corresponding to the non-normal inclusions of triangle groups}, Math.\ J.\ Okayama Univ.\ \textbf{52} (2010), 45--60.
\bibitem{Jagadeesan} R.~Jagadeesan, \emph{A new $\mathrm{Gal}(\overline{\mathbb Q}/\mathbb Q)$-invariant of dessins d'enfants}, preprint, arXiv:1403.7690 (2014).
\bibitem{KatzRLS} N.~M.~Katz, \emph{Rigid Local Systems}, Ann.\ of Math.\ Stud.\ 139, Princeton, 1996.
\bibitem{KNR} J.~König, D.~Neftin and S.~Rosenberg, \emph{Polynomial compositions with large monodromy groups and applications to arithmetic dynamics}, preprint, arXiv:2401.17872 (2024).
\bibitem{LeBruyn} L.~Le Bruyn, \emph{Dessinflateurs} and follow-up posts, \emph{neverendingbooks} blog, August 2019.
\bibitem{BelyiDB} M.~Musty, S.~Schiavone, J.~Sijsling, J.~Voight, \emph{BelyiDB}, \url{https://github.com/michaelmusty/BelyiDB} (commit \texttt{aa663d2}).
\bibitem{Dolgushev} V.~A.~Dolgushev, \emph{The action of GT-shadows on child's drawings}, J.\ Algebra \textbf{662} (2025), 242--287.
\bibitem{DixonMortimer} J.~D.~Dixon and B.~Mortimer, \emph{Permutation Groups}, GTM 163, Springer, 1996.
\bibitem{Ellenberg} J.~S.~Ellenberg, \emph{Galois invariants of dessins d'enfants}, in: Arithmetic Fundamental Groups and Noncommutative Algebra, Proc.\ Sympos.\ Pure Math.\ \textbf{70}, Amer.\ Math.\ Soc., 2002, 27--42; we cite the manuscript of 8 Sept.\ 2000, \url{https://people.math.wisc.edu/~ellenberg/BraidDessin.pdf}.
\bibitem{EVW} J.~S.~Ellenberg, A.~Venkatesh, C.~Westerland, \emph{Homological stability for Hurwitz spaces and the Cohen--Lenstra conjecture over function fields}, Ann.\ of Math.\ \textbf{183} (2016), 729--786.
\bibitem{Fried} M.~D.~Fried, \emph{Fields of definition of function fields and Hurwitz families---groups as Galois groups}, Comm.\ Algebra \textbf{5} (1977), 17--82.
\bibitem{Grothendieck} A.~Grothendieck, \emph{Esquisse d'un Programme} (1984), in \emph{Geometric Galois Actions 1}, LMS Lecture Note Ser.\ 242, CUP, 1997.
\bibitem{HoffmanHumphreys} P.~N.~Hoffman and J.~F.~Humphreys, \emph{Projective Representations of the Symmetric Groups}, Oxford, 1992.
\bibitem{JonesStreit} G.~Jones and M.~Streit, \emph{Galois groups, monodromy groups and cartographic groups}, in \emph{Geometric Galois Actions 2}, LMS Lecture Note Ser.\ 243, CUP, 1997, 25--65.
\bibitem{LMFDB} The LMFDB Collaboration, \emph{The L-functions and modular forms database}, \url{https://www.lmfdb.org/Belyi/}.
\bibitem{LMFDB9} LMFDB, \emph{Belyi passport 9T34-6.1.1.1\_5.2.2\_6.1.1.1}, \url{https://www.lmfdb.org/Belyi/9T34/6.1.1.1/5.2.2/6.1.1.1/} (consulted Nov.\ 2026).
\bibitem{MustyDatabase} M.~Musty, S.~Schiavone, J.~Sijsling, J.~Voight, \emph{A database of Belyi maps}, Open Book Series \textbf{2} (2019), 375--392.
\bibitem{MustyTalk} M.~Musty, \emph{Visualizing genus zero dessins}, ICERM, 12 Aug.\ 2025. \url{https://app.icerm.brown.edu/assets/513/9709/9709_5473_Musty_081220251135_Slides.pdf}.
\bibitem{Obus} A.~Obus, \emph{Fields of moduli of three-point $G$-covers with cyclic $p$-Sylow, I}, Algebra Number Theory \textbf{6} (2012), 833--883.
\bibitem{Schneps} L.~Schneps (ed.), \emph{The Grothendieck Theory of Dessins d'Enfants}, LMS Lecture Note Ser.\ 200, CUP, 1994.
\bibitem{Raynaud} M.~Raynaud, \emph{Spécialisation des revêtements en caractéristique $p>0$}, Ann.\ Sci.\ École Norm.\ Sup.\ (4) \textbf{32} (1999), 87--126.
\bibitem{Schur} I.~Schur, \emph{Über die Darstellung der symmetrischen und der alternierenden Gruppe durch gebrochene lineare Substitutionen}, J.\ Reine Angew.\ Math.\ \textbf{139} (1911), 155--250.
\bibitem{Scott} L.~L.~Scott, \emph{Matrices and cohomology}, Ann.\ of Math.\ (2) \textbf{105} (1977), 473--492.
\bibitem{Seguin} B.~Seguin, \emph{Fields of definition of components of Hurwitz spaces}, Ann.\ Sc.\ Norm.\ Super.\ Pisa Cl.\ Sci., 2025, doi:10.2422/2036-2145.202310\_013.
\bibitem{Selander} B.~Selander, \emph{Counting three-point $G$-covers with a given special $G$-deformation datum}, Manuscripta Math.\ \textbf{134} (2011), 513--532.
\bibitem{Serre} J.-P.~Serre, \emph{Relèvements dans $\tilde A_n$}, C.\ R.\ Acad.\ Sci.\ Paris Sér.\ I Math.\ \textbf{311} (1990), 477--482.
\bibitem{SerreLocal} J.-P.~Serre, \emph{Local Fields}, Graduate Texts in Math.\ \textbf{67}, Springer, 1979.
\bibitem{SerreTopics} J.-P.~Serre, \emph{Topics in Galois Theory}, 2nd ed., Research Notes in Mathematics~1, A~K~Peters, Wellesley, MA, 2008.
\bibitem{SGA1} A.~Grothendieck, \emph{Revêtements étales et groupe fondamental} (SGA~1), Lecture Notes in Math.\ \textbf{224}, Springer, 1971.
\bibitem{Silverman} J.~H.~Silverman, \emph{The Arithmetic of Elliptic Curves}, 2nd ed., Graduate Texts in Math.\ \textbf{106}, Springer, 2009.
\bibitem{Singerman} D.~Singerman, \emph{Finitely maximal Fuchsian groups}, J.\ London Math.\ Soc.\ (2) \textbf{6} (1972), 29--38.
\bibitem{SWZ} J.~Song, H.~Wen and Z.~Zhang, \emph{The Hurwitz existence problem in prime degree}, preprint, arXiv:2609.20572 (2026).
\bibitem{TuraevSections} V.~Turaev, \emph{Sections of fiber bundles over surfaces}, arXiv:0904.2692 (2009).
\bibitem{Turaev} V.~Turaev, \emph{On certain enumeration problems in two-dimensional topology}, Math.\ Res.\ Lett.\ \textbf{16} (2009), 515--529.
\bibitem{vHV} M.~van Hoeij and R.~Vid\=unas, \emph{Belyi functions for hyperbolic hypergeometric-to-Heun transformations}, J.\ Algebra \textbf{441} (2015), 609--659.
\bibitem{VidunasHe} R.~Vid\=unas and Y.-H.~He, \emph{Composite genus one Belyi maps}, Indag.\ Math.\ \textbf{29} (2018), 916--947.
\bibitem{Wewers} S.~Wewers, \emph{Three point covers with bad reduction}, J.\ Amer.\ Math.\ Soc.\ \textbf{16} (2003), 991--1032.
\bibitem{Wood} M.~M.~Wood, \emph{An algebraic lifting invariant of Ellenberg, Venkatesh, and Westerland}, Res.\ Math.\ Sci.\ \textbf{8} (2021), paper 21.
\bibitem{WoodBelyi} M.~M.~Wood, \emph{Belyi-extending maps and the Galois action on dessins d'enfants}, Publ.\ RIMS \textbf{42} (2006), 721--737.
\bibitem{Zapponi} L.~Zapponi, \emph{Fleurs, arbres et cellules: un invariant galoisien pour une famille d'arbres}, Compositio Math.\ \textbf{122} (2000), 113--133.
\end{thebibliography}
\end{document}